\documentclass[11pt]{amsart}

\usepackage[margin=1in]{geometry}
\usepackage{amssymb}
\usepackage{enumitem}
\usepackage{booktabs}
\usepackage{caption}
\usepackage{placeins}
\usepackage{xcolor}
\usepackage{microtype}

\usepackage{tikz}
\usetikzlibrary{calc,positioning,arrows.meta}
\usepackage[hidelinks]{hyperref}
\hypersetup{pdftitle={Pasch-closed triple systems: spectral rigidity and the Hsiang identity},
  pdfauthor={Daniel J. F. Fox and Vladimir G. Tkachev}}

\newtheorem{theorem}{Theorem}[section]
\newtheorem{proposition}[theorem]{Proposition}
\newtheorem{lemma}[theorem]{Lemma}
\newtheorem{corollary}[theorem]{Corollary}

\theoremstyle{definition}
\newtheorem{definition}[theorem]{Definition}
\newtheorem{example}[theorem]{Example}
\theoremstyle{remark}
\newtheorem{remark}[theorem]{Remark}
\numberwithin{equation}{section}

\newcommand{\fie}{\Bbbk}
\newcommand{\R}{\mathbb{R}}
\newcommand{\F}{\mathbb{F}}
\newcommand{\alg}{\mathbb{A}}
\newcommand{\B}{\mathcal{B}}

\newcommand{\scal}[2]{\langle #1, #2\rangle}
\newcommand{\Id}{\mathrm{Id}}
\newcommand{\one}{\mathbf{1}}
\DeclareMathOperator{\tr}{tr}
\DeclareMathOperator{\spec}{spec}

\newcommand{\Pst}{\mathcal{P}}
\newcommand{\Z}{\mathbb{Z}}

\begin{document}
\title[Pasch-closed triple systems]{Pasch-closed triple systems:\\ spectral rigidity and the Hsiang identity}

\author{Daniel J. F. Fox}
\address{Departamento de Matem\'atica Aplicada, Escuela T\'ecnica Superior de Arquitectura, Universidad Polit\'ecnica de Madrid, Av. Juan de Herrera 4, 28040 Madrid, Spain}
\email{daniel.fox@upm.es}

\author{Vladimir G. Tkachev}
\address{Department of Mathematics, Link\"oping University, 581 83 Link\"oping, Sweden}
\email{vladimir.tkatjev@liu.se}


\begin{abstract}
Each block of a signed partial Steiner triple system determines a multiplication operator in the associated incidence algebra. We show that, in characteristic zero, the spectra of these operators are contained in $\{0,\pm1,\pm\tfrac12\}$ for every choice of block signs if and only if the system satisfies Pasch's axiom and a local collinearity condition. We express the spectral multiplicities in terms of signed Pasch configurations and residual blocks.
We further characterize the sign decorations for which the associated real cubic form satisfies the Hsiang identity. This requires an additional incidence condition, involving the completion of chains to grids, and sign constraints on Pasch configurations and grids. Two doubles of the nine-point grid have the same collinearity graph and admit decorations with identical block spectra, yet only one admits a Hsiang decoration. We classify the regular Pasch-free Hsiang systems and all Hsiang systems without residual blocks.
\end{abstract}
\maketitle

\section{Introduction}\label{sec:intro}

The determinant and the permanent of a $3\times3$ matrix have the same six monomials. In the algebras defined by these cubics, even the spectra of the six corresponding idempotents agree. Yet only the determinant satisfies the Hsiang identity. This raises the question of how much of the incidence geometry of the monomials can be recovered from the spectra, and of what further information the Hsiang identity detects.

\subsection{Triple systems with signs}
A \emph{partial Steiner triple system} (PSTS) $G=(P,\B)$ consists of a finite point set $P$ and a family $\B$ of three-element subsets, called \emph{blocks} or \emph{lines}, such that each pair of distinct points lies in at most one block \cite{Colbourn-Dinitz}. Two distinct points are \emph{collinear}, or \emph{see} one another, if they lie in a common block. A point outside a block \emph{sees the block} if it sees at least one of its points. We write $n=|P|$ and label the points $1,\dots,n$ when using coordinates.

A \emph{decoration} is a map $\delta\colon\B\to\{\pm1\}$. We abbreviate $\delta(\{i,j,k\})$ to $\delta(i,j,k)$ and denote the all-positive decoration by $\one$. Throughout, $\fie$ is a field of characteristic different from $2$ and $3$. We assume characteristic zero for the spectral converse and work over $\R$ for the Hsiang identity. The decorated system defines the cubic
\begin{equation}\label{eq:cubic}
u_{G,\delta}(x)=\sum_{\{i,j,k\}\in\B}\delta(i,j,k)\,x_ix_jx_k ,\qquad x=(x_1,\dots,x_n)\in\fie^n.
\end{equation}
Its polarization defines a commutative, generally nonassociative product on $\fie^n$. On the standard basis it is given by
\begin{equation}\label{eq:mult-intro}
e_i\circ e_j=
\begin{cases}
\delta(i,j,k)\,e_k & \text{if }\{i,j,k\}\in\B,\\
0 & \text{otherwise}.
\end{cases}
\end{equation}
We denote the resulting algebra by $\alg^\delta(G)$. With the standard symmetric bilinear form $\scal{e_i}{e_j}=\delta_{ij}$ one has $\scal{x\circ x}{x}=6\,u_{G,\delta}(x)$. Every block $b=\{i,j,k\}$ gives an idempotent
\begin{equation}\label{eq:intro-1}
c_b=\tfrac12\,\delta(b)\,(e_i+e_j+e_k),\qquad c_b\circ c_b=c_b .
\end{equation}
The eigenvalues of the multiplication operator $L(c_b)\colon x\mapsto c_b\circ x$ form the \emph{Peirce spectrum} of $c_b$. We take eigenvalues over an algebraic closure of $\fie$ and write
\begin{equation}\label{eq:intro-2}
n_\lambda(c_b,\delta):=\dim\ker\bigl(L(c_b)-\lambda\Id\bigr)
\end{equation}
for the corresponding eigenspace dimensions. When listing a spectrum with multiplicities, we use superscripts to indicate repetitions. Even for a fixed block the eigenvalues can vary with the signs and can be irrational (Example~\ref{ex:AG}).

\subsection{Multiplication operators as signed graphs}
Let $S\subseteq P$. The graph $\Gamma_S$ has vertex set $P$, including all points outside $S$. Vertices $i$ and $j$ are adjacent precisely when they lie in a block $\{i,j,k\}$ with $k\in S$. Thus $S$ specifies the available edge colours. The edge $ij$ has colour $k$ and sign $\delta(i,j,k)$. For $x=\sum_{k\in S}x_ke_k$, put the weight $\delta(i,j,k)x_k$ on this edge. The resulting weighted adjacency matrix is the multiplication operator (Theorem~\ref{thm:bridge}),
\begin{equation}\label{eq:intro-3}
L(x)=A_\delta(\Gamma_S;x).
\end{equation}
In particular, $2\delta(b)L(c_b)$ is the signed adjacency matrix of $\Gamma_b$. This reduces the spectral problem for a block to a graph with three edge colours.

\subsection{Pasch-closed triple systems}
A \emph{Pasch configuration} $\Omega$ is a set of four blocks on six points, each point lying on two of them (Figure~\ref{fig:pasch}). Write $\Pst=\Pst(G)$ for the set of all Pasch configurations. The \emph{Pasch sign} of $\Omega$ under the decoration $\delta$ is the product of the signs of its four blocks,
\begin{equation}\label{eq:kappa}
\kappa_\delta(\Omega)=\prod_{b\in\Omega}\delta(b)\in\{\pm1\},
\end{equation}
and $\Omega$ is called \emph{positive} or \emph{negative} accordingly. A PSTS is \emph{Pasch-free} if it contains no Pasch configuration. Pasch configurations are classical in design theory, mostly as forbidden or extremal substructures \cite{StinsonWei1992,GrannellLovegrove2013}, and as building blocks of trades \cite{ForbesGrannellGriggs2004}. Here they carry the spectral information.

Three blocks form a \emph{triangle} if they meet pairwise in three different points, the \emph{vertices} of the triangle. Because a block has three points, each of the three blocks contains one further point, which we call the \emph{outer point} of that side. For example, any three blocks of a Pasch configuration form a triangle, and its outer points are the three points of the fourth block.

A PSTS is \emph{Pasch-closed} if it satisfies the following two axioms.
\begin{enumerate}[leftmargin=2.6em]
\item[\textnormal{(T)}] \emph{Triangle axiom}: the three outer points of every triangle form a block.
\item[\textnormal{(S)}] \emph{Sight axiom}: no point outside a block is collinear with all three points of that block.
\end{enumerate}

\begin{figure}[ht]
\centering
\begin{tikzpicture}[scale=0.8,
  pt/.style={circle,draw,fill=white,inner sep=1.1pt,font=\scriptsize},
  op/.style={circle,draw=red!70!black,fill=red!70!black,inner sep=1.6pt}]
\begin{scope}
\draw[thick] (-2.65,1.925)--(1.45,-0.125);
\draw[thick] (-2.55,-2.025)--(-0.45,1.125);
\draw[thick] (-2.55,2.025)--(-0.45,-1.125);
\draw[red!70!black,thick,dashed] (-2.65,-1.925)--(1.45,0.125);
\node[pt] at (-0.6,0.9) {$i$}; \node[pt] at (-2.4,1.8) {$j$}; \node[pt] at (-1.2,0) {$k$};
\node[op] at (1.2,0) {}; \node[op] at (-2.4,-1.8) {}; \node[op] at (-0.6,-0.9) {};
\node[font=\small] at (-0.6,-2.8) {(a) allowed};
\end{scope}
\begin{scope}[xshift=5.4cm]
\draw[thick] (-2.65,1.925)--(1.45,-0.125);
\draw[thick] (-2.55,-2.025)--(-0.45,1.125);
\draw[thick] (-2.55,2.025)--(-0.45,-1.125);
\draw[gray,dotted,thick] (1.2,0)--(-0.6,-0.9)--(-2.4,-1.8);
\node[red!70!black,font=\Large] at (-0.15,-0.65) {$\times$};
\node[pt] at (-0.6,0.9) {$i$}; \node[pt] at (-2.4,1.8) {$j$}; \node[pt] at (-1.2,0) {$k$};
\node[op] at (1.2,0) {}; \node[op] at (-2.4,-1.8) {}; \node[op] at (-0.6,-0.9) {};
\node[font=\small] at (-0.6,-2.8) {(b) forbidden by (T)};
\end{scope}
\begin{scope}[xshift=10.6cm]
\coordinate (a) at (-1.5,-0.6); \coordinate (b) at (0,-0.6); \coordinate (g) at (1.5,-0.6); \coordinate (x) at (0,1.6);
\draw[thick] ($(a)+(-0.5,0)$)--($(g)+(0.5,0)$);
\foreach \p in {a,b,g} \draw[thick] (x)--($(\p)!-0.45!(x)$);
\foreach \p in {a,b,g} \node[circle,fill=black,inner sep=1pt] at ($(\p)!-0.45!(x)$) {};
\node[pt] at (a) {}; \node[pt] at (b) {}; \node[pt] at (g) {};
\node[pt,draw=red!70!black,text=red!70!black] at (x) {$l$};
\node[font=\scriptsize,above] at ($(g)+(0.55,0)$) {$b$};
\node[font=\small] at (0,-2.8) {(c) forbidden by (S)};
\end{scope}
\end{tikzpicture}
\caption{The triangle and sight axioms. Lines represent blocks. (a) A triangle with vertices $i,j,k$; its outer points (red) lie on a block (dashed), and the four blocks form a Pasch configuration. (b) An open triangle: the outer points do not form a block. This happens in the $9$-point system of Example~\ref{ex:AGminus}. (c) A point $l$ collinear with all three points of a block $b$, as in the Fano plane.}\label{fig:axioms}
\end{figure}
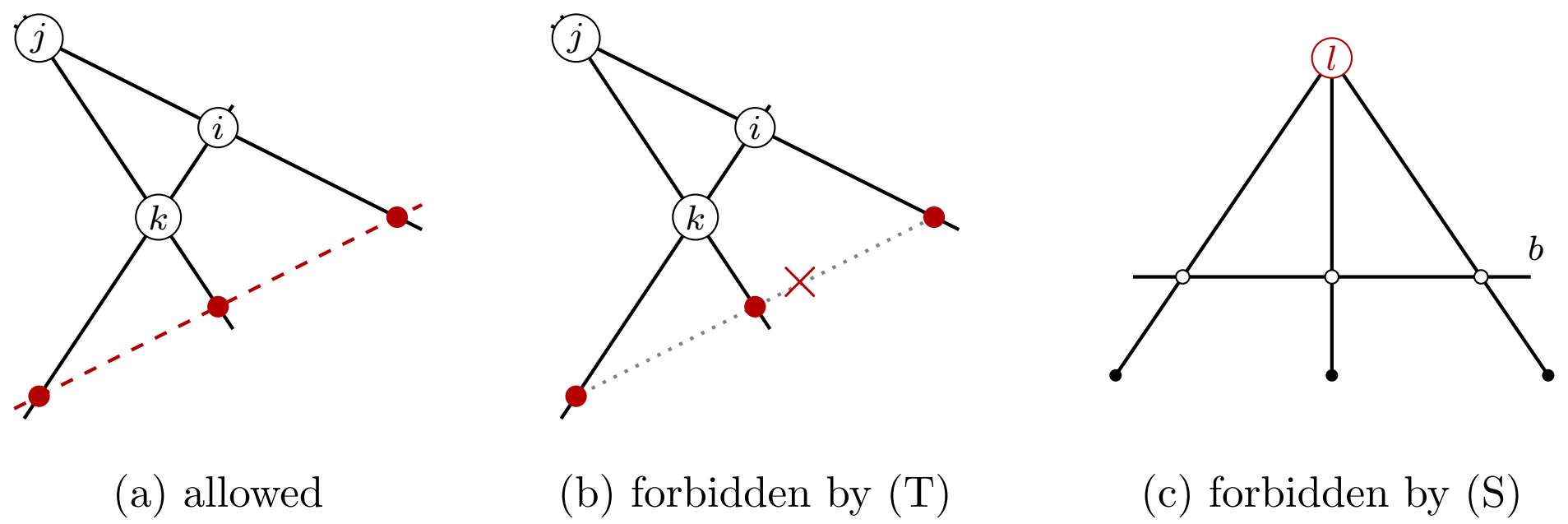

Axiom (T) requires every triangle to extend uniquely to a Pasch configuration, while (S) says that a point outside a block is collinear with at most two of its points. Figure~\ref{fig:axioms} illustrates both axioms and the configurations they exclude.

The triangle axiom is Neumaier's \emph{Pasch axiom}~(P) \cite[p.~568]{Neumaier}. It has its origin in lattice theory, and this origin is relevant here. Consider all vectors $\pm e_i\pm e_j\pm e_k$ supported on blocks of $G$. Up to sign these are twice the idempotents supported on a single block. Indeed, the four choices with product of the three signs equal to $\delta(i,j,k)$ give the four idempotents after division by two.

Shult and Yanushka \cite[Proposition~3.7(b)]{ShultYanushka1980} considered \emph{tetrahedral closure}. Whenever three such vectors $x,y,z$ have pairwise inner product $-1$, the set must also contain $-(x+y+z)$. For Steiner triple systems this is Pasch's axiom and forces a projective space over $\F_2$. Neumaier extended the observation to partial linear spaces with three points on each line and asked for their classification. His examples include triangle-free spaces, binary projective spaces, the systems $G_2(m)$ and geometries related to the Suzuki chain. Our spectral problem singles out those systems that also satisfy (S).

The axioms are independent. The Fano plane satisfies (T) but not (S), whereas the $9$-point system of Example~\ref{ex:AGminus} satisfies (S) but not (T). No Steiner triple system with more than three points satisfies (S); thus Pasch-closedness is specific to genuinely partial systems. Generalized quadrangles with three points on each line provide a contrasting family, since they are triangle-free and satisfy both axioms. More generally, the class contains every triangle-free PSTS and is closed under deleting points, gluing along a point or a block, and the tensor construction $G\otimes A$ for a finite $\F_2$-vector space $A$ (Propositions~\ref{prop:constructions} and~\ref{prop:tensor}). An equivalent local formulation, used repeatedly below, is given in Lemma~\ref{lem:local}.

\subsection{Spectral rigidity}
Fix a block $b$ and introduce the following counting invariants:
\begin{itemize}[leftmargin=1.5em]
\item $\pi(b)$, the number of Pasch configurations containing $b$;
\item $\nu_\delta(b)=\#\{\Omega\ni b:\ \kappa_\delta(\Omega)=+1\}$, the number of positive ones among them;
\item $\mu(b)$, the number of \emph{residual} blocks: blocks meeting $b$ in exactly one point and contained in no Pasch configuration through $b$;
\item $\psi(b)$, the number of points outside $b$ collinear with no point of $b$.
\end{itemize}
The triple $(\pi(b),\mu(b),\psi(b))$ is called the \emph{type} of $b$. We say that $G$ has \emph{uniform type} if this triple is independent of $b$. For a Pasch-closed system these counts give a partition of $P\setminus b$ (Figure~\ref{fig:decomp}). A Pasch configuration through $b$ contributes a triple of points, each collinear with two points of $b$; a residual block contributes a pair of points, each collinear with one point of $b$; and $\psi(b)$ counts the points outside $b$ collinear with none of its points. The number of blocks through a point $i$ is its \emph{replication number} $r(i)$. We call $G$ \emph{regular} if this number is independent of $i$.

Put $\Lambda_0=\{0,\pm1,\pm\tfrac12\}$. Our first result computes the spectrum block by block.

\begin{theorem}[Block spectra]\label{thm:A}
Let $G$ be a Pasch-closed PSTS on $n$ points, $\delta$ any decoration and $b$ a block. Then $L(c_b)$ is diagonalizable, all its eigenvalues lie in $\Lambda_0$, and with $\pi=\pi(b)$, $\nu=\nu_\delta(b)$, $\mu=\mu(b)$, $\psi=\psi(b)$ the multiplicities $n_\lambda(c_b,\delta)$ are
\begin{equation}\label{eq:thmA}
\renewcommand{\arraystretch}{1.6}
\begin{array}{r|ccccc}
\lambda &1 & -1 & -\tfrac12 & \tfrac12 & 0\\ \hline
n_\lambda(c_b,\delta)&1+\nu & \pi-\nu & 2+2\nu+\mu & 2(\pi-\nu)+\mu & \psi
\end{array}
\end{equation}
In particular the spectrum depends on the decoration only through $\nu_\delta(b)$.
\end{theorem}

For $G_2(m)$ this recovers the multiplicities in \cite{FoxTkachevG2m} (Example~\ref{ex:G2m}).

\begin{theorem}[Spectral recognition]\label{thm:conv}
Assume that $\fie$ has characteristic zero. For a PSTS $G$ the following are equivalent:
\begin{enumerate}[label=\textnormal{(\alph*)}]
\item $G$ is Pasch-closed;
\item for every decoration $\delta$ and every block $b$, all eigenvalues of $L(c_b)$ in $\alg^\delta(G)$ lie in $\Lambda_0$.
\end{enumerate}
\end{theorem}

The proof in Section~\ref{sec:converse} uses walk counts to restrict the components of $\Gamma_b$. Two exceptional trees survive this test. To exclude them one has to change the block.

The quantifier over decorations matters. Removing one parallel class from $AG(2,3)$ gives a system that fails (T), although every block spectrum for $\delta=\one$ lies in $\Lambda_0$ (Example~\ref{ex:AGminus}). If the local graphs have no components isomorphic to $C_4$ or $C_6$, the all-positive decoration alone suffices (Corollary~\ref{cor:sharper}).

\subsection{Hsiang algebras}
In his study of cubic minimal cones, Hsiang \cite{Hsiang} considered a differential equation that takes a particularly simple form for the harmonic cubics \eqref{eq:cubic}. From now on, when discussing the Hsiang identity, assume $\B\ne\varnothing$ and $\fie=\R$. Write $x^2=x\circ x$. A decoration $\chi$ is a \emph{Hsiang decoration} if
\begin{equation}\label{eq:conv-1}
\scal{x^2}{x^2\circ x}=\tfrac43\,\scal{x}{x}\,\scal{x^2}{x}
  \qquad(x\in\alg^\chi(G)).
\end{equation}
The constant is forced by any block idempotent. Equivalently, $\alg^\chi(G)$ is an exact Hsiang algebra (Section~\ref{sec:Hsiang}). We call $G$ a \emph{Hsiang PSTS} if it admits such a decoration.

Hsiang cubics are not confined to the geometry of minimal cones. They give singular solutions of fully nonlinear elliptic equations \cite{Nadirashvili-Tkachev-Vladuts}, and they appear as spherical analogues of Chebyshev polynomials in an extremal problem on the sphere \cite{Tkachev2027Chebyshev}. The classification of Hsiang algebras is open \cite{tkachev2010minimal,Nadirashvili-Tkachev-Vladuts}. Many examples of Clifford type and many exceptional examples admit presentations of the form \eqref{eq:cubic} \cite{Nadirashvili-Tkachev-Vladuts,Fox-Tkachev}. It is natural to ask which incidence geometries support such a presentation. The first restrictions already follow from the Peirce multiplicities.

\begin{theorem}[Hsiang multiplicities]\label{thm:B}
Every Hsiang PSTS $G$ is Pasch-closed. Moreover, let $\chi$ be a Hsiang decoration and $n_\lambda$ the Peirce multiplicities of $\alg^\chi(G)$ (they are the same for all nonzero idempotents, see Proposition~\ref{prop:hsiang}). Then for every block $b$:
\begin{enumerate}[label=\textnormal{(\roman*)}]
\item all Pasch configurations are negative for $\chi$, and $\pi(b)=n_{-1}$;
\item $\psi(b)=0$ and $\mu(b)=n_{-1/2}-2$.
\end{enumerate}
If moreover $G$ is regular, then $n_{-1/2}=3d+2$ with $d\in\{0,1,2,4,8\}$, and:
\begin{enumerate}[label=\textnormal{(\roman*)},resume]
\item exactly $d$ residual blocks pass through each point of $b$;
\item the replication number is $r=n_{-1}+d+1$, the number of points is $n=3(r+d)$, and the number of blocks is $r(r+d)$.
\end{enumerate}
\end{theorem}

Thus the Peirce multiplicities are incidence invariants of $G$. Regularity enters only in (iii) and (iv). For a Hsiang PSTS it is equivalent to the Killing form being proportional to the inner product (Remark~\ref{rem:killing}). Clifford systems give nonregular examples (Example~\ref{ex:polar}).

Now fix a Hsiang decoration and write $n_\lambda$ for its multiplicities. By Theorems~\ref{thm:A} and~\ref{thm:B}, changing to any decoration $\delta$ preserves invertibility and changes the multiplicities by a single integer at each block (Corollary~\ref{thm:C}),
\begin{equation}\label{eq:rigidity-intro}
n_{\pm1}(c_b,\delta)=n_{\pm1}\pm\nu_\delta(b),\qquad n_{\pm1/2}(c_b,\delta)=n_{\pm1/2}\mp2\,\nu_\delta(b).
\end{equation}
Each positive Pasch configuration through $b$ moves one dimension from the eigenvalue $-1$ to $1$, and two dimensions from $\frac12$ to $-\frac12$. These spectra, however, do not characterize Hsiang decorations.

\subsection{Grid completion}
A \emph{grid} is a set of six blocks, the three rows and three columns of a $3\times3$ array of nine distinct points. We do not require the grid to be an induced subsystem, so there may be further ambient blocks on its nine points. For a grid $D$ we put, extending the notation \eqref{eq:kappa},
\begin{equation}\label{eq:B-1}
\kappa_\delta(D)=\prod_{b\in D}\delta(b).
\end{equation}

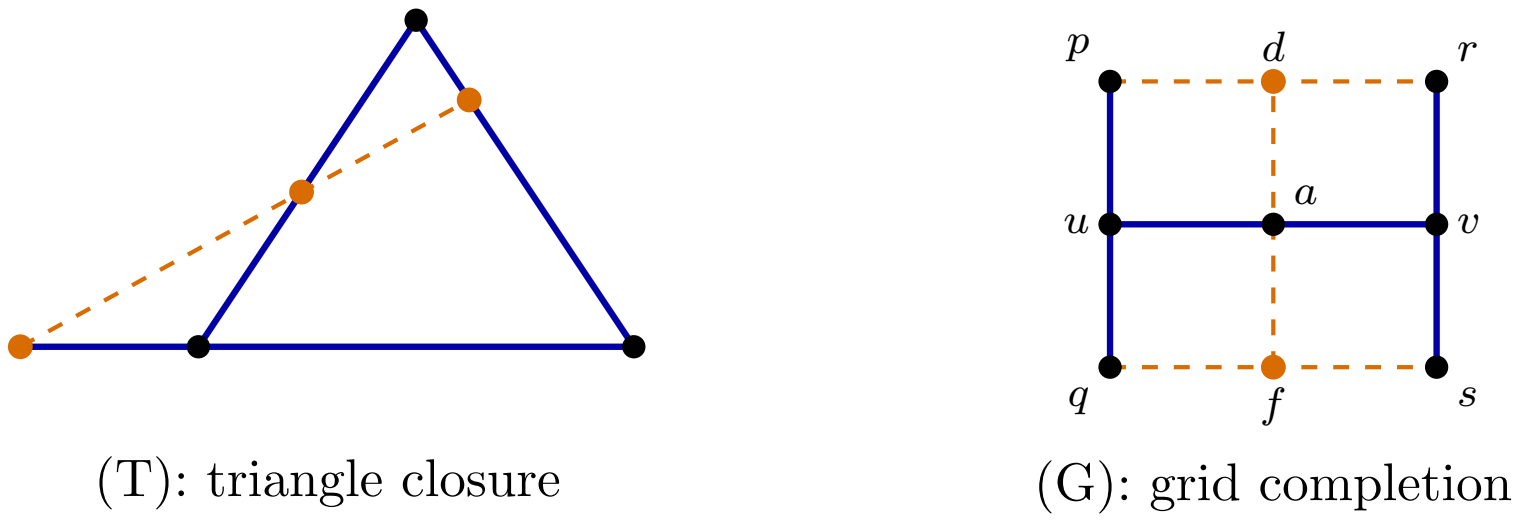
\begin{figure}[htbp]
\centering
\begin{tikzpicture}[scale=.90,
  given/.style={draw=blue!65!black, very thick},
  completion/.style={draw=orange!85!black,thick,dashed},
  point/.style={circle,fill=black,inner sep=1.55pt},
  external/.style={circle,fill=orange!85!black,inner sep=1.65pt}]
\begin{scope}[xshift=0cm]
  \coordinate (A) at (0,1.6);
  \coordinate (B) at (-1.6,-.8);
  \coordinate (C) at (1.6,-.8);
  \coordinate (D) at (-2.909,-.8);
  \coordinate (E) at (-.842,.337);
  \coordinate (F) at (.390,1.014);
  \draw[given] (A)--(B) (A)--(C) (D)--(C);
  \draw[completion] (D)--(F);
  \foreach \v in {A,B,C} \node[point] at (\v) {};
  \foreach \v in {D,E,F} \node[external] at (\v) {};
  \node[font=\small] at (-.65,-1.80) {(T): triangle closure};
\end{scope}
\begin{scope}[xshift=5.1cm,yshift=.1cm]
  \foreach \x in {0,2.4} \draw[given] (\x,-1.05)--(\x,1.05);
  \draw[given] (0,0)--(2.4,0);
  \draw[completion] (0,-1.05)--(2.4,-1.05) (0,1.05)--(2.4,1.05) (1.2,-1.05)--(1.2,1.05);
  \foreach \x in {0,1.2,2.4} {
    \foreach \y in {-1.05,0,1.05} \node[point] at (\x,\y) {};
  }
  \foreach \y in {-1.05,1.05} \node[external] at (1.2,\y) {};
  \node[font=\scriptsize,above left] at (0,1.05) {$p$};
  \node[font=\scriptsize,below left] at (0,-1.05) {$q$};
  \node[font=\scriptsize,left] at (0,0) {$u$};
  \node[font=\scriptsize,above right] at (2.4,1.05) {$r$};
  \node[font=\scriptsize,below right] at (2.4,-1.05) {$s$};
  \node[font=\scriptsize,right] at (2.4,0) {$v$};
  \node[font=\scriptsize,above right] at (1.2,0) {$a$};
  \node[font=\scriptsize,above] at (1.2,1.05) {$d$};
  \node[font=\scriptsize,below] at (1.2,-1.05) {$f$};
  \node[font=\small] at (1.2,-1.93) {(G): grid completion};
\end{scope}
\end{tikzpicture}
\caption{Triangle and grid completion. Solid lines represent the given blocks and dashed lines the completing blocks. In (T) all six points are given. In (G) the three new blocks introduce two further points $d,f$.}\label{fig:closure-two}
\end{figure}

A \emph{residual chain} consists of a central block $b$ and two disjoint blocks $b_1,b_2$ residual relative to $b$. In particular the ends meet $b$ at different points. The additional closure condition is
\begin{enumerate}[leftmargin=2.6em]
\item[\textnormal{(G)}] \emph{Grid completion}: every residual chain is contained in a grid.
\end{enumerate}
Figure~\ref{fig:closure-two} contrasts this axiom with (T). In (T) the outer points of a triangle determine its fourth block. In (G) a chain on seven points is completed to a grid on nine points.

\begin{theorem}[Incidence characterization]\label{thm:characterization}
Let $G=(P,\B)$ be a PSTS with $\B\ne\varnothing$ and let $\delta$ be a decoration of $G$. Then $\delta$ is Hsiang if and only if all five conditions below hold.
\begin{enumerate}[label=\textnormal{(\roman*)}]
\item\label{cond:pc} $G$ is Pasch-closed,
\item\label{cond:psi} $\psi(b)=0$ for every $b\in\B$,
\item\label{cond:pasch} $\kappa_\delta(\Omega)=-1$ for every $\Omega\in\Pst$,
\item\label{cond:grid} $\kappa_\delta(D)=-1$ for every grid $D$ in $G$, and
\item\label{cond:completion} $G$ satisfies \textup{(G)}.
\end{enumerate}
\end{theorem}

No regularity hypothesis is needed. Uniform block type follows from Theorem~\ref{thm:B}. Its proof separates the degree-five Hsiang identity into the coefficients with a repeated variable, which involve Pasch configurations, and the square-free coefficients, which involve chains and grids. Once (T), (S), (G) and $\psi\equiv0$ hold, finding a Hsiang decoration is a problem of solving linear equations over $\F_2$.

Even for regular systems the block spectra cannot detect a failure of (G). In Section~\ref{sec:twist} we construct two doubles of the nine-point grid on eighteen points, both of type $(1,6,0)$ and with identical collinearity graphs. Both admit a decoration negative on every Pasch configuration, and for all such decorations every block has the spectrum
\begin{equation}\label{eq:completion-1}
\{1,-1,(-\tfrac12)^8,(\tfrac12)^8\}.
\end{equation}
Only the ordinary double admits a Hsiang decoration. The other double contains no grid at all (Theorem~\ref{thm:counterexample}). Conversely, the ordinary double of the $21$-point octonionic system $H_{21}$ satisfies all the geometric conditions, yet its Pasch sign equations are inconsistent (Example~\ref{ex:H21double}). Thus neither group of conditions in Theorem~\ref{thm:characterization} implies the other.

One can sometimes dispense with a separate verification of (G). Under (T), (S) and $\psi\equiv0$, an injective binary representation respecting the block relations implies (G) (Theorem~\ref{thm:embedding}). This applies to the Latin and polar-space models below.

\subsection{Extremal systems and signs}
Theorem~\ref{thm:B} also gives combinatorial necessary conditions. Counting Pasch configurations in two ways shows that a regular Hsiang PSTS contains $n_{-1}r(r+d)/4$ of them (Corollary~\ref{cor:D}). Part~(i) of Theorem~\ref{thm:B} is a system of linear equations over $\F_2$ for the decoration. It has no solution as soon as some set of Pasch configurations covering every block an even number of times has an odd number of members (Corollary~\ref{cor:coh}); the Desargues configuration $G_2(5)$, whose five Pasch configurations cover each block twice, is the basic instance, so a Hsiang PSTS contains no Desargues configuration.

For Pasch-closed systems, $\pi\equiv0$ characterizes triangle-free spaces, and $\mu\equiv0$ characterizes symplectic Fischer spaces (Propositions~\ref{prop:trianglefree} and~\ref{prop:fischer}). Recall that a \emph{generalized quadrangle} of order $(2,t)$ is a PSTS in which every point lies on $t+1$ blocks and, for every block $b$ and point $i\notin b$, exactly one point of $b$ lies on a block with $i$ \cite[Section~1.1]{PayneThas}.

\begin{theorem}[Extremal Hsiang systems]\label{thm:E}
For a finite $\F_2$-vector space $H$, let $T(H)$ have three copies of $H$ as point classes and blocks $(a,b,a+b)$ in the three respective classes.
\begin{enumerate}[label=\textnormal{(\alph*)}]
\item A regular Pasch-free Hsiang PSTS with more than one block is a generalized quadrangle of order $(2,d)$ with $d\in\{1,2,4\}$, namely the $3\times3$ grid, the symplectic quadrangle $W(2)$, or the quadrangle $Q^-(5,2)$ on $27$ points. All three admit Hsiang decorations, coming from the Jordan algebras $\mathrm{Herm}_4(\R)$, $\mathrm{Herm}_4(\mathbb C)$, $\mathrm{Herm}_4(\mathbb H)$.
\item A Hsiang PSTS satisfies $\mu\equiv0$ (equivalently, $n_{-1/2}=2$) if and only if it is isomorphic to a Latin system $T(H)$ with $|H|\in\{1,2,4,8\}$. The Hsiang decorations of $T(H)$ coincide with the decorations negative on every Pasch configuration, and examples come from the normed division algebras $\R,\mathbb C,\mathbb H,\mathbb O$.
\end{enumerate}
\end{theorem}

No regularity is assumed in (b); it is a consequence. In fact a Pasch-closed system with at least one block and $\mu\equiv0$, $\psi\equiv0$ is already a Latin system $T(H)$ (Theorem~\ref{thm:latin}). The three quadrangles in (a) are also the point neighbourhoods in the closed equiangular systems of norm three vectors of Shult--Yanushka and Neumaier, and their collinearity relations encode commutation in Hermitian Pauli-type bases (Remark~\ref{rem:jordan}(4)). The mixed type, exemplified by the $21$-point octonionic system and the ordinary doubles of generalized quadrangles, is less well understood (see the concluding remarks).

Changing the signs of basis vectors gives isometric algebras with the same Pasch and grid signs; such decorations are called \emph{gauge equivalent}. The gauge classes of Hsiang decorations are parametrized by a binary space $\mathcal Q(G)$ built from the Pasch--grid sign matrix and the point--block incidence matrix (Proposition~\ref{prop:gauge-quotient}). We prove that $\mathcal Q(G)$ vanishes for all binary Latin systems $T(H)$, their deletions $T^*(H)$ and the three quadrangles in Theorem~\ref{thm:E} (Section~\ref{sec:unique}). Theorem~\ref{thm:gauge} gives a nonregular example with more than one gauge class. For a triangle-free Hsiang system the same space parametrizes, up to fibre relabelling, the twisted doubles satisfying (G) (Theorem~\ref{thm:twists}).

There is a sharp distinction even among the four exceptional eigencubics with $n_{-1}=1$ classified in \cite[Section~6.3]{Tkachev2010class}. The ordinary doubles of the three quadrangles realize the classes in dimensions $18,30,54$. A parity obstruction excludes the class in dimension $12$ in every orthonormal basis (Corollary~\ref{cor:four}).

\subsection*{Organization}
Section~\ref{sec:prelim} relates multiplication to signed graphs. Sections~\ref{sec:thmA} and~\ref{sec:converse} establish the two spectral theorems. Section~\ref{sec:Hsiang} derives the incidence criterion from the quintic identity. Section~\ref{sec:tensor} treats doubles and binary embeddings. Section~\ref{sec:regimes} classifies the two extremal families, with the Jordan models of the quadrangles given in Appendix~\ref{app:jordan}. Section~\ref{sec:signs} studies sign equations, gauge classes and twists. Section~\ref{sec:examples} collects examples and concluding remarks.

\section{Decorated triple systems and their algebras}\label{sec:prelim}

\subsection{Pasch configurations}
We use $P=\{1,\ldots,n\}$ for the point set of $G=(P,\B)$. For distinct collinear points $i,j$, write $i\wedge j$ for the third point of their block. The expression $i\wedge j$ is undefined for noncollinear points.

A \emph{Pasch configuration through} the block $b=\{i,j,k\}$ is a set of blocks
\begin{equation}\label{eq:Pasch}
\Omega=\bigl\{\{i,j,k\},\{i,l,m\},\{j,l,s\},\{k,m,s\}\bigr\},\qquad\{l,m,s\}\cap b=\varnothing ;
\end{equation}
$\{l,m,s\}$ is its \emph{auxiliary triple}, and $\Pst(b)$ denotes the set of all Pasch configurations through $b$. By \eqref{eq:kappa}, its Pasch sign is
\begin{equation}\label{eq:prelim-1}
\kappa_\delta(\Omega)=\delta(i,j,k)\,\delta(i,l,m)\,\delta(j,l,s)\,\delta(k,m,s).
\end{equation}

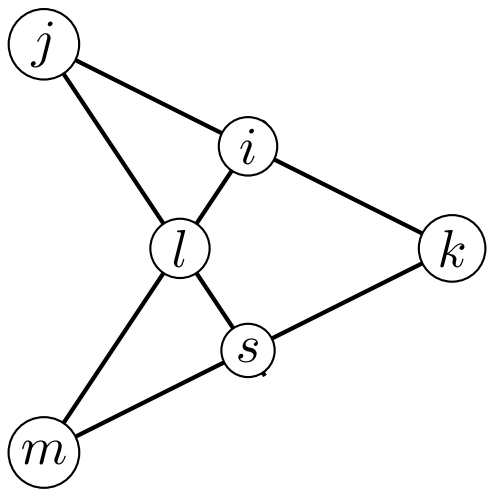
\begin{figure}[ht]
\centering
\begin{tikzpicture}[scale=0.75,every node/.style={circle,draw,fill=white,inner sep=1.3pt,font=\small}]
\draw[thick](-2.65,1.925)--(1.45,-0.125);
\draw[thick](-2.55,-2.025)--(-0.45,1.125);
\draw[thick](-2.55,2.025)--(-0.45,-1.125);
\draw[thick](-2.65,-1.925)--(1.45,0.125);
\node at (-1.2,0) {$l$};
\node at (1.2,0) {$k$};
\node at (-0.6,0.9) {$i$};
\node at (-0.6,-0.9) {$s$};
\node at (-2.4,1.8) {$j$};
\node at (-2.4,-1.8) {$m$};
\end{tikzpicture}
\caption{A Pasch configuration through $b=\{i,j,k\}$, drawn as four lines in general position: every point lies on exactly two of them.}\label{fig:pasch}
\end{figure}

\begin{remark}\label{rem:fano}
In general, two Pasch configurations through the same block may share auxiliary points. In the Fano plane with lines $\{1,2,3\}$, $\{1,4,5\}$, $\{1,6,7\}$, $\{2,4,6\}$, $\{2,5,7\}$, $\{3,4,7\}$, $\{3,5,6\}$, the block $\{1,2,3\}$ lies in the Pasch configurations with auxiliary triples $\{4,6,7\}$ and $\{4,5,7\}$. This cannot happen in a Pasch-closed system (Lemma~\ref{lem:Pclosed}).
\end{remark}

\subsection{Basic examples}\label{sec:catalogue}
For later reference, all triple systems used as examples are defined here. Their properties are established in Sections~\ref{sec:thmA}--\ref{sec:examples}, and Table~\ref{tab:signs} summarizes them.

\begin{enumerate}[label=\textnormal{(E\arabic*)},leftmargin=2.7em,itemsep=0.3em]
\item\label{E:fano} \emph{The Fano plane} $PG(2,2)$: points $\F_2^3\setminus\{0\}$, blocks $\{a,b,a+b\}$. In the binary labelling $1,\dots,7$ its lines are $\{1,2,3\},\{1,4,5\},\{1,6,7\},\{2,4,6\},\{2,5,7\},\{3,4,7\},\{3,5,6\}$. More generally $PG(m-1,2)$ has points $\F_2^m\setminus\{0\}$ and the same blocks.
\item\label{E:latin} \emph{Latin systems.} For a finite $\F_2$-vector space $H$ let $T(H)$ be the PSTS with points $H\times\{1,2,3\}$ and blocks
\begin{equation}\label{eq:latin}
\{(a,1),(b,2),(a+b,3)\},\qquad a,b\in H .
\end{equation}
It has $3|H|$ points and $|H|^2$ blocks, and every point lies on $|H|$ blocks. Let $T^*(H)$ be obtained from $T(H)$ by deleting the three points $(0,\nu)$ together with the blocks through them; its blocks are \eqref{eq:latin} with $a,b,a+b$ all nonzero, i.e.\ with $a\ne b$ both nonzero.
\begin{itemize}[leftmargin=1.5em]
\item $\Sigma_k:=T(\F_2^{\,k+1})$, $k\ge0$. Thus $\Sigma_0=T(\F_2)$ is the \emph{Pasch configuration} (Figure~\ref{fig:pasch}), $\Sigma_1$ has $12$ points and $16$ blocks, $\Sigma_2$ has $24$ points and $64$ blocks; $T(0)$ is a single block.
\item The \emph{$3\times3$ grid} is $T^*(\F_2^{\,2})$: nine points $(a,\nu)$, arranged with rows $\nu$ and columns $a\in\F_2^2\setminus\{0\}$, and six blocks, the transversals of the $3\times3$ array, that is, the supports of the monomials of a $3\times3$ determinant. To recover the usual row--column model, take the three even permutations as rows and the three odd permutations as columns. Two permutations of opposite parity agree in exactly one position.
\item $H_{21}:=T^*(\F_2^{\,3})$: $21$ points and $42$ blocks. Identifying $\F_2^3\setminus\{0\}$ with the Fano plane, its blocks are $\{(a,1),(b,2),(a\wedge b,3)\}$, $a\ne b$.
\end{itemize}
\item\label{E:G2} \emph{Grassmannian systems} $G_2(m)$, $m\ge3$: points are the $2$-subsets $ij$ of $\{1,\dots,m\}$, blocks are the triples $\{ij,ik,jk\}$. Two points are collinear if and only if they share an index. $G_2(4)\cong\Sigma_0$ is the Pasch configuration and $G_2(5)$ is the \emph{Desargues configuration}.
\item\label{E:GQ} \emph{Generalized quadrangles of order $(2,t)$}, $t=1,2,4$ \cite{PayneThas}.
\begin{itemize}[leftmargin=1.5em]
\item
For $t=1$ this is the $3\times3$ grid.
\item
For $t=2$ we use Sylvester's model of $W(2)$ \cite[6.1.1]{PayneThas}: points are the $15$ pairs $ab$ from $\{1,\dots,6\}$, blocks the $15$ synthemes $\{ab,cd,ef\}$ (partitions into three pairs).
\item
For $t=4$ we use the model of $Q^-(5,2)$ in \cite[6.1.3]{PayneThas}: the $27$ points are $x_i$, $y_i$ ($1\le i\le 6$) and $z_{ij}$ ($1\le i<j\le6$), and the $45$ blocks are the $15$ synthemes $\{z_{ab},z_{cd},z_{ef}\}$ and the $30$ triples $\{x_i,y_j,z_{ij}\}$, $i\ne j$, with the convention $z_{ji}=z_{ij}$ for the point labels.
\end{itemize}
\item\label{E:AG} \emph{Affine systems.} $AG(2,3)$ has the nine points of $\F_3^2$ and its twelve lines; $AG^-(2,3)$ is obtained by deleting the three lines of one parallel class (a $9_3$ configuration).
\item\label{E:cliff} \emph{Clifford systems.} Let $A_1,\dots,A_p$ be symmetric $2q\times2q$ signed matchings (Section~\ref{sec:localgraphs}) whose supports are pairwise disjoint. The system $C(A_1,\dots,A_p)$ has points $x_1,\dots,x_p,y_1,\dots,y_{2q}$ and blocks $\{x_i,y_a,y_c\}$ for $(A_i)_{ac}\ne0$; it carries the decoration $\delta(x_i,y_a,y_c)=(A_i)_{ac}$.
\item\label{E:fischer} \emph{Symplectic Fischer spaces of classical groups}: the systems $W(D_m)$, $Sp(2n,2)$, $O^\pm(2n,2)$ and $W(E_8)$ of Example~\ref{ex:fischer}.
\end{enumerate}
For a further $\F_2$-vector space $A$ one has $T(H)\otimes A\cong T(H\oplus A)$ in the sense of Definition~\ref{def:tensor}, via $((a,\nu),x)\mapsto((a,x),\nu)$; since $G_2(4)\cong T(\F_2)$, this gives $\Sigma_k\cong G_2(4)\otimes\F_2^{\,k}$.

\subsection{The algebra}
Let $\alg=\fie^n$ with basis $e_1,\dots,e_n$ and inner product $\scal{e_i}{e_j}=\delta_{ij}$, and define $\alg^\delta(G)$ by \eqref{eq:mult-intro}; in particular $e_i\circ e_i=0$. The structure constants are symmetric in all three indices, so the inner product is \emph{invariant} (or \emph{associative}):
\begin{equation}\label{eq:fischer-1}
\scal{x\circ y}{z}=\scal{x}{y\circ z}
\end{equation}
for all $x,y,z$. In other words, $\alg^\delta(G)$ is a \emph{metrized} commutative algebra, and every $L(x)$ is self-adjoint. Moreover
\begin{equation}\label{eq:fischer-2}
\tr L(x)=0,
\end{equation}
i.e.\ the algebra is \emph{exact}, since invariance gives
\begin{equation}\label{eq:fischer-3}
\scal{L(x)e_i}{e_i}=\scal{x}{e_i\circ e_i}=0
\end{equation}
for each $i$. Changing the sign of a basis vector $e_i$ changes $\delta$ on the blocks through $i$ but changes no Pasch sign; so Pasch signs are invariants of the algebra with its distinguished basis. A direct computation shows that block idempotents satisfy
\begin{equation}\label{eq:fischer-4}
c_b\circ c_b=c_b, \qquad\scal{c_b}{c_b}=\tfrac34.
\end{equation}
\medskip

\begin{lemma}\label{lem:basic}
Let $G$ be a PSTS and $\delta$ a decoration.
\begin{enumerate}[label=\textnormal{(\alph*)}]
\item For every point $i$ and every block $\{i,j,k\}$ through $i$, the plane $\fie\{e_j,e_k\}$ is invariant under $L(e_i)$, and in the basis $e_j,e_k$
\begin{equation}\label{eq:basic-1}
L(e_i)\big|_{\fie\{e_j,e_k\}}=\delta(i,j,k)\begin{pmatrix}0&1\\ 1&0\end{pmatrix}.
\end{equation}
Moreover $L(e_i)e_m=0$ whenever $m$ is not collinear with $i$. Consequently $L(e_i)$ has the eigenvalues $1$ and $-1$, each with multiplicity $r(i)$, and the eigenvalue $0$ with multiplicity $n-2r(i)$.
\item For all $x,y\in\alg^\delta(G)$,
\begin{equation}\label{eq:basic-2}
\tr\bigl(L(x)L(y)\bigr)=2\sum_{i=1}^n r(i)\,x_iy_i .
\end{equation}
In particular, in characteristic zero the trace form $\tr(L(x)L(y))$ is proportional to the inner product if and only if $G$ is regular. In that case $\tr L(x)^2=2r\scal{x}{x}$ (in any characteristic under consideration). In positive characteristic proportionality is equivalent to equality of the replication numbers in $\fie$.
\end{enumerate}
\end{lemma}
\begin{proof}
(a) If $\{i,j,k\}$ is a block, then $e_i\circ e_j=\delta(i,j,k)e_k$ and $e_i\circ e_k=\delta(i,j,k)e_j$ by \eqref{eq:mult-intro}, which yields the matrix. The planes $\fie\{e_j,e_k\}$ belonging to different blocks through $i$ are spanned by disjoint sets of basis vectors, since two blocks through $i$ meet only in $i$. On each plane the matrix has eigenvalues $\pm1$, and the remaining $n-2r(i)$ basis vectors are killed.

(b) By bilinearity it suffices to compute $\tr\bigl(L(e_i)L(e_j)\bigr)$. For $i=j$, part (a) gives $\tr L(e_i)^2=2r(i)$. For $i\neq j$, the operator $L(e_i)L(e_j)$ sends a basis vector $e_m$ either to $0$ or to $\pm e_{l\wedge i}$, where $l=m\wedge j$. If we had $l\wedge i=m$, the pair $\{m,l\}$ would lie in the two blocks $\{m,j,l\}$ and $\{m,i,l\}$, forcing $i=j$. Therefore $L(e_i)L(e_j)$ has zero diagonal and zero trace.
\end{proof}

\subsection{Multiplication operators as signed graphs}\label{sec:localgraphs}
Lemma~\ref{lem:basic}(a) says that $L(e_k)$ is, up to signs, the adjacency matrix of a matching. This extends from basis vectors to arbitrary elements and gives a dictionary between the multiplication operators of $\alg^\delta(G)$ and spectral theory of signed graphs. It uses no Pasch condition and holds for every PSTS and every decoration.

\begin{definition}\label{def:localgraph}
Let $G=(P,\B)$ be a PSTS and $S\subseteq P$ a set of points. The \emph{local graph} $\Gamma_S$ of $G$ at $S$ is the graph on the vertex set $P$ in which two distinct points $i,j$ are adjacent if they are collinear and $i\wedge j\in S$; the edge $ij$ is then \emph{coloured} by $i\wedge j$. Equivalently, every block $\{i,j,k\}$ with $k\in S$ contributes the edge $ij$ of colour $k$.
\end{definition}

Because two points lie on at most one block, the colour of an edge is well defined, and the edges of a given colour $k$ form a matching $M_k$: the graph of the partial involution $i\mapsto k\wedge i$, i.e.\ of the translation by $k$ in the Steiner quasigroup $(P,\wedge)$ when $G$ is a Steiner triple system \cite[Section~2]{Fox2022}. Thus $\Gamma_S$ is the edge-disjoint union of the matchings $M_k$, $k\in S$, and its colouring is proper. A decoration and a choice of weights on the colours turn $\Gamma_S$ into a weighted signed graph in the sense of \cite{Zaslavsky1982}.

\begin{definition}\label{def:adjacency}
Let $\delta$ be a decoration of $G$, $S\subseteq P$, and $x=(x_s)_{s\in S}$ weights, $x_s\in\fie$. The \emph{weighted signed adjacency matrix} of $\Gamma_S$ is the symmetric $n\times n$ matrix $A_\delta(\Gamma_S;x)$ with entries
\begin{equation}\label{eq:adjacency-1}
A_\delta(\Gamma_S;x)_{ij}=
\begin{cases}
x_s\,\delta(i,j,s), & \text{if $ij$ is an edge of $\Gamma_S$ of colour $s=i\wedge j$},\\
0, & \text{otherwise.}
\end{cases}
\end{equation}
For unit weights, $x_s=1$ for all $s\in S$, we write $A_\delta(\Gamma_S)$, the \emph{signed adjacency matrix}; for $\delta\equiv1$ this is the ordinary adjacency matrix $A(\Gamma_S)$. The same notation is used for subgraphs, e.g.\ $A_\delta(M_k)$ and $A_\delta(\Gamma_b^\circ)$. Clearly
\begin{equation}\label{eq:A-linear}
A_\delta(\Gamma_S;x)=\sum_{s\in S}x_s\,A_\delta(M_s).
\end{equation}
\end{definition}

A square matrix is a \emph{signed matching} if its entries lie in $\{0,\pm1\}$, it is symmetric, it has zero diagonal, and each row contains at most one nonzero entry; equivalently, it is $A_\delta(M)$ for a matching $M$ with signed edges.

\begin{theorem}[Algebras and signed graphs]\label{thm:bridge}
\begin{enumerate}[label=\textnormal{(\alph*)},leftmargin=2em]
\item Let $G$ be a PSTS and $\delta$ a decoration. For every $S\subseteq P$ and every $x=\sum_{k\in S}x_ke_k$, in the basis $(e_i)$,
\begin{equation}\label{eq:bridge-1}
L(x)=A_\delta(\Gamma_S;x).
\end{equation}
In particular $L(e_k)=A_\delta(M_k)$ for every point $k$, and the linearity of $L$ is \eqref{eq:A-linear}.
\item Conversely, let $\alg$ be a commutative algebra over $\fie$ with an invariant symmetric bilinear form and an orthonormal basis $(e_i)$ in which every $L(e_k)$ is a signed matching. Then $\alg=\alg^\delta(G)$ for a unique PSTS $G$ and decoration $\delta$: the blocks are the triples $\{i,j,k\}$ with $\scal{e_i\circ e_j}{e_k}\ne0$, and $\delta(i,j,k)=\scal{e_i\circ e_j}{e_k}$.
\item For a set of points $X$, let $D_X$ change the signs of the $e_i$ with $i\in X$, and let $\delta^X$ be obtained from $\delta$ by changing the signs of the blocks meeting $X$ in an odd number of points. Then
\begin{equation}\label{eq:bridge-2}
D_X\,A_\delta(\Gamma_S;x)\,D_X=A_{\delta^X}(\Gamma_S;D_Xx);
\end{equation}
for unit weights and $S\cap X=\emptyset$ this is the switching of the signed graph $\Gamma_S$ at $X$ \cite{Zaslavsky1982}.
\item If $c$ is a nonzero idempotent of $\alg^\delta(G)$ with support $S$, then the Peirce spectrum of $c$ is the spectrum of the signed graph $\Gamma_S$ weighted by $c$ itself, and $c$ is an eigenvector of its own weighted adjacency matrix:
\begin{equation}\label{eq:bridge-3}
\spec L(c)=\spec A_\delta(\Gamma_S;c),\qquad A_\delta(\Gamma_S;c)\,c=c .
\end{equation}
\end{enumerate}
\end{theorem}
\begin{proof}
(a) By \eqref{eq:mult-intro},
\begin{equation}\label{eq:bridge-4}
L(x)e_i=\sum_{k\in S}x_k\,e_k\circ e_i=\sum_{\substack{k\in S\\ k\text{ collinear with }i}}x_k\,\delta(i,k,k\wedge i)\,e_{k\wedge i},
\end{equation}
and the terms of the last sum are in bijection with the edges of $\Gamma_S$ at $i$, the edge $\{i,k\wedge i\}$ of colour $k$ contributing $x_k\,\delta(i,k,k\wedge i)$. This is the $i$th column of $A_\delta(\Gamma_S;x)$.

(b) Put $\gamma_{ijk}=\scal{e_i\circ e_j}{e_k}$. Commutativity and invariance make $\gamma$ symmetric in all three indices, and $\gamma_{kij}$ is the $(i,j)$ entry of $L(e_k)$. Since every $L(e_k)$ has zero diagonal, $\gamma_{ijk}\neq0$ forces $i,j,k$ to be distinct; its entries give $\gamma_{ijk}\in\{0,\pm1\}$. If $\gamma_{ijk}$ and $\gamma_{ijk'}$ are both nonzero, then row $j$ of $L(e_i)$ has nonzero entries in the columns $k$ and $k'$, so $k=k'$. It follows that the triples with $\gamma_{ijk}\ne0$ form a PSTS $G$, and $e_i\circ e_j=\sum_k\gamma_{ijk}e_k$ is \eqref{eq:mult-intro} with $\delta=\gamma$.

(c) The entry at the edge $ij$ of colour $k$ is multiplied by $(-1)^{\varepsilon(i)+\varepsilon(j)}$ on the left, where $\varepsilon$ is the indicator of $X$; on the right, $\delta$ changes by $(-1)^{\varepsilon(i)+\varepsilon(j)+\varepsilon(k)}$ and the weight $x_k$ by $(-1)^{\varepsilon(k)}$.

(d) Apply (a) to $x=c$; the second identity is $c\circ c=c$.
\end{proof}

Thus the eigenvalues, eigenvectors and powers of multiplication operators of $\alg^\delta(G)$ are those of weighted signed graphs. For instance, entries of $L(x)^q$ are signed weighted counts of walks of length $q$, Lemma~\ref{lem:basic}(b) counts closed walks of length $2$, and gauge equivalence (Section~\ref{sec:signs}) acts by switching with the corresponding changes of the colour weights. The symmetry of $A_\delta(\Gamma_S;x)$ is the invariance of the inner product. Part (b) shows that the setting is canonical. Indeed, for a general commutative metrized algebra with an orthonormal basis, $L(e_k)$ is an arbitrary symmetric matrix, and the triple system appears precisely when every $L(e_k)$ is a signed matching. Signed adjacency matrices with few distinct eigenvalues are a classical topic of spectral graph theory \cite{BrouwerHaemers}; in the present setting Theorem~\ref{thm:conv} is a statement of this kind, about the signed graphs $\Gamma_b$.

\begin{proposition}\label{prop:localgraph}
For every block $b=\{i,j,k\}$ and every decoration $\delta$, $2\,\delta(b)\,L(c_b)=A_\delta(\Gamma_b)$.
\end{proposition}
\begin{proof}
$2\,\delta(b)\,c_b=e_i+e_j+e_k$; apply Theorem~\ref{thm:bridge}(a) with $S=b$ and unit weights.
\end{proof}

Three cases of Theorem~\ref{thm:bridge} are relevant here.
\begin{enumerate}[label=\textnormal{(\roman*)},leftmargin=2.2em]
\item \emph{One point}, $S=\{k\}$: $\Gamma_S=M_k$ is a matching with $r(k)$ edges, and $L(e_k)=A_\delta(M_k)$ is a signed matching. This is Lemma~\ref{lem:basic}(a).
\item \emph{Two points}, $S=\{k,l\}$: $\Gamma_S=M_k\cup M_l$ has maximal degree $2$, and its colouring alternates, so its components are paths and even cycles. A $4$-cycle $i_1i_2i_3i_4$ in it corresponds to the blocks $\{k,i_1,i_2\},\{l,i_2,i_3\},\{k,i_3,i_4\},\{l,i_4,i_1\}$, that is, to a Pasch configuration containing $k$ and $l$ but no block through both. For a Steiner triple system and collinear $k,l$, the restriction of $\Gamma_S$ to $P\setminus\{k,l,k\wedge l\}$ is the classical \emph{cycle graph} $C_{kl}$, a $2$-regular graph all of whose cycles have even length at least $4$; it is the basis of cycle switching of Steiner triple systems \cite{GrannellGriggsMurphy1999,KaskiMakinenOstergard2011,ErskineGriggs2025}.
\item \emph{A block}, $S=b$ and $x=c_b$: $\Gamma_b$ consists of the triangle $b$ and the graph $\Gamma_b^\circ$ on the remaining points. By Proposition~\ref{prop:localgraph}, $2\,\delta(b)\,L(c_b)=A_\delta(\Gamma_b)$, which is the starting point of Section~\ref{sec:converse}. For a Steiner triple system, $\Gamma_b^\circ$ is the cubic graph on $P\setminus b$ with the $3$-edge-colouring given by the three $1$-factors $M_i,M_j,M_k$, $b=\{i,j,k\}$, introduced by Goedgebeur and \"Osterg\aa rd \cite{GoedgebeurOstergard2022} in connection with cycle switching and the classification of Steiner triple systems \cite{KaskiOstergard2004}; the union of two of its colour classes is the cycle graph of the corresponding pair of points of $b$. For a partial system $\Gamma_b^\circ$ is subcubic, and its degree at a point $l$ is the number of points of $b$ that $l$ sees.
\end{enumerate}
The two- and three-point graphs see a Pasch configuration $\Omega$ differently. Every $4$-cycle in a Steiner triple system arises from the cycle graphs of exactly three pairs of points \cite{ErskineGriggs2025}, namely the three pairs of points of $\Omega$ that do not lie on a common block of $\Omega$. In the local graph $\Gamma_{b'}$ of each of the four blocks $b'\in\Omega$, by contrast, $\Omega$ appears as a triangle with three different colours, spanned by the three points of $\Omega$ outside $b'$; this is how Pasch configurations enter the spectrum of $c_b$ (Theorem~\ref{thm:A}).

\begin{figure}[ht]
\centering
\begin{tikzpicture}[scale=0.95,
  v/.style={circle,fill=black,inner sep=1.3pt},
  lab/.style={font=\scriptsize},
  c34/.style={blue!70!black,very thick}, c35/.style={green!50!black,very thick}, c45/.style={orange!85!black,very thick}]
\begin{scope}[shift={(0,0)}]
  \node[v,label={[lab]above:$34$}] (x) at (90:1) {};
  \node[v,label={[lab]below left:$35$}] (y) at (210:1) {};
  \node[v,label={[lab]below right:$45$}] (z) at (330:1) {};
  \draw[c45] (x)--(y); \draw[c35] (x)--(z); \draw[c34] (y)--(z);
  \node[font=\small] at (0,-1.6) {$C_3^{(b)}$, $b=345$};
\end{scope}
\begin{scope}[shift={(3.6,0)}]
  \node[v,label={[lab]above:$13$}] (x) at (90:1) {};
  \node[v,label={[lab]below left:$14$}] (y) at (210:1) {};
  \node[v,label={[lab]below right:$15$}] (z) at (330:1) {};
  \draw[c34] (x)--(y); \draw[c35] (x)--(z); \draw[c45] (y)--(z);
  \node[font=\small] at (0,-1.6) {Pasch on $1345$};
\end{scope}
\begin{scope}[shift={(7.2,0)}]
  \node[v,label={[lab]above:$23$}] (x) at (90:1) {};
  \node[v,label={[lab]below left:$24$}] (y) at (210:1) {};
  \node[v,label={[lab]below right:$25$}] (z) at (330:1) {};
  \draw[c34] (x)--(y); \draw[c35] (x)--(z); \draw[c45] (y)--(z);
  \node[font=\small] at (0,-1.6) {Pasch on $2345$};
\end{scope}
\begin{scope}[shift={(10.2,0)}]
  \node[v,label={[lab]above:$12$}] (x) at (0,0) {};
  \node[font=\small] at (0,-1.6) {$\psi(b)=1$};
\end{scope}
\begin{scope}[shift={(3.2,-2.5)}]
  \draw[c34] (0,0)--(0.6,0); \node[lab,right] at (0.6,0) {colour $34$};
  \draw[c35] (2.4,0)--(3.0,0); \node[lab,right] at (3.0,0) {colour $35$};
  \draw[c45] (4.8,0)--(5.4,0); \node[lab,right] at (5.4,0) {colour $45$};
\end{scope}
\end{tikzpicture}
\caption{The local graph $\Gamma_b$ of the block $b=345$ in the Desargues configuration $G_2(5)$ (Example~\ref{ex:desargues-local}). An edge $xy$ has the colour $x\wedge y\in b$. The two coloured triangles are the auxiliary triples of the two Pasch configurations through $b$, and the isolated point $12$ is the complementary pair of $b$.}
\label{fig:desargues-local}
\end{figure}
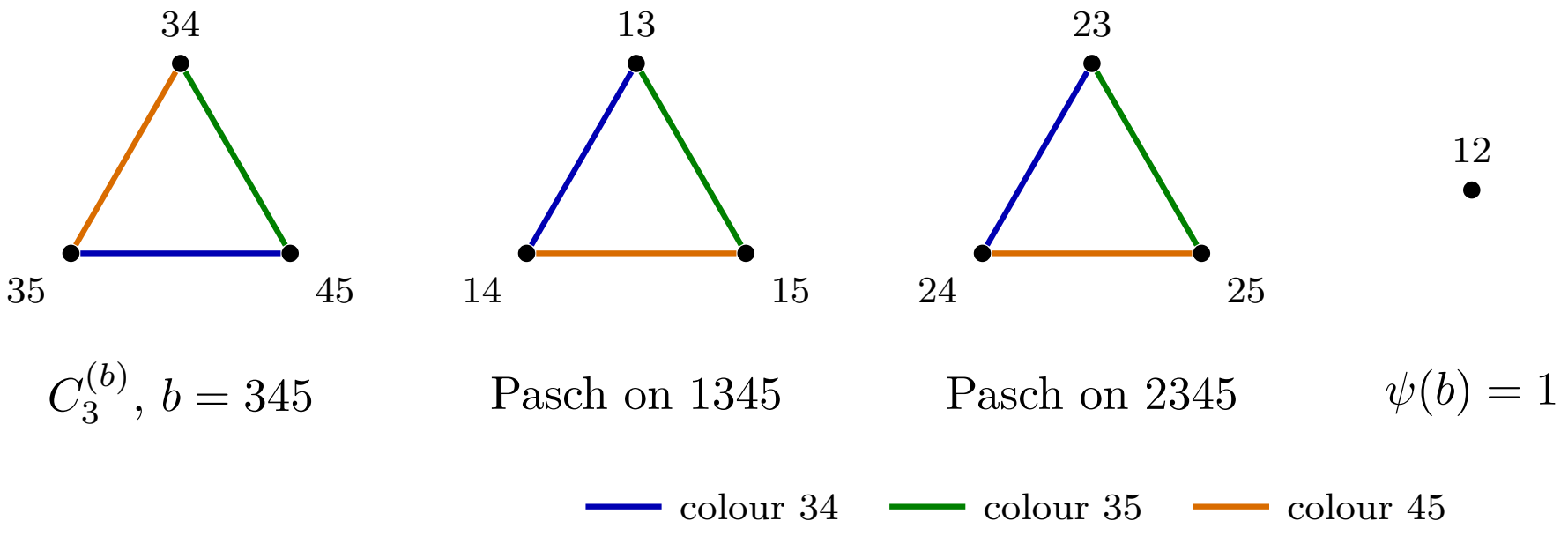

\begin{example}[The Desargues configuration]\label{ex:desargues-local}
Let $G=G_2(5)$ \ref{E:G2}; we write $pq$ for its points and $pqr$ for the block $\{pq,pr,qr\}$. Each $4$-subset of $\{1,\dots,5\}$ carries a Pasch configuration, formed by its four $3$-subsets, so $G$ has five Pasch configurations and every block lies in two of them.

Take $b=345=\{34,35,45\}$; its points are the three colours of $\Gamma_b$. A point $pq$ with $p\in\{1,2\}$ and $q\in\{3,4,5\}$ sees just the two points of $b$ containing $q$, so it has degree $2$ in $\Gamma_b^\circ$, and its edges are coloured by these two points. For instance, the block $134$ yields the edge $13$--$14$ of colour $34$. Hence (Figure~\ref{fig:desargues-local})
\begin{equation}\label{eq:desargues-local-1}
\Gamma_b=C_3^{(b)}\ \cup\ \{13,14,15\}\ \cup\ \{23,24,25\}\ \cup\ \{12\},
\end{equation}
where $C_3^{(b)}$ is the triangle of $b$ itself, the next two components are triangles carrying all three colours, and $12$ is isolated. The triangle $\{p3,p4,p5\}$, $p=1,2$, is the auxiliary triple of the Pasch configuration on $\{p,3,4,5\}$, and the isolated point $12$ is the complementary pair of $345$: it is the only point collinear with no point of $b$. So $b$ has type $(\pi,\mu,\psi)=(2,0,1)$.

By Theorem~\ref{thm:bridge}, $2\,\delta(b)\,L(c_b)$ is the signed adjacency matrix of $\Gamma_b$, so its spectrum is read off from the components. The triangle $C_3^{(b)}$ has all three signs $\delta(b)$ and contributes $1,-\tfrac12,-\tfrac12$ to the Peirce spectrum of $c_b$; the isolated point contributes $0$. On the triangle $\{p3,p4,p5\}$ the product of the three edge signs is $\delta(b)\,\kappa_\delta(\Omega_p)$, where $\Omega_p$ is the Pasch configuration on $\{p,3,4,5\}$ and $\kappa_\delta(\Omega_p)$ its Pasch sign; by \ref{F3} (or directly) it contributes $1,-\tfrac12,-\tfrac12$ if $\kappa_\delta(\Omega_p)=+1$, and $-1,\tfrac12,\tfrac12$ if $\kappa_\delta(\Omega_p)=-1$. This is Theorem~\ref{thm:A} for $(\pi,\mu,\psi)=(2,0,1)$: the multiplicities of $1,-1,-\tfrac12,\tfrac12,0$ are $1+\nu$, $2-\nu$, $2+2\nu$, $4-2\nu$, $1$, with $\nu=\nu_\delta(b)\in\{0,1,2\}$.
\end{example}

\begin{remark}\label{rem:localgraph-lit}
In the literature on Steiner triple systems the graphs in (ii) and (iii) are used as combinatorial tools, in particular for switching and classification; see also \cite{CavenaghGriggs2017} for trades all of whose blocks contain one of three fixed points. The authors are not aware of earlier work in which they carry signs, or in which their adjacency matrices are identified with multiplication operators of an algebra. In the algebras $S_\beta(\fie,\B)$ attached to a Steiner triple system in \cite{Fox2022}, where $e_i\circ e_i=e_i$ and $e_i\circ e_j=\alpha(e_i+e_j)+\beta e_{i\wedge j}$, the term $\beta e_{i\wedge j}$ is again given by the matching $M_i$ (here $\alpha,\beta\in\fie$ are parameters), but there the basis vectors are idempotents, whereas here they are square-zero. A different passage from graphs to algebras, producing axial algebras together with their automorphism groups, is studied by Cuypers \cite{Cuypers2026}.
\end{remark}

\section{Pasch-closed systems}\label{sec:thmA}

\begin{lemma}[Local form of Pasch-closedness]\label{lem:local}
A PSTS is Pasch-closed if and only if any two blocks $\{i,j,k\}$ and $\{i,l,m\}$ meeting in a point $i$ satisfy, after possibly exchanging $l$ and $m$, one of the following:
\begin{enumerate}[label=\textnormal{(P\arabic*)}]
\item\label{P1} none of $j,k$ is collinear with any of $l,m$;
\item\label{P2} $j\wedge l$ and $k\wedge m$ are defined and equal, while $j,m$ are not collinear and $k,l$ are not collinear.
\end{enumerate}
\end{lemma}
Thus a single collinearity between the two blocks away from their intersection forces a Pasch configuration. The four pairs $\{j,l\},\{j,m\},\{k,l\},\{k,m\}$ will be called the \emph{cross pairs} of the two blocks.
\begin{proof}
Suppose $G$ is Pasch-closed, and that some cross pair, say $\{j,l\}$, is collinear, with $s=j\wedge l$. The blocks $\{i,j,k\}$, $\{i,l,m\}$, $\{j,l,s\}$ form a triangle with vertices $i,j,l$ and outer points $k,m,s$, so $\{k,m,s\}$ is a block by (T), i.e.\ $k\wedge m=s=j\wedge l$. If $j$ were collinear with $m$, it would see all three points of the block $\{i,l,m\}$, contradicting (S); similarly $k$, which is collinear with $i$ and $m$, cannot be collinear with $l$. This is \ref{P2}; if no cross pair is collinear we have \ref{P1}.

Conversely, assume the local condition. If a point $l$ were collinear with all three points of a block $\{i,j,k\}$, then for the blocks $\{i,j,k\}$ and $\{i,l,i\wedge l\}$ the two cross pairs $\{j,l\}$ and $\{k,l\}$ would both be collinear; they share the point $l$, so neither \ref{P1} nor \ref{P2} holds. This proves (S). For (T), let $i,j,l$ be the vertices of a triangle with sides $\{i,j,k\}$, $\{i,l,m\}$ and $\{j,l,s\}$. For the first two blocks the cross pair $\{j,l\}$ is collinear, so \ref{P2} holds and $k\wedge m=j\wedge l=s$: the outer points $k,m,s$ form a block.
\end{proof}

Recall from Section~\ref{sec:prelim} that $\Pst(b)$ is the set of Pasch configurations through a block $b$, written as in \eqref{eq:Pasch}, and that $\{l,m,s\}$ is the auxiliary triple of such a configuration; its points are called \emph{auxiliary points}. By (S), every point outside $b$ is collinear with $0$, $1$ or $2$ points of $b$; the next lemma describes the last two cases.

\begin{lemma}\label{lem:Pclosed}
Let $G$ be Pasch-closed and $b=\{i,j,k\}$ a block.
\begin{enumerate}[label=\textnormal{(\roman*)}]
\item\label{it:closed} In every $\Omega\in\Pst(b)$ as in \eqref{eq:Pasch}, the pairs $\{i,s\}$, $\{j,m\}$, $\{k,l\}$ are not collinear.
\item\label{it:two} A point outside $b$ is collinear with exactly two points of $b$ if and only if it lies in the auxiliary triple of some $\Omega\in\Pst(b)$.
\item\label{it:disj} Distinct members of $\Pst(b)$ have disjoint auxiliary triples.
\item\label{it:one} If a point $l$ is collinear with exactly one point $k$ of $b$, then so is $k\wedge l$.
\end{enumerate}
\end{lemma}
\begin{proof}
\ref{it:closed} The point $s$ is collinear with $j$ and $k$, hence not with $i$ by (S). Likewise $j$ is collinear with $i$ and $l$, hence not with $m$, and $k$ is collinear with $i$ and $m$, hence not with $l$.

\ref{it:two} Auxiliary points are collinear with two points of $b$ by construction, and not with three by (S). Conversely, let $l$ be collinear with two points of $b$, say $i$ and $j$, and put $m=i\wedge l$, $s=j\wedge l$. The blocks $b$, $\{i,l,m\}$, $\{j,l,s\}$ form a triangle with vertices $i,j,l$ and outer points $k,m,s$. By (T), $\{k,m,s\}$ is a block, and
\begin{equation}\label{eq:one-1}
\{b,\{i,l,m\},\{j,l,s\},\{k,m,s\}\}\in\Pst(b).
\end{equation}

\ref{it:disj} If $l$ is an auxiliary point of $\Omega\in\Pst(b)$, collinear with the points $i,j$ of $b$, then $\Omega$ contains the blocks through $i,l$ and through $j,l$. These determine the auxiliary triple $\{l,i\wedge l,j\wedge l\}$ and hence $\Omega$.

\ref{it:one} Let $m=k\wedge l$. If $m$ were collinear with $i$, say $s=i\wedge m$, then the blocks $b$, $\{k,l,m\}$, $\{i,m,s\}$ would form a triangle with vertices $k,i,m$ and outer points $j,l,s$; by (T) the point $l$ would be collinear with $j$, a contradiction. The same argument applies to $j$.
\end{proof}

\begin{figure}[ht]
\centering

\begin{tikzpicture}[scale=0.62,
  v/.style={circle,fill=black,inner sep=1.1pt},
  bp/.style={circle,draw,fill=white,inner sep=1.1pt,font=\scriptsize},
  colA/.style={blue!70!black,thick}, colB/.style={green!50!black,thick}, colG/.style={orange!85!black,thick}]
\coordinate (a) at (0,3.3); \coordinate (be) at (-0.75,2.1); \coordinate (g) at (0.75,2.1);
\draw[colG] (a)--(be); \draw[colA] (be)--(g); \draw[colB] (g)--(a);
\node[bp] at (a) {$i$}; \node[bp] at (be) {$j$}; \node[bp] at (g) {$k$};
\foreach \x/\lab in {-2.4/1, 0/2, 2.4/3}{
  \coordinate (I) at (\x,0.9); \coordinate (J) at (\x-0.7,-0.3); \coordinate (K) at (\x+0.7,-0.3);
  \draw[colA] (I)--(J); \draw[colB] (I)--(K); \draw[colG] (J)--(K);
  \node[v] at (I){}; \node[v] at (J){}; \node[v] at (K){};
  \node[font=\scriptsize,blue!60!black] at (\x,-0.75) {$T_{\lab}$};
}
\foreach \x/\st in {-3.0/colA,-2.0/colA,-0.5/colB,0.5/colB,2.0/colG,3.0/colG}{
  \draw[\st] (\x,-1.6)--(\x,-2.7); \node[v] at (\x,-1.6){}; \node[v] at (\x,-2.7){};
}
\node[font=\scriptsize,blue!70!black] at (-2.5,-3.2) {$Y_1,Y_2$};
\node[font=\scriptsize,green!50!black] at (0,-3.2) {$Y_3,Y_4$};
\node[font=\scriptsize,orange!85!black] at (2.5,-3.2) {$Y_5,Y_6$};
\end{tikzpicture}
\caption{The components of $\Gamma_b$ for a hypothetical block of type $(3,6,0)$ with two residual blocks through each point. The triangle on $b$ is followed by three auxiliary triangles $T_h$ and six residual edges $Y_t$. Blue, green and orange indicate the third points $i,j,k$, respectively. Isolated vertices would account for $\psi(b)$. The diagram illustrates Proposition~\ref{prop:decomp} and no realization by a Hsiang system is claimed.}\label{fig:decomp}
\end{figure}
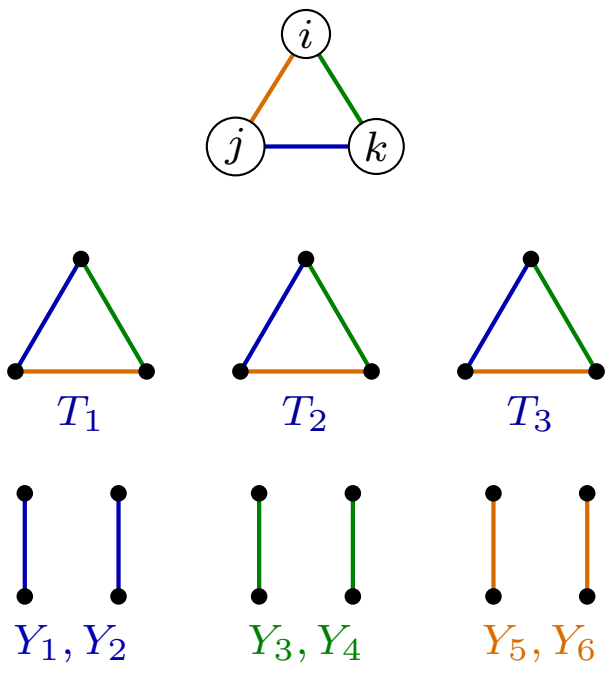

\begin{proposition}[Pasch decomposition]\label{prop:decomp}
Let $G=(P,\B)$ be Pasch-closed and $b$ a block. Let $\Omega_1,\dots,\Omega_\pi$, $\pi=\pi(b)$, be the Pasch configurations through $b$ (the elements of $\Pst(b)$), and $T_h$ the auxiliary triple of $\Omega_h$. Let $\{k_t,l_t,m_t\}$, $t=1,\dots,\mu$, $\mu=\mu(b)$, be the residual blocks of $b$, with $k_t\in b$, and put $Y_t=\{l_t,m_t\}$. Let $\Psi$ be the set of points outside $b$ collinear with no point of $b$, so that $|\Psi|=\psi(b)$. Then the point set is the disjoint union
\begin{equation}\label{eq:decomp-1}
P=b\ \sqcup\ T_1\sqcup\dots\sqcup T_\pi\ \sqcup\ Y_1\sqcup\dots\sqcup Y_\mu\ \sqcup\ \Psi .
\end{equation}
Through each point $k\in b$ pass $r(k)-1-\pi$ residual blocks. \textup{(}See Figure~\ref{fig:decomp}.\textup{)}
\end{proposition}
\begin{proof}
By (S), a point outside $b$ is collinear with $0$, $1$ or $2$ points of $b$, and by Lemma~\ref{lem:Pclosed} those collinear with two are the auxiliary points, which form disjoint triples. If $l$ is collinear only with $k\in b$, then so is $k\wedge l$, and the block $\{k,l,k\wedge l\}$ is residual, because the blocks of $\Omega\in\Pst(b)$ other than $b$ consist of a point of $b$ and two auxiliary points. Conversely, the two points of a residual block $\{k,l,m\}$, $k\in b$, are collinear only with $k$: otherwise $l$ would be auxiliary for some $\Omega$, which would then contain the block through $k$ and $l$. The sets $Y_t$ are disjoint, by the PSTS axiom for a common $k$ and because their points are collinear with only one point of $b$ otherwise. Finally, each $\Omega\in\Pst(b)$ contains exactly one block through $k$ other than $b$, and different $\Omega$ give different blocks.
\end{proof}

\begin{proof}[Proof of Theorem~\ref{thm:A}]
Write $c=c_b$ and $\eta_0=\delta(b)$. The decomposition of Proposition~\ref{prop:decomp} gives an orthogonal decomposition of $\alg^\delta(G)$ into the spans of the corresponding basis vectors, and it suffices to show that each summand is invariant under $L(c)$ and compute the spectrum there.

\emph{The block itself.} Let $b=\{i,j,k\}$. Then $L(c)e_i=\frac12(e_j+e_k)$, and similarly for $j,k$; so on $\fie\{e_i,e_j,e_k\}$ the operator is $\frac12(J-\Id)$, with $J$ the all-ones $3\times 3$ matrix, and has eigenvalues $1,-\frac12,-\frac12$.

\emph{An auxiliary triple.} Let $\Omega\in\Pst(b)$ be as in \eqref{eq:Pasch}, with signs $\eta_1=\delta(i,l,m)$, $\eta_2=\delta(j,l,s)$, $\eta_3=\delta(k,m,s)$, and $\kappa=\eta_0\eta_1\eta_2\eta_3$. By Lemma~\ref{lem:Pclosed}\,\ref{it:closed},
\begin{equation}\label{eq:decomp-2}
e_k\circ e_l=e_j\circ e_m=e_i\circ e_s=0,
\end{equation}
so the span of $e_l,e_m,e_s$ is invariant under $L(c)$. In this basis the restriction has matrix
\begin{equation}\label{eq:decomp-3}
M=\frac{\eta_0}{2}\,S,\qquad S=\begin{pmatrix}0&\eta_1&\eta_2\\ \eta_1&0&\eta_3\\ \eta_2&\eta_3&0\end{pmatrix}.
\end{equation}
One checks that
\begin{equation}\label{eq:decomp-4}
S^2=2\Id+\eta_1\eta_2\eta_3S;
\end{equation}
hence $(M-\kappa\Id)(M+\frac\kappa2\Id)=0$. The two roots are distinct (characteristic $\neq3$), so $M$ is diagonalizable, and $\tr M=0$ forces the eigenvalues $\kappa,-\frac\kappa2,-\frac\kappa2$. An eigenvector for $\kappa$ is $\eta_3e_l+\eta_2e_m+\eta_1e_s$.

\emph{A residual pair.} If $\{k,l,m\}$ is residual, $k\in b$, then $l$ and $m$ are collinear only with $k$, so
\begin{equation}\label{eq:decomp-5}
L(c)e_l=\frac12\eta_0\,\delta(k,l,m)\,e_{m}
\end{equation}
and symmetrically; the eigenvalues are $\pm\frac12$.

\emph{Isolated points.} $L(c)e_s=0$ for $s\in\Psi$.

Summing up: the block gives $\{1,-\frac12,-\frac12\}$, each positive Pasch configuration yields $\{1,-\frac12,-\frac12\}$, each negative one gives $\{-1,\frac12,\frac12\}$, each residual block yields $\{\frac12,-\frac12\}$, and $\Psi$ gives $\psi$ zeros.\  This is \eqref{eq:thmA}.
\end{proof}

\begin{remark}
In characteristic $3$ one has $\frac12=-1$ and the operator $\frac12(J-\Id)=\Id+2J$ is not diagonalizable; so the restriction on the characteristic is needed. The explicit invariant summands above show that the spectra in Theorem~\ref{thm:A} and Corollary~\ref{thm:C} are the same over every field of characteristic $\neq2,3$.
\end{remark}

\subsection{Examples and constructions}\label{sec:constructions}
The following observations show that Pasch-closed systems are plentiful; they also explain why a classification is only reasonable under further conditions, such as those of Section~\ref{sec:thmB}. Recall that a PSTS is \emph{triangle-free} if no three blocks form a triangle, i.e.\ if its point--block incidence graph has girth at least $8$ (a $6$-cycle in the incidence graph is the same thing as a triangle).

\begin{proposition}\label{prop:constructions}
\begin{enumerate}[label=\textnormal{(\alph*)},leftmargin=2em]
\item Every triangle-free PSTS is Pasch-closed. Examples are the generalized $m$-gons with $m\ge4$ with three points on each line \cite{VanMaldeghem}, in particular the generalized quadrangles of order $(2,t)$ \cite{PayneThas}, and the PSTS whose incidence graph is a tree; these form the first class of examples in \cite[p.~568]{Neumaier}.
\item If $G$ is Pasch-closed and $X$ is a set of points, then the system on $P\setminus X$ formed by the blocks disjoint from $X$ is Pasch-closed. Disjoint unions of Pasch-closed systems are Pasch-closed.
\item Let $G_1$ and $G_2$ be PSTS on point sets $P_1,P_2$ such that $P_1\cap P_2$ is either a single point, or a block of both $G_1$ and $G_2$. Then the union $G_1\cup G_2$ (points $P_1\cup P_2$, blocks those of $G_1$ and of $G_2$) is a PSTS, and it is Pasch-closed if and only if $G_1$ and $G_2$ are.
\end{enumerate}
\end{proposition}
\begin{proof}
(a) Axiom (T) is void. If a point $l$ were collinear with all three points of a block $\{i,j,k\}$, the blocks $\{i,j,k\}$, $\{l,i,l\wedge i\}$ and $\{l,j,l\wedge j\}$ would form a triangle with vertices $i,j,l$; so (S) holds as well.

(b) Axiom (S) passes to subsystems. If three blocks disjoint from $X$ form a triangle, its outer points lie outside $X$, and the block through them, which exists in $G$ by (T), is disjoint from $X$. The second assertion is clear.

(c) Two points of $P_1\cup P_2$ lie on a common block only inside $P_1$ or inside $P_2$, so $G_1\cup G_2$ is a PSTS, and a point of $P_1\setminus P_2$ is not collinear with any point of $P_2\setminus P_1$. A block of $G_1$ and a block of $G_2$ can meet only in $P_1\cap P_2$. Suppose three blocks form a triangle and not all of them belong to the same $G_\nu$; then one of them, $b$ say, belongs to one $G_\nu$ only and meets the other two in two different points of $P_1\cap P_2$. This is impossible if $P_1\cap P_2$ is a point, and if $P_1\cap P_2$ is a block $c$, it forces $b=c$, a contradiction. Therefore every triangle lies in $G_1$ or in $G_2$, together with its outer points, and (T) for $G_1\cup G_2$ is equivalent to (T) for $G_1$ and $G_2$. Finally, if a point $l$ sees all three points of a block $b$ of $G_1$, say, and $l\notin P_1$, then these three points lie in $P_1\cap P_2$, so $b=c$ is a block of $G_2$; thus (S) for $G_1\cup G_2$ reduces to (S) for $G_1$ and $G_2$. The converse follows from (b).
\end{proof}

\section{The converse: a spectral characterization of Pasch-closedness}\label{sec:converse}

It remains to prove (b)$\Rightarrow$(a) in Theorem~\ref{thm:conv}. Fix a block $b$ and delete the triangle on $b$ from $\Gamma_b$, leaving $\Gamma_b^\circ$. Its edge signs can be prescribed independently. The spectral hypothesis forces every signing of each component to have all eigenvalues in $\{0,\pm1,\pm2\}$.

The first step is graph-theoretic. We read $A(A^2-I)(A^2-4I)=0$ entrywise as an identity between walk counts. Together with the Perron--Frobenius theorem this leaves only $K_1,K_2,C_3$ and two exceptional trees, $\tilde D_5$ and $\tilde E_6$ (Section~\ref{sec:smallgraphs}). The first three components characterize Pasch-closedness. The two trees pass every spectral test at $b$, since switching removes all edge signs in a tree. Each has a vertex $l$ seeing all three points of $b$. In the second step we change to a block through $l$ and show that the component restrictions there are incompatible with either tree (Section~\ref{sec:twotrees}).

\subsection{The graph of a block}
Let $b$ be a block of a PSTS $G$, and let $\Gamma_b$ be the local graph of $G$ at (the point set of) $b$, as in Definition~\ref{def:localgraph}: two distinct points $l,m$ are adjacent if they are collinear and $l\wedge m\in b$, and the edge $lm$ is coloured by $l\wedge m$. Equivalently, every block $\{k,l,m\}$ with $k\in b$ contributes the edge $lm$ of colour $k$.

The three points of $b$ span a triangle of $\Gamma_b$ (the block $b$ itself contributes its three edges), and this triangle is a connected component. Indeed, if a point $l\notin b$ were adjacent to $i\in b$, then $l\wedge i\in b$, which forces $l\in b$. We denote by $\Gamma_b^\circ$ the graph obtained from $\Gamma_b$ by deleting this triangle. Every block meeting $b$ in exactly one point $k$ contributes one edge of $\Gamma_b^\circ$, of colour $k$; different blocks contribute different edges, and blocks disjoint from $b$ contribute nothing.

\begin{lemma}\label{lem:Gamma}
Let $b$ be a block of $G$.
\begin{enumerate}[label=\textnormal{(\roman*)}]
\item The colouring of $\Gamma_b^\circ$ is proper: two edges at a common vertex have different colours. In particular every vertex of $\Gamma_b^\circ$ has degree at most $3$, and it has degree $3$ if and only if it is collinear with all three points of $b$.
\item For every decoration $\delta$,
\begin{equation}\label{eq:Gamma-1}
2\,\delta(b)\,L(c_b)=A_\delta(\Gamma_b),
\end{equation}
the signed adjacency matrix of Definition~\ref{def:adjacency}, the edge $lm$ carrying the sign $\delta(l,m,l\wedge m)$.
\item The three edges of the triangle $b$ carry the sign $\delta(b)$, while the signs of the edges of $\Gamma^\circ_b$ can be prescribed arbitrarily by a suitable choice of $\delta$.
\end{enumerate}
\end{lemma}
\begin{proof}
(i) Two edges $lm$ and $lm'$ of the same colour $k$ would come from blocks $\{k,l,m\}$ and $\{k,l,m'\}$ containing the pair $\{k,l\}$, so $m=m'$.
(ii) This is Proposition~\ref{prop:localgraph}.
(iii) The first assertion is clear. The edges of $\Gamma_b^\circ$ correspond bijectively to the blocks meeting $b$ in one point, and their signs are the values of $\delta$ on these blocks, which can be chosen independently of each other and of $\delta(b)$.
\end{proof}

Thus, up to the factor $\pm\frac12$, the Peirce spectrum of $c_b$ is the spectrum of a signed graph, namely of the triangle $b$, which contributes the eigenvalues $1,-\frac12,-\frac12$ of $L(c_b)$, together with the signed graph $\Gamma_b^\circ$, whose signs we are free to choose. Pasch-closedness also has a simple meaning in these terms.

\begin{lemma}\label{lem:Pclosedgraph}
A PSTS $G$ is Pasch-closed if and only if, for every block $b$, every connected component of $\Gamma_b^\circ$ is a complete graph on at most three vertices, that is, a vertex, an edge, or a triangle. A triangle component then carries three different colours.
\end{lemma}
\begin{proof}
Fix a block $b=\{i,j,k\}$. By Lemma~\ref{lem:Gamma}\,(i), axiom (S) for the block $b$ says that every vertex of $\Gamma_b^\circ$ has degree at most $2$. Now let $l$ be a vertex with two neighbours, $m=i\wedge l$ and $s=j\wedge l$ say (the colours are different by Lemma~\ref{lem:Gamma}\,(i)). The blocks $b$, $\{i,l,m\}$, $\{j,l,s\}$ form a triangle with vertices $i,j,l$ and outer points $k,m,s$, and (T) for this triangle amounts to saying that $m,s$ are joined by an edge of colour $k$. Because every triangle of $G$ contains a block $b$ and two blocks meeting $b$ in one point each, axiom (T) is equivalent to: in every $\Gamma_b^\circ$, any two neighbours of a vertex are adjacent.

A graph in which any two neighbours of a vertex are adjacent is a disjoint union of complete graphs, and with degrees at most $2$ these are $K_1$, $K_2$ and $K_3$. Conversely, in a disjoint union of complete graphs on at most three vertices every vertex has degree at most $2$ and any two neighbours of a vertex are adjacent. It follows that $G$ is Pasch-closed if and only if every $\Gamma_b^\circ$ is a disjoint union of copies of $K_1$, $K_2$, $K_3$; a triangle carries three colours by Lemma~\ref{lem:Gamma}\,(i).
\end{proof}

Comparing with Proposition~\ref{prop:decomp}: the triangle components of $\Gamma_b^\circ$ are the auxiliary triples $T_h$, the edge components are the residual pairs $Y_t$, and the isolated vertices are the points of $\Psi$. For a regular Hsiang PSTS these are $n_{-1}$ triangles, $3d$ edges and no isolated vertices (Figure~\ref{fig:decomp}(b)).

\subsection{Signed graphs with small eigenvalues}\label{sec:smallgraphs}
By Lemma~\ref{lem:Gamma}, condition (b) of Theorem~\ref{thm:conv} is a statement about the components of the signed graphs $\Gamma_b^\circ$. This subsection determines the connected graphs $H$ of maximal degree at most $3$ such that
\begin{equation}\label{eq:star}
\parbox{0.85\linewidth}{\centering for every choice of signs on the edges of $H$, all eigenvalues of\\ the signed adjacency matrix lie in $\{0,\pm1,\pm2\}$.}
\end{equation}
Besides $K_1$, $K_2$ and the triangle $C_3$, two trees will appear. They are denoted by $\tilde D_5$ and $\tilde E_6$, as in the standard notation for extended Dynkin diagrams, although these symbols are used only as names:
\begin{itemize}[leftmargin=1.5em]
\item $\tilde D_5$ is the tree on six vertices formed by two adjacent vertices of degree $3$, each carrying two leaves;
\item $\tilde E_6$ is the tree on seven vertices formed by a centre with three arms of length $2$.
\end{itemize}
More generally, $T_{a,b,c}$ denotes the tree consisting of a vertex of degree $3$ with three arms (paths) of lengths $a,b,c$; thus $\tilde E_6=T_{2,2,2}$.

\begin{figure}[ht]
\centering
\begin{tikzpicture}[
  v/.style={circle,fill=black,inner sep=1.3pt},
  lab/.style={font=\scriptsize,text=red!60!black},
  every edge/.style={draw,thick},
  x=0.75cm,y=0.75cm]
\begin{scope}[shift={(0,0)}]
  \node[v] (a) at (0,0) {};
  \node[font=\small] at (0,-1.6) {$K_1$};
\end{scope}
\begin{scope}[shift={(1.6,0)}]
  \node[v] (a) at (0,0) {}; \node[v] (b) at (1,0) {};
  \draw[thick] (a)--(b);
  \node[font=\small] at (0.5,-1.6) {$K_2$};
\end{scope}
\begin{scope}[shift={(4.1,0)}]
  \node[v] (a) at (0,-0.5) {}; \node[v] (b) at (1.2,-0.5) {}; \node[v] (c) at (0.6,0.55) {};
  \draw[thick] (a)--(b)--(c)--(a);
  \node[lab,above] at (c) {1}; \node[lab,left] at (a) {1}; \node[lab,right] at (b) {1};
  \node[font=\small] at (0.6,-1.6) {$C_3$};
\end{scope}
\begin{scope}[shift={(7.3,0)}]
  \node[v] (c1) at (0,0) {}; \node[v] (c2) at (1.2,0) {};
  \node[v] (l1) at (-0.8,0.7) {}; \node[v] (l2) at (-0.8,-0.7) {};
  \node[v] (l3) at (2.0,0.7) {}; \node[v] (l4) at (2.0,-0.7) {};
  \draw[thick] (l1)--(c1)--(l2) (c1)--(c2) (l3)--(c2)--(l4);
  \node[lab,above] at (c1) {2}; \node[lab,above] at (c2) {2};
  \foreach \p/\a in {l1/left,l2/left,l3/right,l4/right}{\node[lab,\a] at (\p) {1};}
  \node[font=\small] at (0.6,-1.6) {$\tilde D_5$};
\end{scope}
\begin{scope}[shift={(12.8,0)}]
  \node[v] (o) at (0,0) {};
  \foreach \ang/\n in {90/a,210/b,330/c}{
    \node[v] (\n1) at (\ang:0.75) {}; \node[v] (\n2) at (\ang:1.5) {};
    \draw[thick] (o)--(\n1)--(\n2);}
  \node[lab] at (0,-0.38) {3};
  \node[lab,right] at (a1) {2}; \node[lab,above] at (b1) {2}; \node[lab,above] at (c1) {2};
  \node[lab,right] at (a2) {1}; \node[lab,left] at (b2) {1}; \node[lab,right] at (c2) {1};
  \node[font=\small] at (0,-1.6) {$\tilde E_6$};
\end{scope}
\begin{scope}[shift={(0,-4.0)}]
  \node[v] (a) at (0,0) {}; \node[v] (b) at (0.9,0) {}; \node[v] (c) at (1.8,0) {};
  \draw[thick] (a)--(b)--(c);
  \node[font=\small] at (0.9,-1.4) {$P_3$};
\end{scope}
\begin{scope}[shift={(3.4,-4.0)}]
  \node[v] (o) at (0,0) {};
  \foreach \ang in {90,210,330}{\node[v] (x) at (\ang:0.8) {}; \draw[thick] (o)--(x);}
  \node[font=\small] at (0,-1.4) {$K_{1,3}$};
\end{scope}
\begin{scope}[shift={(5.8,-4.0)}]
  \node[v] (o) at (0,0) {};
  \node[v] (l1) at (-0.8,0.7) {}; \node[v] (l2) at (-0.8,-0.7) {};
  \node[v] (p1) at (0.9,0) {}; \node[v] (p2) at (1.8,0) {}; \node[v] (p3) at (2.7,0) {};
  \draw[thick] (l1)--(o)--(l2) (o)--(p1)--(p2)--(p3);
  \node[font=\small] at (0.9,-1.4) {$T_{1,1,3}$};
\end{scope}
\begin{scope}[shift={(10.6,-4.0)}]
  \node[v] (c1) at (0,0) {}; \node[v] (c2) at (1.0,0) {}; \node[v] (c3) at (2.0,0) {};
  \node[v] (l1) at (-0.8,0.7) {}; \node[v] (l2) at (-0.8,-0.7) {};
  \node[v] (l3) at (2.8,0.7) {}; \node[v,draw=black,fill=white] (l4) at (2.8,-0.7) {};
  \draw[thick] (l1)--(c1)--(l2) (c1)--(c2)--(c3)--(l3);
  \draw[thick,dashed] (c3)--(l4);
  \foreach \p in {c1,c2,c3}{\node[lab,above] at (\p) {2};}
  \foreach \p/\a in {l1/left,l2/left,l3/right,l4/right}{\node[lab,\a] at (\p) {1};}
  \node[font=\small] at (1.0,-1.4) {$\tilde D_6\supset T_{1,1,3}$};
\end{scope}
\end{tikzpicture}
\caption{Top: the five connected graphs of Lemma~\ref{lem:smallgraphs}. All-positive signs; the red labels give a positive eigenvector with eigenvalue $2$, so by \ref{F2} $\lambda_1=2$. The spectra are $\{2,-1,-1\}$ for $C_3$ (and $\{-2,1,1\}$ for the other signing), $\{\pm2,\pm1,0,0\}$ for $\tilde D_5$, and $\{\pm2,\pm1,\pm1,0\}$ for $\tilde E_6$. Bottom: the trees excluded in the proof. $P_3$ and $K_{1,3}$ have the eigenvalues $\pm\sqrt2$ and $\pm\sqrt3$; $T_{1,1,3}$ is obtained from $\tilde D_6$ by deleting the white leaf, so by \ref{F2} $\lambda_1(T_{1,1,3})$ lies strictly between $\sqrt2$ and $2$ (in fact $\lambda_1=2\cos(\pi/10)$).}
\label{fig:smallgraphs}
\end{figure}
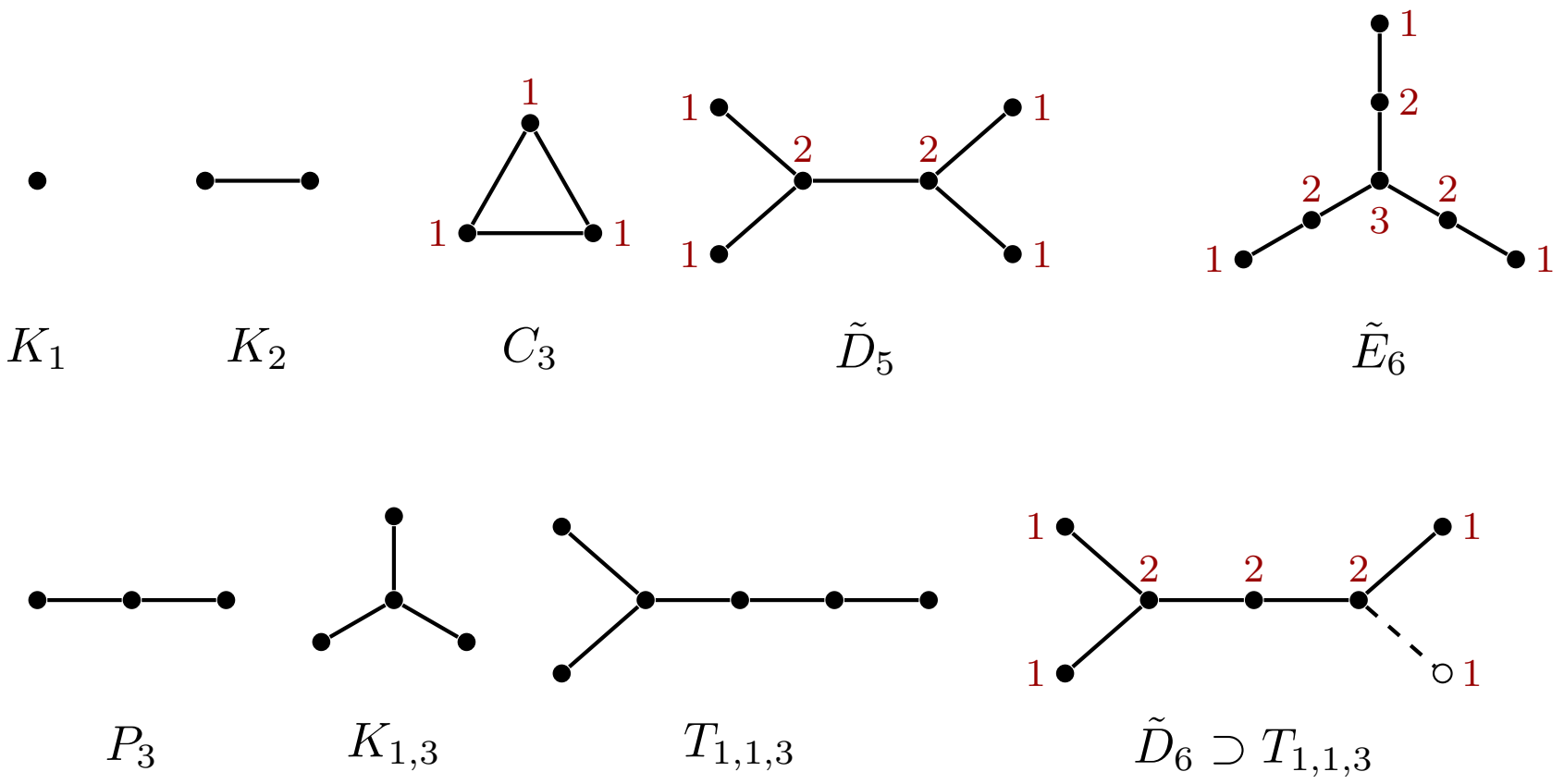

Only the following elementary facts are used, in which $H$ denotes an arbitrary graph. For a (signed) graph we write $\lambda_1\ge\lambda_2\ge\cdots$ for the eigenvalues of its adjacency matrix $A$.
\begin{enumerate}[label=\textnormal{(F\arabic*)},leftmargin=2.7em]
\item\label{F1} \emph{Switching.} Changing the sign of a basis vector changes the signs of all edges at the corresponding vertex and does not change the spectrum. On a tree every signing can be made all-positive in this way; on a cycle every signing can be reduced to the all-positive one or to one with exactly one negative edge, according to the product of the signs.
\item\label{F2} \emph{Perron--Frobenius.} Let $H$ be any connected graph, and let $A$ be its adjacency matrix (all signs positive). If $Av=\lambda v$ for a vector $v$ with positive entries, then $\lambda=\lambda_1(H)$. Moreover $\lambda_1(H')<\lambda_1(H)$ for every proper subgraph $H'$ of $H$ (not necessarily induced) \cite{BrouwerHaemers}.
\item\label{F3} \emph{Cycles.} For $\omega^m=1$ the vector $x_j=\omega^j$ ($j$ mod $m$) satisfies $x_{j-1}+x_{j+1}=(\omega+\omega^{-1})x_j$; so the all-positive cycle $C_m$ has the eigenvalues $2\cos(2\pi k/m)$, $0\le k<m$, among them $\lambda_1=2$ with eigenvector $(1,\dots,1)$. With one negative edge, between the vertices $m-1$ and $0$ say, the same computation with $\omega^m=-1$ yields the eigenvalues $2\cos((2k+1)\pi/m)$, $0\le k<m$.
\item\label{F4} \emph{Walks.} Let $H$ be any graph, with adjacency matrix $A$ (all signs positive). Expanding the matrix product shows that, for every $q\ge0$ and all vertices $v,v'$, the entry $(A^q)_{vv'}$ is the number of walks of length $q$ in $H$ from $v$ to $v'$.
\end{enumerate}

If all eigenvalues of a real symmetric matrix $A$ lie in $\{0,\pm1,\pm2\}$, then
\begin{equation}\label{eq:pA}
p(A)=0,\qquad p(t)=t(t^2-1)(t^2-4)=t^5-5t^3+4t,
\end{equation}
since $A$ is diagonalizable. Comparing entries of \eqref{eq:pA}, i.e.\ counting walks, gives two simple local constraints on trees.

\begin{lemma}\label{lem:walks}
Let $H$ be a tree whose adjacency matrix $A$ has all eigenvalues in $\{0,\pm1,\pm2\}$, and let $d(v)$ denote the degree of a vertex $v$. Then:
\begin{enumerate}[label=\textnormal{(W\arabic*)}]
\item\label{W1} $H$ contains no path with five edges;
\item\label{W2} $d(v_0)+d(v_1)+d(v_2)+d(v_3)=8$ for every path $v_0v_1v_2v_3$ in $H$.
\end{enumerate}
\end{lemma}
\begin{proof}
In a tree there is exactly one path between two vertices, and a walk of length $q$ from $v$ to $v'$ exists only if $q\ge\operatorname{dist}(v,v')$ and $q\equiv\operatorname{dist}(v,v')\pmod 2$.

\ref{W1} If $\operatorname{dist}(v,v')=5$, the only walk of length $5$ from $v$ to $v'$ is the path itself, and there are no walks of length $3$ or $1$. Hence
\begin{equation}\label{eq:W1-1}
p(A)_{vv'}=1\neq0.
\end{equation}

\ref{W2} Let $v=v_0$, $v'=v_3$. There is one walk of length $3$ from $v$ to $v'$, and none of length $1$. A walk of length $5$ from $v$ to $v'$ is the path $v_0v_1v_2v_3$ with one step to a neighbour and back inserted at one of the vertices $v_i$; there are $d(v_0)+d(v_1)+d(v_2)+d(v_3)$ such insertions, and each of the three path edges gives the same walk twice (going $v_iv_{i+1}v_iv_{i+1}$ can be read as an insertion at $v_i$ or at $v_{i+1}$). Hence
\begin{equation}\label{eq:W2-1}
p(A)_{vv'}=\bigl(d(v_0)+d(v_1)+d(v_2)+d(v_3)-3\bigr)-5\cdot1+0=0. \qedhere
\end{equation}
\end{proof}

In terms of the triple system, if $H$ is a component of $\Gamma_b^\circ$, the degree of a vertex $i$ of $H$ is the number of points of $b$ seen by $i$. Thus \ref{W2} says that along every chain of three blocks meeting $b$ in one point each, as in a path of $\Gamma_b^\circ$, the four vertices see the points of $b$ eight times in total, counted with multiplicity.

\begin{lemma}\label{lem:smallgraphs}
Let $H$ be a connected graph of maximal degree at most $3$ satisfying \eqref{eq:star}. Then $H$ is one of
\begin{equation}\label{eq:smallgraphs-1}
K_1,\,\, K_2,\,\, C_3,\,\, \tilde D_5,\,\, \tilde E_6.
\end{equation}
See Figure~\ref{fig:smallgraphs}.
\end{lemma}
\begin{proof}
\emph{$H$ contains a cycle $C$.} Take all signs positive. By \ref{F3}, $\lambda_1(C)=2$, so by \ref{F2} $\lambda_1(H)>2$ unless $H=C$; since $\lambda_1(H)\le2$ by \eqref{eq:star}, $H=C_m$ is a cycle. With one negative edge, \ref{F3} yields the eigenvalue $2\cos(\pi/m)$, which lies strictly between $1$ and $2$ for $m\ge4$. Therefore $H=C_3$, whose signings have the allowed spectra $\{2,-1,-1\}$ and $\{-2,1,1\}$.

\emph{$H$ is a tree.} By \ref{F1} it suffices to consider all signs positive, and Lemma~\ref{lem:walks} applies. Let $v_0v_1\cdots v_D$ be a longest path; its end vertices are leaves, and $D\le4$ by \ref{W1}. If $D\le1$, then $H$ is $K_1$ or $K_2$.

$D=2$: $H$ is the path $P_3$ or the star $K_{1,3}$, with the eigenvalues $\pm\sqrt2$, resp.\ $\pm\sqrt3$ (eigenvectors $(1,\pm\sqrt2,1)$, resp.\ $(\pm\sqrt3,1,1,1)$); both are excluded.

$D=3$: by \ref{W2}, $1+d(v_1)+d(v_2)+1=8$, so $v_1$ and $v_2$ have degree $3$; the further neighbours of $v_1,v_2$ are leaves since $D=3$, and $H=\tilde D_5$.

$D=4$: by \ref{W2} applied to $v_0v_1v_2v_3$, $d(v_1)+d(v_2)+d(v_3)=7$, so exactly one of $v_1,v_2,v_3$ has degree $3$; let $w$ be its neighbour off the path.
If $d(v_2)=3$, then \ref{W2} for $v_0v_1v_2w$ gives $d(w)=2$, and for $v_1v_2ww'$, where $w'$ is the other neighbour of $w$, it yields $d(w')=1$; so $H=\tilde E_6$.
If $d(v_1)=3$ (the case $d(v_3)=3$ is symmetric), then \ref{W2} for $wv_1v_2v_3$ gives $d(w)=1$, and $H=T_{1,1,3}$. This tree is excluded, because it contains $P_3$ and is a proper subgraph of the tree $\tilde D_6$ on seven vertices (a path $c_1c_2c_3$ with two leaves at $c_1$ and two at $c_3$), for which the vector with entries $2$ on $c_1,c_2,c_3$ and $1$ on the leaves is a positive eigenvector with eigenvalue $2$. By \ref{F2},
\begin{equation}\label{eq:smallgraphs-2}
\sqrt2<\lambda_1(T_{1,1,3})<2,
\end{equation}
which is not an allowed value.
\end{proof}

\begin{remark}
The two exceptional trees do satisfy \eqref{eq:star}. Hence no argument confined to the spectrum at a single block can exclude them. Lemma~\ref{lem:smallgraphs} is also a special case of Smith's classification of graphs with largest eigenvalue at most~$2$ \cite{Smith1970}, \cite[Section~3.1.1]{BrouwerHaemers}, but the argument above uses only counting of walks and Perron--Frobenius.
\end{remark}

Combining Lemmas~\ref{lem:Gamma} and~\ref{lem:smallgraphs}, condition (b) of Theorem~\ref{thm:conv} implies:
\begin{equation}\label{eq:allowed}
\text{for every block $b$, every component of $\Gamma_b^\circ$ is $K_1$, $K_2$, $C_3$, $\tilde D_5$ or $\tilde E_6$.}
\end{equation}
By Lemma~\ref{lem:Pclosedgraph}, $G$ is Pasch-closed as soon as the two trees $\tilde D_5$ and $\tilde E_6$ never occur. Both contain a vertex of degree $3$, that is, a point collinear with all three points of $b$; by axiom (S) such points do not exist in a Pasch-closed system, and the task is to show that \eqref{eq:allowed} already excludes them.

\subsection{Excluding the two trees}\label{sec:twotrees}
The following observation allows us to argue locally. If $G_0\subseteq G$ is obtained by keeping only some of the blocks, and $b'$ is a block of $G_0$, then $\Gamma_{b'}(G_0)$ is a subgraph of $\Gamma_{b'}(G)$: removing blocks only removes edges. Hence:

\begin{lemma}\label{lem:monotone}
Assume \eqref{eq:allowed}. If, for some block $b'$, the graph $\Gamma_{b'}^\circ$ contains a connected subgraph which is not isomorphic to a subgraph of $C_3$, $\tilde D_5$ or $\tilde E_6$, we have a contradiction.
\end{lemma}

This is clear, because the component containing that subgraph must be one of the graphs in \eqref{eq:allowed}. Such subgraphs come from a few blocks of $G$ only.

\begin{figure}[ht]
\centering
\begin{tikzpicture}[scale=0.75,
  d/.style={circle,fill=black,inner sep=1.2pt},
  lab/.style={font=\scriptsize},
  ca/.style={very thick,blue!70!black}, cb/.style={very thick,green!50!black}, cg/.style={very thick,orange!85!black}]
\begin{scope}
\coordinate (x) at (0,0);
\coordinate (xa) at (90:1.1); \coordinate (xb) at (210:1.1); \coordinate (xg) at (330:1.1);
\coordinate (ya) at (90:2.2); \coordinate (yb) at (210:2.2); \coordinate (yg) at (330:2.2);
\draw[ca] (x)--(xa); \draw[cb] (x)--(xb); \draw[cg] (x)--(xg);
\draw[cb] (xa)--(ya); \draw[ca] (xb)--(yb); \draw[ca] (xg)--(yg);
\foreach \p in {x,xa,xb,xg,ya,yb,yg} \node[d] at (\p) {};
\node[lab,below] at (x) {$l$};
\node[lab,right] at (xa) {$l_1$}; \node[lab,right] at (ya) {$l'_1$};
\node[lab,above left] at (xb) {$l_2$}; \node[lab,left] at (yb) {$l'_2$};
\node[lab,above right] at (xg) {$l_3$}; \node[lab,right] at (yg) {$l'_3$};
\node[font=\small] at (0,-1.9) {$\tilde E_6$ in $\Gamma_b^\circ$};
\end{scope}
\begin{scope}[xshift=5.6cm,yshift=-0.2cm]
\coordinate (yb) at (-2.2,0); \coordinate (xb) at (-1.1,0); \coordinate (b) at (0,0);
\coordinate (g) at (1.1,0); \coordinate (xg) at (2.2,0); \coordinate (yg) at (3.3,0); \coordinate (ya) at (0,1.1);
\draw[thick] (yb)--(xb)--(b)--(g)--(xg)--(yg); \draw[thick] (b)--(ya);
\foreach \p in {yb,xb,b,g,xg,yg,ya} \node[d] at (\p) {};
\node[lab,below] at (yb) {$l'_2$}; \node[lab,below] at (xb) {$l_2$}; \node[lab,below] at (b) {$k_2$};
\node[lab,below] at (g) {$k_3$}; \node[lab,below] at (xg) {$l_3$}; \node[lab,below] at (yg) {$l'_3$};
\node[lab,right] at (ya) {$l'_1$};
\node[font=\small] at (0.55,-1.7) {$T_{1,2,3}$ in $\Gamma_{b'}^\circ$, $b'=\{k_1,l,l_1\}$};
\end{scope}
\end{tikzpicture}
\caption{Proof of Lemma~\ref{lem:noE6}, case \emph{(2)}: an $\tilde E_6$-component of $\Gamma_b^\circ$, $b=\{k_1,k_2,k_3\}$, with edge colours $k_1$ (blue), $k_2$ (green), $k_3$ (orange), here with $\tau(2)=1$ and $\tau(3)=1$, forces a tree with arms of lengths $1,2,3$ in the local graph of the block $b'=\{k_1,l,l_1\}$.}\label{fig:E6}
\end{figure}
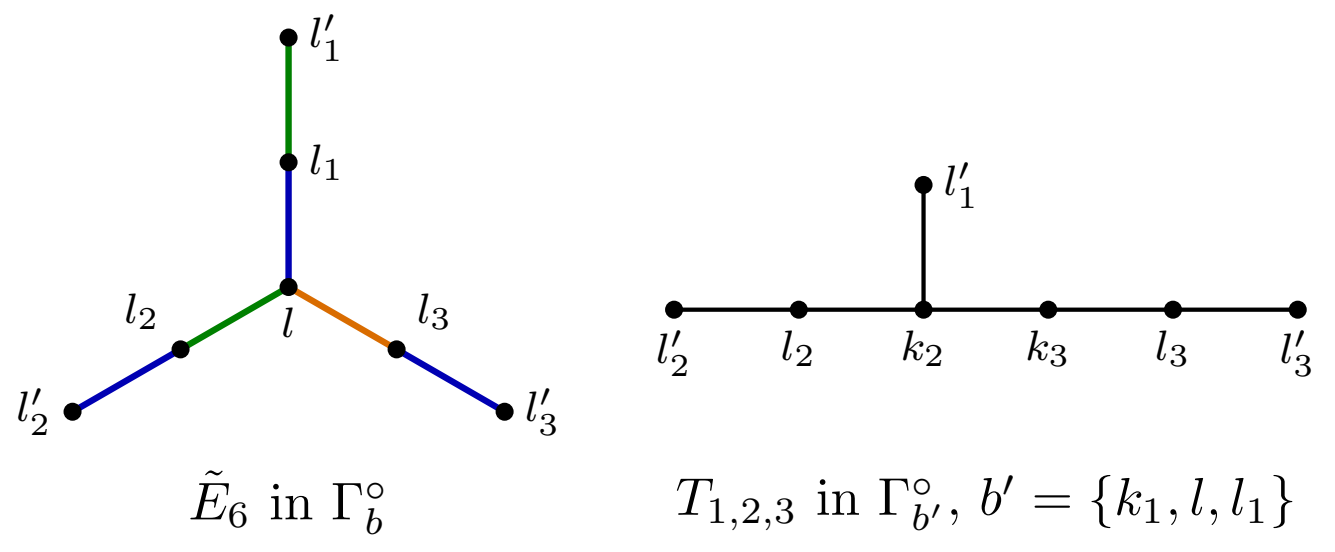

\begin{lemma}\label{lem:noE6}
Under \eqref{eq:allowed}, no graph $\Gamma_b^\circ$ has a component isomorphic to $\tilde E_6$.
\end{lemma}
\begin{proof}
Write $b=\{k_1,k_2,k_3\}$ and suppose that $\Gamma_b^\circ$ has a component $\tilde E_6$ with centre $l$. By Lemma~\ref{lem:Gamma}\,(i) the three edges at $l$ have the three colours; let $l_a$ be the neighbour of $l$ along the edge of colour $k_a$, so that $\{k_a,l,l_a\}\in\B$ for $a=1,2,3$. Each $l_a$ has exactly one further neighbour $l'_a$, along an edge of some colour $k_{\tau(a)}$ with $\tau(a)\neq a$; thus $\{k_{\tau(a)},l_a,l'_a\}\in\B$, and $\tau$ is a map of $\{1,2,3\}$ to itself without fixed points. The seven points $l,l_a,l'_a$ are distinct and lie outside $b$.

Consider the block $b'=\{k_1,l,l_1\}$. The following pairs are edges of $\Gamma_{b'}^\circ$, because their third points lie in $b'$:
\begin{itemize}[leftmargin=1.5em]
\item $k_2k_3$, since $k_2\wedge k_3=k_1$; and $k_2l_2$, $k_3l_3$, since $k_2\wedge l_2$ and $k_3\wedge l_3$ are both $l$;
\item $k_{\tau(1)}\,l'_1$, since $k_{\tau(1)}\wedge l'_1=l_1$ (note $\tau(1)\in\{2,3\}$);
\item $l_2l'_2$ if $\tau(2)=1$, and $l_3l'_3$ if $\tau(3)=1$.
\end{itemize}
All the vertices involved are distinct and lie outside $b'$. So $\Gamma_{b'}^\circ$ contains the path $l_2\,k_2\,k_3\,l_3$, a pendant vertex $l'_1$ attached to $k_{\tau(1)}$, and pendant vertices $l'_2$, $l'_3$ attached at the ends if $\tau(2)=1$, resp.\ $\tau(3)=1$. Since the labelling of the points of $b$ is ours to choose, we now fix it.

\emph{(1) $\tau$ is a cyclic permutation.} Label the points of $b$ so that $\tau(2)=1$ and $\tau(1)=3$. Then $\Gamma_{b'}^\circ$ contains the tree consisting of the path $l'_2\,l_2\,k_2\,k_3\,l_3$ and the pendant vertex $l'_1$ attached to $k_3$: a vertex of degree $3$ ($k_3$) with arms of lengths $1$, $1$, $3$, i.e.\ the tree $T_{1,1,3}$.

\emph{(2) $\tau$ is not injective.} Then some index has two preimages, which can only be the two other indices; label the points of $b$ so that $\tau(2)=1$ and $\tau(3)=1$. Now $\Gamma_{b'}^\circ$ contains the path $l'_2\,l_2\,k_2\,k_3\,l_3\,l'_3$ and the pendant vertex $l'_1$ attached to $k_{\tau(1)}\in\{k_2,k_3\}$: a vertex of degree $3$ with arms of lengths $1,2,3$, that is, the tree $T_{1,2,3}$ (Figure~\ref{fig:E6}).

Neither $T_{1,1,3}$ nor $T_{1,2,3}$ is isomorphic to a subgraph of $C_3$, $\tilde D_5$ or $\tilde E_6$. Indeed, a subgraph of a tree containing a vertex of degree $3$ must map it to a vertex of degree $3$; in $\tilde E_6$ this is the centre, all of whose arms have length $2$, so an arm of length $3$ does not fit. $T_{1,1,3}$ has six vertices and five edges, so a copy inside the six-vertex tree $\tilde D_5$ would be all of $\tilde D_5$, which has two vertices of degree $3$; and $T_{1,2,3}$ has seven vertices. Lemma~\ref{lem:monotone} yields the contradiction.
\end{proof}

\begin{lemma}\label{lem:noD5}
Under \eqref{eq:allowed}, no graph $\Gamma_b^\circ$ has a component isomorphic to $\tilde D_5$.
\end{lemma}
\begin{proof}
Write $b=\{k_1,k_2,k_3\}$ and suppose $\Gamma_b^\circ$ has a component $\tilde D_5$. Its two vertices $l,m$ of degree $3$ are adjacent; relabelling $b$ we may assume that the edge $lm$ has colour $k_3$, i.e.\ $\{k_3,l,m\}\in\B$. By Lemma~\ref{lem:Gamma}\,(i) the remaining edges at $l$ and at $m$ have colours $k_1$ and $k_2$; denote their endpoints by $l_1,l_2$ and $m_1,m_2$. Consider the block $b'=\{k_1,l,l_1\}$. The pairs
\begin{equation}\label{eq:noD5-1}
l_2k_2,\qquad k_2k_3,\qquad k_3m,\qquad m\,m_1
\end{equation}
are edges of $\Gamma_{b'}^\circ$, because their third points are $l$, $k_1$, $l$ and $k_1$, respectively. So $\Gamma_{b'}^\circ$ contains the path $l_2\,k_2\,k_3\,m\,m_1$ on five distinct vertices outside $b'$. Among $C_3$, $\tilde D_5$ and $\tilde E_6$ only $\tilde E_6$ contains a path on five vertices ($\tilde D_5$ has diameter $3$). By \eqref{eq:allowed}, the component of $\Gamma_{b'}^\circ$ containing this path is therefore isomorphic to $\tilde E_6$, which contradicts Lemma~\ref{lem:noE6} applied to the block $b'$.
\end{proof}

\begin{proof}[Proof of Theorem~\ref{thm:conv}]
(a)$\Rightarrow$(b) is Theorem~\ref{thm:A}. For the converse, note that $2\delta(b)L(c_b)$ has entries in $\{0,\pm1\}$, so its characteristic polynomial lies in $\mathbb Z[t]$ and does not depend on $\fie$; condition (b), read over an algebraic closure, says that this polynomial has all its roots in $\{0,\pm1,\pm2\}$. This condition is the same for all fields of characteristic zero, and we may take $\fie=\R$, where $A_\delta(\Gamma_b)$ is real symmetric, hence diagonalizable, and \eqref{eq:pA} holds. Now (b) implies \eqref{eq:allowed} by Lemmas~\ref{lem:Gamma} and~\ref{lem:smallgraphs}; by Lemmas~\ref{lem:noE6} and~\ref{lem:noD5} the trees $\tilde D_5$ and $\tilde E_6$ do not occur, so every component of every $\Gamma_b^\circ$ is $K_1$, $K_2$ or $C_3$, and $G$ is Pasch-closed by Lemma~\ref{lem:Pclosedgraph}.
\end{proof}

\begin{corollary}[A recognition criterion]\label{cor:sharper}
Let $\fie$ have characteristic zero. A PSTS $G$ is Pasch-closed if and only if in the incidence algebra $\alg^{\one}(G)$ all block idempotents have spectrum in $\Lambda_0$ and no graph $\Gamma_b^\circ$ has a connected component isomorphic to $C_4$ or $C_6$.
\end{corollary}
\begin{proof}
If $G$ is Pasch-closed, the spectral condition is Theorem~\ref{thm:A}, and the components of $\Gamma_b^\circ$ are $K_1$, $K_2$, $K_3$ by Lemma~\ref{lem:Pclosedgraph}. Conversely, the proof of Theorem~\ref{thm:conv} uses arbitrary signs only to exclude cycles of length $m\ge4$ in Lemma~\ref{lem:smallgraphs}; the tree case uses positive signs only, by \ref{F1}, and so do Lemmas~\ref{lem:noE6} and~\ref{lem:noD5}, which only invoke \eqref{eq:allowed} for other blocks. With all signs positive, the cycle $C_m$ has the eigenvalues $2\cos(2\pi k/m)$ by \ref{F3}, and these all lie in $\{0,\pm1,\pm2\}$ only for $m\in\{3,4,6\}$. Hence, under the hypothesis, the only cycle components are triangles, \eqref{eq:allowed} holds, and the proof of Theorem~\ref{thm:conv} goes through. (Note that $\delta(b)$ only multiplies $L(c_b)$ by $\pm1$ and $\Lambda_0=-\Lambda_0$.)
\end{proof}
The next example shows that the condition on $C_4$ and $C_6$ cannot be dropped.

\begin{example}\label{ex:AGminus}
Let $G=AG^-(2,3)$ \ref{E:AG}: nine points, nine blocks, three blocks through each point. It contains no Pasch configuration. For every block $b$ the graph $\Gamma_b^\circ$ is a $6$-cycle, so $G$ is not Pasch-closed by Lemma~\ref{lem:Pclosedgraph}, while in $\alg^{\one}(G)$ every block idempotent has spectrum
\begin{equation}\label{eq:AGminus-1}
\spec L(c_b)=\{1,-\tfrac12,-\tfrac12\}\uplus\tfrac12\,\spec A(C_6)=\{1^2,-1,(\tfrac12)^2,(-\tfrac12)^4\} .
\end{equation}
Here $\uplus$ denotes multiset union. Making one block meeting $b$ in exactly one point negative turns the $6$-cycle into an unbalanced one and produces the eigenvalues $\pm\frac{\sqrt3}2$. If a regular Hsiang system had $(n,r)=(9,3)$, Theorem~\ref{thm:B} would force $(n_{-1},d)=(2,0)$. This is already impossible by Corollary~\ref{cor:D}, since it would give $18/4$ Pasch configurations.
\end{example}

\section{The Hsiang identity and incidence geometry}\label{sec:Hsiang}

From this section onward the algebras associated with Hsiang decorations are over $\R$, and all are finite-dimensional.

Let $u$ be a homogeneous cubic polynomial on $\R^n$. The mean curvature of the cone $\{u=0\}$ at its regular points is a multiple of
\begin{equation}\label{eq:Hsiang-1}
|\nabla u|^2\Delta u-\tfrac12\scal{\nabla u}{\nabla|\nabla u|^2},
\end{equation}
so minimality at the regular points is equivalent to the vanishing of this degree-five polynomial there. Hsiang \cite{Hsiang} looked for solutions in which it equals $\lambda|x|^2u$ for a constant $\lambda$, and found the first examples beyond the classical isoparametric ones; since then the problem has been studied at the interface of differential geometry, nonlinear elliptic equations and nonassociative algebra \cite{tkachev2010minimal,Nadirashvili-Tkachev-Vladuts,Tkachev-spectral}. The algebraic translation is as follows. A cubic form $u$ on a Euclidean space $V$ determines a unique commutative metrized product on $V$ with $u(x)=\frac16\scal{xx}{x}$, namely $\nabla u(x)=\frac12\,xx$. This product is \emph{metrized}, i.e.\ $\scal{xy}{z}=\scal{x}{yz}$, and in general it is not associative. In these terms $\Delta u(x)=\tr L(x)$, where $L(x)y=xy$, and for harmonic $u$ Hsiang's equation becomes the identity \eqref{eq:Hsiang} below.

\begin{definition}\label{def:Hsiang}
An \emph{exact Hsiang algebra} is a finite-dimensional real vector space $\alg$ with a positive definite inner product and a commutative, not necessarily associative, bilinear product, not identically zero, $(x,y)\mapsto xy$ such that $\scal{xy}{z}=\scal{x}{yz}$, $\tr L(x)=0$ for all $x$, and, for some constant $\theta\neq0$,
\begin{equation}\label{eq:Hsiang}
\scal{x^2}{x^2x}=\theta\,\scal{x}{x}\,\scal{x^2}{x}\qquad\text{for all }x\in\alg .
\end{equation}
\end{definition}
Evaluating \eqref{eq:Hsiang} at a nonzero idempotent $c$ gives $\theta\scal{c}{c}=1$; for a decorated PSTS, the block idempotents give $\theta=\frac43$. The decorated incidence algebras of Section~\ref{sec:prelim} are metrized and exact for every PSTS and every decoration, so whether $\alg^\delta(G)$ is a Hsiang algebra depends only on \eqref{eq:Hsiang}.

Hsiang algebras fall into two classes \cite{tkachev2010minimal,Nadirashvili-Tkachev-Vladuts}. Those of \emph{Clifford type} come from representations of Clifford algebras (symmetric Clifford systems); they exist in infinitely many dimensions and are well understood. The remaining, \emph{exceptional}, ones can occur only for finitely many values of the Peirce multiplicities, and their classification is open; many known exceptional examples, as well as the \emph{mutant} Clifford type algebras with $n_{-1/2}=2$, have cubic forms of the type \eqref{eq:cubic} \cite{Fox-Tkachev}. The finiteness comes from an inequality between Peirce multiplicities involving the Hurwitz--Radon function \cite[Chapter~6]{Nadirashvili-Tkachev-Vladuts}, \cite{Shapiro}; the parameter $d$ in Proposition~\ref{prop:hsiang} below takes the values $0$ and $1,2,4,8$, the latter being the dimensions of the real division algebras.

We use the following results from \cite[Proposition~6.7.1 and Corollary~6.11.1]{Nadirashvili-Tkachev-Vladuts}. The hypotheses in Definition~\ref{def:Hsiang} ensure that nonzero idempotents exist. Indeed, maximizing $\scal{x^2}{x}$ on the unit sphere gives a positive maximum by polarization and oddness, and a maximizer is a nonzero scalar multiple of an idempotent.

\begin{proposition}\label{prop:hsiang}
Let $\alg$ be an exact Hsiang algebra and $c\neq0$ an idempotent. Then:
\begin{enumerate}[label=\textnormal{(H\arabic*)}]
\item\label{H1} $L(c)$ is invertible and diagonalizable, with eigenvalues in $\{1,-1,\frac12,-\frac12\}$;
\item\label{H2} the eigenvalue $1$ is simple;
\item\label{H3} the multiplicities $n_\lambda$ of the eigenvalues do not depend on $c$.
\end{enumerate}
If moreover $\alg$ is Killing metrized, that is, the trace form $\tr L(x)L(y)$ is proportional to the inner product, and $n_{-1/2}\neq0$, then $n_{-1/2}=3d+2$ with $d\in\{0,1,2,4,8\}$.
\end{proposition}
Because $\tr L(c)=0$, one has $n_{1/2}=2n_{-1}+n_{-1/2}-2$ and $n=3n_{-1}+2n_{-1/2}-1$.

\begin{lemma}[{\cite[Lemma~6.7.1]{Nadirashvili-Tkachev-Vladuts}}]\label{lem:nilp}
Let $\alg$ be an exact Hsiang algebra, normalized by $\theta=\frac43$, with $n_{-1/2}\neq0$, and let $z\in\alg$ with $z^2=0$ and $\scal{z}{z}=1$. If $x,y$ are eigenvectors of $L(z)$ with the same eigenvalue $\nu=\pm1$, then $xy=\nu\scal{x}{y}\,z$. (For another value of $\theta$ the same holds after rescaling the product so that $\theta=\frac43$.)
\end{lemma}

Recall from the introduction that a decoration $\chi$ of a PSTS $G$ is a \emph{Hsiang decoration} if $\alg^\chi(G)$ is an exact Hsiang algebra, and that $G$ is a \emph{Hsiang PSTS} if it admits one. The basis vectors $e_i$ are square-zero unit vectors, and the block idempotents have squared norm $3/4$, which is the normalization in Lemma~\ref{lem:nilp}.

\begin{remark}[Regularity and the Killing form]\label{rem:killing}
For an exact Hsiang algebra, being Killing metrized and having $n_{-1/2}\neq0$ are independent conditions: genuine Clifford type (polar, non-mutant) algebras are not Killing metrized \cite[Proposition~6.5.1]{Nadirashvili-Tkachev-Vladuts}, while pseudocomposition algebras \cite{Meyberg-Osborn} are Killing metrized with $n_{-1/2}=0$. Together the two conditions give $n_{-1/2}=3d+2$ with $d\in\{0,1,2,4,8\}$ (Proposition~\ref{prop:hsiang}). For the algebra $\alg^\chi(G)$ of a Hsiang PSTS the second condition always holds: $L(c_b)$ has the eigenvalue $-\frac12$ on $\fie\{e_i,e_j,e_k\}$, $b=\{i,j,k\}$, so $n_{-1/2}\ge2$. The first holds if and only if $G$ is regular, by Lemma~\ref{lem:basic}(b), and this does not depend on the decoration. It follows that \emph{a Hsiang PSTS is regular if and only if its Hsiang algebra is Killing metrized, and then $d$ is defined.}
\end{remark}

\subsection{Peirce multiplicities and necessary conditions}\label{sec:thmB}

\begin{lemma}\label{lem:eij}
Let $G$ be a Hsiang PSTS with Hsiang decoration $\chi$, and let $\{i,j,k\}$ and $\{i,l,m\}$ be distinct blocks with
\begin{equation}\label{eq:eij-1}
e_i=\varepsilon\,e_je_k=\eta\,e_le_m,\qquad \varepsilon,\eta=\pm1.
\end{equation}
Then
\begin{equation}\label{eq:eij-2}
e_je_l=-\varepsilon\eta\,e_ke_m,\qquad e_je_m=-\varepsilon\eta\,e_ke_l ,
\end{equation}
and at least one of these two products is zero.
\end{lemma}
\begin{proof}
For $\rho=\pm1$, the vectors $f_\rho=e_j+\rho\varepsilon e_k$ and $g_\rho=e_l+\rho\eta e_m$ are orthogonal eigenvectors of $L(e_i)$ with eigenvalue $\rho$ (Lemma~\ref{lem:basic}(a)), so $f_\rho g_\rho=0$ by Lemma~\ref{lem:nilp}. Expanding,
\begin{equation}\label{eq:eij-3}
0=e_je_l+\varepsilon\eta\,e_ke_m+\rho\,\bigl(\eta\, e_je_m+\varepsilon\, e_ke_l\bigr),
\end{equation}
and $\rho=\pm1$ yields the two identities. Suppose $e_je_l\neq0$. Then $e_je_l=\rho'e_s$ with $s=j\wedge l$ and $\rho'=\chi(j,l,s)$, and the relation
\begin{equation}\label{eq:eij-4}
e_s=\rho'e_je_l=-\rho'\varepsilon\eta\,e_ke_m
\end{equation}
has the same form as the hypothesis, for the blocks $\{s,j,l\}$ and $\{s,k,m\}$. The second identity, applied to these blocks, reads $e_je_m=\varepsilon\eta\,e_le_k$; applied to the original blocks it reads $e_je_m=-\varepsilon\eta\,e_ke_l$. Hence $e_je_m=0$.
\end{proof}

\begin{proof}[Proof of Theorem~\ref{thm:B}]
\emph{Pasch-closedness.} In Lemma~\ref{lem:eij}, $j,l$ are collinear if and only if $k,m$ are, and then $j\wedge l=k\wedge m$; similarly for $j,m$ and $k,l$; and the two cases do not occur together. This is the local form of Pasch-closedness in Lemma~\ref{lem:local}.

\emph{Counting.} Apply Theorem~\ref{thm:A} to $\delta=\chi$ and compare with Proposition~\ref{prop:hsiang}. By \ref{H2}, $1+\nu_\chi(b)=1$, so all Pasch configurations through $b$ are negative. By \ref{H1}, $\psi(b)=0$. Then $n_{-1}=\pi(b)$ and $n_{-1/2}=2+\mu(b)$. This proves (i) and (ii).

\emph{Regular case.} If $G$ is regular, then $d$ is defined by Remark~\ref{rem:killing}, and
\begin{equation}\label{eq:thmB-proof-1}
\mu(b)=n_{-1/2}-2=3d.
\end{equation}
By Proposition~\ref{prop:decomp}, each point of $b$ lies on $b$, on one block of each of the $\pi(b)$ Pasch configurations through $b$, and on residual blocks. Hence $r-1-n_{-1}$ residual blocks pass through each point of $b$, and
\begin{equation}\label{eq:eij-5}
\begin{aligned}
3(r-1-n_{-1})&=\mu(b)=3d,\\
n&=3+3n_{-1}+2\mu(b)=3(r+d),\\
|\B|&=nr/3=r(r+d).
\end{aligned}
\end{equation}
In other words, $d$ residual blocks pass through each point of $b$ and $r=n_{-1}+d+1$.
\end{proof}

\begin{corollary}[Spectral rigidity]\label{thm:C}
Let $G$ be a Hsiang PSTS, and let $n_\lambda$ be the Peirce multiplicities of $\alg^\chi(G)$ for a Hsiang decoration $\chi$. For every decoration $\delta$ and every block $b$ the eigenvalues of $L(c_b)$ in $\alg^\delta(G)$ lie in $\{\pm1,\pm\frac12\}$, and their multiplicities are given by \eqref{eq:rigidity-intro}.
\end{corollary}
\begin{proof}
By Theorem~\ref{thm:B}\,(i)--(ii), $\pi(b)=n_{-1}$, $\mu(b)=n_{-1/2}-2$ and $\psi(b)=0$ for every block, and $n_{1/2}=2n_{-1}+n_{-1/2}-2$ since $\tr L(c)=0$. Insert these values into \eqref{eq:thmA}. Regularity is not used.
\end{proof}

\begin{corollary}\label{cor:D}
A regular Hsiang PSTS contains exactly $n_{-1}r(r+d)/4$ Pasch configurations, and each point lies in $n_{-1}r/2$ of them. Therefore $n_{-1}r$ is even and $4$ divides $n_{-1}r(r+d)$.
\end{corollary}
\begin{proof}
Each Pasch configuration has four blocks and each block lies in $n_{-1}$ of them, which gives $n_{-1}r(r+d)/4$ configurations. A Pasch configuration containing a point $i$ contains exactly two of the $r$ blocks through $i$, and each block through $i$ lies in $n_{-1}$ configurations, all containing $i$; so $i$ lies in $n_{-1}r/2$ of them.
\end{proof}

\begin{corollary}\label{cor:E}
A regular Pasch-free Hsiang PSTS with more than one block is a generalized quadrangle of order $(2,d)$ with $d\in\{1,2,4\}$; it is the $3\times3$ grid, $W(2)$ or $Q^-(5,2)$, and all three admit Hsiang decorations.
\end{corollary}
\begin{proof}
If there are no Pasch configurations, then by Theorem~\ref{thm:B} and Lemma~\ref{lem:Pclosed}\,\ref{it:two} every point outside a block $b$ is collinear with exactly one point of $b$, and, since $G$ is regular with $n_{-1}=0$, every point lies on $r=d+1$ blocks by Theorem~\ref{thm:B}\,(iv); since there is more than one block, $d\ge1$. Thus $G$ is a generalized quadrangle of order $(2,d)$ in the sense of \cite[Section~1.1]{PayneThas}. For $d=1$ it is the $3\times3$ grid \cite[Section~1.1]{PayneThas}. For $d\ge2$, the divisibility condition and Higman's inequality \cite[1.2.2, 1.2.3]{PayneThas} give $d\in\{2,4\}$ (see \cite[Section~6.1]{PayneThas}), and the quadrangles of order $2$ and $(2,4)$ are unique \cite[5.2.3, 5.3.2(ii)]{PayneThas}, with models $W(2)$ \cite[6.1.1]{PayneThas} and $Q^-(5,2)$ \cite[6.1.3]{PayneThas}. All three admit Hsiang decorations, coming from the Jordan algebras $\mathrm{Herm}_4(\R)$, $\mathrm{Herm}_4(\mathbb C)$, $\mathrm{Herm}_4(\mathbb H)$ (Proposition~\ref{prop:jordanGQ}). The same three quadrangles occur as point neighbourhoods in closed equiangular sets of norm three vectors: Shult and Yanushka \cite[Theorem~3.9]{ShultYanushka1980} showed that in such a set the neighbourhood $\{v:\scal{u}{v}=-1\}$ of a vector $u$ is a generalized quadrangle with three points on each line, and obtained the systems $C_{10}$, $C_{16}$, $C_{28}$ with these three neighbourhoods; see also \cite[Proposition~6, Theorem~1]{Neumaier} and Remark~\ref{rem:jordan}(4).
\end{proof}

\subsection{Expansion of the Hsiang identity}\label{sec:coefficients}
Normalize \eqref{eq:Hsiang} by $\theta=4/3$. For $x=\sum_{i\in P}x_ie_i$ define
\begin{equation}\label{eq:coefficients-1}
\Pi_i(x)=\sum_{\substack{b\in\B\\i\in b}}\delta(b)\prod_{j\in b\setminus\{i\}}x_j.
\end{equation}
Then
\begin{equation}\label{eq:coefficients-2}
x^2=2\sum_{i\in P}\Pi_i(x)e_i.
\end{equation}
Define the homogeneous polynomial of degree five
\begin{equation}\label{eq:defect}
\begin{aligned}
F_\delta(x)
={}&\sum_{b\in\B}\delta(b)\sum_{i\in b}x_i\prod_{j\in b\setminus\{i\}}\Pi_j(x)-\biggl(\sum_{i\in P}x_i^2\biggr)
\biggl(\sum_{b\in\B}\delta(b)\prod_{i\in b}x_i\biggr).
\end{aligned}
\end{equation}
By \eqref{eq:mult-intro},
\begin{equation}\label{eq:coefficients-3}
\scal{x^2}{x}=6\sum_{b\in\B}\delta(b)\prod_{i\in b}x_i.
\end{equation}
In $\scal{x^2}{L(x)x^2}$ each choice of a block $b$ and $i\in b$ occurs twice, once for each order of the other two points of $b$. Each factor $x^2$ contributes a factor of two. It follows that the left side of \eqref{eq:Hsiang} minus the right side is $8F_\delta(x)$. Since the ground field is $\R$, identity \eqref{eq:Hsiang} holds precisely when every coefficient of $F_\delta$ vanishes.

A monomial in the first sum of \eqref{eq:defect} is specified by a central block, a distinguished point of the central block, and two blocks attached to its other two points. An attached block either equals the central block or meets it only at its attachment point. Hence the only possible exponent patterns are $(3,1,1)$, $(2,1,1,1)$, and $(1,1,1,1,1)$. The coefficients of the first pattern vanish identically, since the two attached blocks must both equal the central block.

For a block $b$ and $p\notin b$ let $s_b(p)$ be the number of points of $b$ collinear with $p$. Let $\Pst(b,p)$ be the set of Pasch configurations containing $b$ and having $p$ outside $b$ among their six points. Denote the sign of a Pasch configuration $\Omega$ by $\kappa_\delta(\Omega)$.

\begin{lemma}\label{lem:repeated}
For every PSTS, decoration $\delta$, block $b$, and point $p\notin b$, the coefficient of $x_p^2\prod_{i\in b}x_i$ in $F_\delta$ is
\begin{equation}\label{eq:repeated}
\delta(b)\biggl(s_b(p)-1+\sum_{\Omega\in\Pst(b,p)}\kappa_\delta(\Omega)\biggr).
\end{equation}
If conditions \ref{cond:pc}--\ref{cond:pasch} of Theorem~\ref{thm:characterization} hold, then all repeated-variable coefficients of $F_\delta$ vanish.
\end{lemma}
\begin{proof}
Fix $b\in\B$ and $p\in P\setminus b$. For any $i\in b$ collinear with $p$, put $t=i\wedge p$. Choosing central block $\{p,i,t\}$, distinguished point $p$, and attached blocks $b$ at $i$ and $\{p,i,t\}$ at $t$ yields the required monomial with coefficient $\delta(b)$. Conversely, if exactly one attachment equals the central block, the distinguished point is repeated and the other attachment supplies the three remaining variables. So these choices contribute $s_b(p)\delta(b)$.

If neither attachment equals the central block, the two attachments must intersect at $p$. Together with the central block they form a triangle with outer points the elements of $b$. Conversely, for each $\Omega\in\Pst(b,p)$ the two blocks through $p$ in $\Omega$ are the attachments, and the unique member of $\Omega$ other than $b$ avoiding $p$ is the central block. The product of their signs is $\delta(b)\kappa_\delta(\Omega)$. Subtracting $\delta(b)$ from the second sum in \eqref{eq:defect} gives \eqref{eq:repeated}.

If conditions \ref{cond:pc}--\ref{cond:pasch} hold, an external point sees one or two points of each block, and in the latter case lies in the unique associated negative Pasch configuration. Therefore \eqref{eq:repeated} vanishes. For a monomial $x_p^2x_ix_jx_k$ with $p,i,j,k$ distinct and $\{i,j,k\}\notin\B$, a contribution would require a triangle with outer points $i,j,k$. Axiom \textup{(T)} excludes this possibility. The coefficients of pattern $(3,1,1)$ already vanish.
\end{proof}

\subsection{Chains with five exterior points}\label{sec:chains}

Fix a set $S\subset P$ of five distinct points. A chain over $S$ is an unordered pair of end blocks and a specified central block of the form
\begin{equation}\label{eq:chain}
\{u,p,q\},\qquad \{a,u,v\},\qquad \{v,r,s\},
\end{equation}
where $S=\{a,p,q,r,s\}$ and the distinct internal points $u,v$ lie outside $S$. The point $a$ is the distinguished point. For the fixed exterior set $S$, the chain is determined by the two unordered disjoint end pairs $\{p,q\}$ and $\{r,s\}$. Let $\mathcal C(S)$ be the set of chains over $S$ and define
\begin{equation}\label{eq:chains-1}
w_\delta(C)=\delta(\{u,p,q\})\delta(\{a,u,v\})\delta(\{v,r,s\}).
\end{equation}
In a square-free term of \eqref{eq:defect} the attachments are disjoint and distinct from the central block. Conversely, each chain in \eqref{eq:chain} specifies exactly one such term, since its central block and distinguished point determine which two factors in \eqref{eq:defect} supply the attachments. Consequently, the coefficient of $\prod_{i\in S}x_i$ is
\begin{equation}\label{eq:squarefree}
\sum_{C\in\mathcal C(S)}w_\delta(C).
\end{equation}

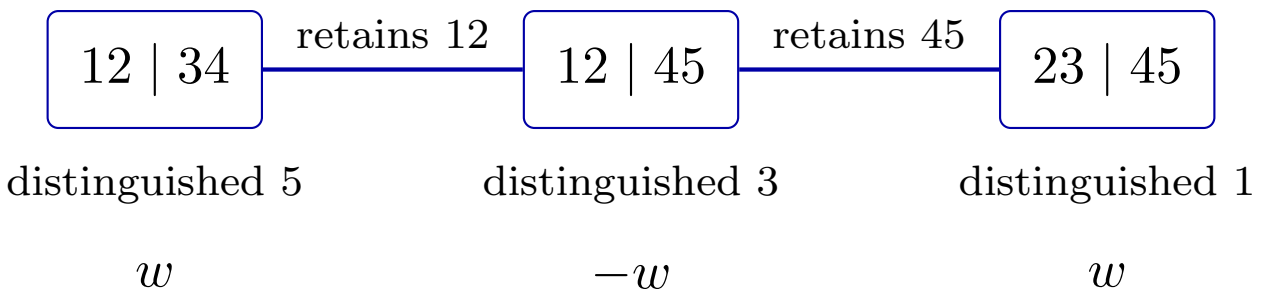
\begin{figure}[htbp]
\centering
\begin{tikzpicture}[scale=1,
 nodebox/.style={draw=blue!65!black,rounded corners=2pt,inner sep=6pt,font=\small},
 link/.style={thick,draw=blue!65!black},
 captionlabel/.style={font=\scriptsize,text=black}]
 \node[nodebox] (a) at (0,0) {$12\mid34$};
 \node[nodebox] (b) at (3.15,0) {$12\mid45$};
 \node[nodebox] (c) at (6.3,0) {$23\mid45$};
 \draw[link] (a)--node[above,captionlabel] {retains $12$} (b);
 \draw[link] (b)--node[above,captionlabel] {retains $45$} (c);
 \node[captionlabel,below=3pt of a] {distinguished $5$};
 \node[captionlabel,below=3pt of b] {distinguished $3$};
 \node[captionlabel,below=3pt of c] {distinguished $1$};
 \node[font=\small] at (0,-1.36) {$w$};
 \node[font=\small] at (3.15,-1.36) {$-w$};
 \node[font=\small] at (6.3,-1.36) {$w$};
\end{tikzpicture}
\caption{A path on three vertices in the chain graph $\mathcal D(S)$, where $S=\{1,2,3,4,5\}$. A vertex is labelled by its two end pairs, and its remaining point is distinguished. Each edge represents a Pasch move and reverses the weight when Pasch signs are negative. Lemma~\ref{lem:path3} excludes a component of this form when $\psi\equiv0$.}\label{fig:chain-graph}
\end{figure}

For each five-element subset $S\subseteq P$, let $\mathcal D(S)$ be the simple graph with vertex set $\mathcal C(S)$ in which two distinct chains are adjacent if and only if they have an end pair in common. In Lemmas~\ref{lem:move}--\ref{lem:diam} and \ref{lem:path3}, $S$ is arbitrary. Figure~\ref{fig:chain-graph} illustrates a path in this graph.

\begin{lemma}\label{lem:move}
Suppose $G$ is Pasch-closed. For a chain $C$ in \eqref{eq:chain}, there is at most one neighbour of $C$ retaining the end pair $\{r,s\}$. Such a neighbour exists if and only if $\{u,p,q\}$ and $\{a,u,v\}$ lie in a common Pasch configuration. Consequently $\mathcal D(S)$ has maximum degree at most two, and its isolated vertices are the residual chains over $S$. If all Pasch configurations are negative for $\delta$, then $w_\delta(C')=-w_\delta(C)$ for every edge $CC'$ of $\mathcal D(S)$.
\end{lemma}
\begin{proof}
Keep $\{v,r,s\}$ fixed. The other two blocks are determined by a partition of $\{v,a,p,q\}$ into two pairs with a common third point. Two distinct realized partitions have different third points by uniqueness of the block through a pair. Their four blocks form a Pasch configuration. Conversely, if the original two blocks belong to a Pasch configuration, the remaining two blocks realize a second partition. Its common third point cannot be $r$ or $s$, since the new block through $v$ would then share two points with $\{v,r,s\}$. The second partition therefore gives a chain. A third partition would make $v$ collinear with $p,q$, and $u$, contrary to \textup{(S)}. The same argument applies with the two ends interchanged. The common block contributes its sign twice to $w_\delta(C)w_\delta(C')$, leaving the sign of the four blocks of the Pasch configuration.
\end{proof}

\begin{lemma}\label{lem:pair}
Let $G$ be Pasch-closed. Two distinct nonadjacent chains over $S$ have disjoint sets of internal points. If they have the same distinguished point, their six blocks form a grid. If their distinguished points differ, they have a common neighbour in $\mathcal D(S)$. For each choice of distinguished point, a grid determines two nonadjacent chains with that distinguished point.
\end{lemma}
\begin{proof}
If an internal point of one chain were an internal point of the other, the associated end pairs would be distinct and disjoint, by the PSTS property. The second pair would be contained in the union of the other end pair of the first chain and its distinguished point. It cannot equal the other end pair, whose internal point differs. It cannot contain the distinguished point either, since that point and the putative common internal point already belong to the central block, whose third point is outside $S$.

If the distinguished point $a$ is common, the two chains give distinct pairings of $S\setminus\{a\}$. Each pair of one pairing meets each pair of the other in one point. Take as rows the central block of the first chain and the two ends of the second, and as columns the remaining three blocks. The disjointness of the internal point sets gives three disjoint rows and three disjoint columns, with each row meeting each column once.

Conversely, fix a point $a$ of a grid. Its row together with the two columns avoiding $a$ is one chain. Its column together with the two rows avoiding $a$ is the other. Both have exterior set consisting of $a$ and the four points off its row and column. Their end pairs differ. This construction also shows that whenever a given chain lies in a grid, the other three blocks give a second chain over the same set.

If the distinguished points differ, the union of the two matchings of end pairs on $S$ has two vertices of degree one and three of degree two. It has no cycle, since an alternating cycle would use all four edges. Therefore it is a path. Numbering the points along it, the two chains have the form
\begin{equation}\label{eq:prism}
\begin{aligned}
C:&\quad \{1,2,u\},\ \{5,u,v\},\ \{3,4,v\},\\
C':&\quad \{2,3,w\},\ \{1,w,z\},\ \{4,5,z\}.
\end{aligned}
\end{equation}
The blocks $\{5,u,v\}$, $\{3,4,v\}$, and $\{4,5,z\}$ form a triangle. By \textup{(T)}, $\{3,u,z\}$ is a block. Thus the chain with blocks
\begin{equation}\label{eq:middle-chain}
\{1,2,u\},\qquad \{3,u,z\},\qquad \{4,5,z\}
\end{equation}
is adjacent to both $C$ and $C'$.
\end{proof}

\begin{lemma}\label{lem:diam}
Let $G$ be Pasch-closed. Every connected component of $\mathcal D(S)$ has diameter at most three. If $\mathcal D(S)$ is disconnected, every vertex is isolated and all distinguished points coincide.
\end{lemma}
\begin{proof}
Adjacent chains have different distinguished points. Chains with the same distinguished point cannot have a common neighbour, since every end pair of one chain meets every end pair of the other. By Lemma~\ref{lem:pair}, vertices at distance at least three therefore have the same distinguished point. A shortest path of length four would give the same distinguished point at the initial vertex and at the last two vertices, contradicting adjacency of the latter. For vertices belonging to different components, Lemma~\ref{lem:pair} forces equality of distinguished points. So a component cannot contain an edge if there is another component.
\end{proof}

\begin{corollary}\label{cor:gridnegative}
For every PSTS $G$, every Hsiang decoration $\delta$ of $G$, and every grid $D$ in $G$, one has $\kappa_\delta(D)=-1$.
\end{corollary}
\begin{proof}
Theorem~\ref{thm:B} implies Pasch-closedness and negativity of Pasch configurations. A grid determines two chains with the same distinguished point by Lemma~\ref{lem:pair}. If the chains lie in the same component, Lemma~\ref{lem:diam} and the observation about common neighbours in its proof give distance three. Lemma~\ref{lem:move} implies opposite weights. If they lie in different components, every chain is isolated and every distinguished point is the same. There are at most three such chains, one for each pairing of four points. Vanishing of \eqref{eq:squarefree} requires exactly two chains, with opposite weights. In either event, the product of the weights is the sign of the grid and equals $-1$.
\end{proof}

\begin{lemma}\label{lem:path3}
If $G$ is Pasch-closed and $\psi\equiv0$, no connected component of $\mathcal D(S)$ is a path on three vertices.
\end{lemma}
\begin{proof}
Suppose such a path exists. Its end vertices have distance two and hence different distinguished points. With the notation of \eqref{eq:prism}--\eqref{eq:middle-chain}, the path is $(12,34)$, $(12,45)$, $(23,45)$. The middle vertex is forced by Lemma~\ref{lem:pair} and uniqueness of the common neighbour in a three-vertex path. By Lemma~\ref{lem:move}, the leaf block $\{1,2,u\}$ is residual relative to $\{5,u,v\}$, and the leaf block $\{4,5,z\}$ is residual relative to $\{1,w,z\}$. Consequently, $2$ is not collinear with $5$, and $1$ is not collinear with $4$. Here the absence of all cross collinearities follows from \textup{(T)}: a cross collinearity of two intersecting blocks forces a Pasch configuration.

The point $2$ sees $3$ and $u$ of the block $\{3,u,z\}$ and hence does not see $z$. The condition $\psi=0$ applied to $2$ and $\{4,5,z\}$ forces $2$ to see $4$. Set $h=2\wedge4$. By the PSTS property, $h\notin\{3,u,z\}$.

The point $h$ is not collinear with $3$, because $3$ sees $2$ and $4$ of the block $\{2,4,h\}$. If $h$ were collinear with $u$, the blocks $\{1,2,u\}$ and $\{2,4,h\}$ together with the block through $u,h$ would form a triangle forcing $1$ to be collinear with $4$. Similarly, collinearity of $h$ and $z$ would force collinearity of $2$ and $5$, by the triangle containing $\{2,4,h\}$ and $\{4,5,z\}$. It follows that $h$ sees none of the points of $\{3,u,z\}$, a contradiction.
\end{proof}

\begin{proof}[Proof of Theorem~\ref{thm:characterization}]
Necessity of conditions \ref{cond:pc}--\ref{cond:pasch} is Theorem~\ref{thm:B}, and necessity of \ref{cond:grid} is Corollary~\ref{cor:gridnegative}. For a chain with two residual end blocks, Lemma~\ref{lem:move} implies that it is isolated in $\mathcal D(S)$. Vanishing of \eqref{eq:squarefree} requires another chain, and Lemmas~\ref{lem:diam} and \ref{lem:pair} imply that together they form a grid. Thus condition \ref{cond:completion} holds.

Conversely, Lemma~\ref{lem:repeated} gives vanishing of every repeated-variable coefficient. Consider \eqref{eq:squarefree}. If the graph is empty there is no contribution. If the graph is connected, Lemmas~\ref{lem:move} and \ref{lem:diam} show that it is a cycle of length at most $7$ or a path on at most four vertices, with weights alternating along every edge by condition~\ref{cond:pasch}. Alternation around a cycle of odd length would give $w_\delta(C)=-w_\delta(C)$ for its vertices, which is impossible; so a cycle has length $4$ or $6$, and its weights sum to zero. A path on three vertices is excluded by Lemma~\ref{lem:path3}, and a path on one vertex is excluded by \textup{(G)} and Lemma~\ref{lem:move}. So the weights sum to zero. If the graph is disconnected, Lemmas~\ref{lem:diam} and \ref{lem:pair} show that every pair of its vertices represents a grid. Because each grid is negative, their weights are pairwise opposite, whence there are exactly two vertices and their weights sum to zero. This proves $F_\delta=0$.
\end{proof}

\begin{corollary}\label{cor:linear}
Let $G=(P,\B)$, $\B\ne\varnothing$, satisfy \textup{(T)}, \textup{(S)}, \textup{(G)}, and $\psi\equiv0$. The assignment $\alpha\mapsto\delta$, where $\delta(b)=(-1)^{\alpha(b)}$ for every $b\in\B$, is a bijection from the set of solutions $\alpha\in\F_2^{\B}$ of the following equations to the set of Hsiang decorations of $G$.
\begin{align}\label{eq:linear}
\sum_{b\in\Omega}\alpha(b)&=1,\qquad \Omega\in\Pst,\\
\label{eq:linear-grid}
\sum_{b\in D}\alpha(b)&=1,\qquad D\text{ a grid}.
\end{align}

\end{corollary}

\section{Doubles, twists and binary embeddings}\label{sec:tensor}
\subsection{Tensoring with \texorpdfstring{$\F_2$}{F2}-spaces}
The systems $\Sigma_k$ of Example~\ref{ex:Sigma} are instances of a general construction, which produces Pasch-closed systems with prescribed, rapidly growing invariants.

\begin{definition}\label{def:tensor}
Let $G=(P,\B)$ be a PSTS and $A$ a finite $\F_2$-vector space. The PSTS $G\otimes A$ has the point set $P\times A$ and the blocks
\begin{equation}\label{eq:tensor-1}
\{(i,a),(j,a'),(k,a'')\},\qquad \{i,j,k\}\in\B,\quad a+a'+a''=0 .
\end{equation}
We say that such a block \emph{lies over} $\{i,j,k\}$. For $A=\F_2$ we call $G\otimes\F_2$ the \emph{double} of $G$.
\end{definition}

For $G=G_2(4)$ and $A=\F_2^k$ this gives $\Sigma_k$ (Example~\ref{ex:Sigma}). Each point of $G$ has a fibre indexed by $A$, and the three labels on a lifted block sum to zero. Over a single block $b=\{i,j,k\}$ and a nonzero $t\in A$, the four blocks
\begin{equation}\label{eq:vertical}
\{(i,a+x),(j,a'+y),(k,a''+x+y)\},\qquad x,y\in\{0,t\},
\end{equation}
where $a+a'+a''=0$, form a Pasch configuration; we call it \emph{vertical}.

\begin{proposition}\label{prop:tensor}
Let $G$ be a PSTS and $A\ne0$ a finite $\F_2$-vector space, $|A|=2^k$.
\begin{enumerate}[label=\textnormal{(\alph*)},leftmargin=2em]
\item $G\otimes A$ is a PSTS with $|A|\,n$ points and $|A|^2|\B|$ blocks, and $r(i,a)=|A|\,r(i)$. Two points $(i,a),(j,a')$ are collinear if and only if $i\ne j$ are collinear in $G$, and then $(i,a)\wedge(j,a')=(i\wedge j,\,a+a')$. Moreover $(G\otimes A)\otimes A'\cong G\otimes(A\oplus A')$.
\item $G\otimes A$ is Pasch-closed if and only if $G$ is.
\item If $G$ is Pasch-closed and the block $\beta$ lies over $b$, then
\begin{equation}\label{eq:tensor-2}
\pi(\beta)=|A|\bigl(\pi(b)+1\bigr)-1,\qquad \mu(\beta)=|A|\,\mu(b),\qquad \psi(\beta)=|A|\,\psi(b).
\end{equation}
The Pasch configurations through $\beta$ are the $|A|-1$ vertical ones \eqref{eq:vertical} over $b$ and, for each Pasch configuration of $G$ through $b$, $|A|$ Pasch configurations lying over it.
\item If $G$ is Pasch-closed and satisfies \textup{(G)}, then so does $G\otimes A$. If $\iota\colon P\to V$ is an injective binary embedding of $G$ (Theorem~\ref{thm:embedding}), then $(i,a)\mapsto(\iota(i),a)\in V\oplus A$ is an injective binary embedding of $G\otimes A$.
\end{enumerate}
\end{proposition}

\begin{proof}
(a) The points of a block of $G\otimes A$ lie over three distinct points, so $(i,a)$ and $(i,c)$ are never collinear. If $i\ne j$ are collinear in $G$, a block through $(i,a)$ and $(j,a')$ lies over the unique block through $i,j$, and its third point is forced to be $(i\wedge j,a+a')$; if $i,j$ are not collinear there is no such block. Hence any two points lie on at most one block, and the collinearity statement holds. A block of $G$ has $|A|^2$ blocks over it (choose $a,a'$ freely), and the blocks through $(i,a)$ are obtained by choosing a block $b\ni i$ of $G$ and the label of one further point of $b$, whence $r(i,a)=|A|\,r(i)$. The last assertion is clear, since both sides have points $P\times A\times A'$ and the blocks with label sums zero in each component.

(b) Assume that $G$ is Pasch-closed. By (a), collinearity in $G\otimes A$ projects onto collinearity in $G$.

\emph{Axiom~\textup{(S)}.} If $(p,c)$ is collinear with all three points of a block $\beta$ over $b$, then $p\notin b$ by (a), and $p$ is collinear with all three points of $b$, contradicting (S) for $G$.

\emph{Axiom~\textup{(T)}.} Let three blocks of $G\otimes A$ form a triangle with vertices $x_\nu=(p_\nu,c_\nu)$, $\nu=1,2,3$, the side opposite $x_\nu$ passing through the other two vertices. By (a), $p_1,p_2,p_3$ are distinct and pairwise collinear, and the outer point of the side through $x_\lambda,x_\nu$ is $x_\lambda\wedge x_\nu=(p_\lambda\wedge p_\nu,\,c_\lambda+c_\nu)$. The labels of the three outer points add up to $2(c_1+c_2+c_3)=0$. If $\{p_1,p_2,p_3\}$ is not a block, the sides lie over three distinct blocks forming a triangle in $G$ with outer points $p_\lambda\wedge p_\nu$; by (T) for $G$ these form a block, so the outer points of the given triangle form a block of $G\otimes A$. If $\{p_1,p_2,p_3\}=b$ is a block, then $p_\lambda\wedge p_\nu$ is the third point of $b$, so the outer points lie over the three distinct points of $b$, and again they form a block. Consequently, $G\otimes A$ is Pasch-closed.

Conversely, the points $(i,0)$ together with the blocks all of whose labels vanish form a copy of $G$, and this is the subsystem obtained by deleting the points with nonzero label. By Proposition~\ref{prop:constructions}(b), $G$ is Pasch-closed if $G\otimes A$ is.

(c) By Proposition~\ref{prop:decomp}, in a Pasch-closed system the points outside a block $b$ that see exactly two, one or no point of $b$ number $3\pi(b)$, $2\mu(b)$ and $\psi(b)$, respectively. Let $\beta=\{(i,a_i):i\in b\}$. For $p\notin b$, the point $(p,c)$ sees $(i,a_i)$ if and only if $p$ sees $i$, so each such $p$ contributes $|A|$ points of the same kind. For $q\in b$ and $c\ne a_q$, the point $(q,c)$ sees the two points of $\beta$ over $b\setminus\{q\}$ and not $(q,a_q)$, which yields $3(|A|-1)$ further points seeing two points of $\beta$. Therefore $3\pi(\beta)=3|A|\pi(b)+3(|A|-1)$, $2\mu(\beta)=2|A|\mu(b)$ and $\psi(\beta)=|A|\psi(b)$. The points $(q,c)$, $q\in b$, $c\ne a_q$, fall into the $|A|-1$ auxiliary triples $\{(q,a_q+t):q\in b\}$, $t\ne0$, which are those of the vertical Pasch configurations through $\beta$; the remaining auxiliary triples lie over those of $G$, $|A|$ over each.

(d) Let $\beta,\beta_1,\beta_2$ be a residual chain of $G\otimes A$, with central block $\beta$ over $b$ and ends $\beta_\nu$ over $b_\nu$. First, $b_\nu\ne b$: two distinct intersecting blocks over $b$, say $\{(i,a),(j,x),(k,a+x)\}$ and $\{(i,a),(j,y),(k,a+y)\}$, belong to the vertical Pasch configuration \eqref{eq:vertical} with $t=x+y$, so $\beta_\nu$ would not be residual. Next, $b_\nu$ lies in no Pasch configuration through $b$: otherwise the two points of $b_\nu$ outside $b$ see two points of $b$, hence by (a) the two points of $\beta_\nu$ outside $\beta$ see two points of $\beta$, and by Lemma~\ref{lem:Pclosed}\,\ref{it:two} and~\ref{it:disj} the block $\beta_\nu$ lies in a Pasch configuration through $\beta$. The attachment points of $\beta_1,\beta_2$ are different points of $\beta$, so $b_1,b_2$ meet $b$ in different points; and $b_1\cap b_2=\varnothing$, since otherwise $b,b_1,b_2$ would form a triangle and, by (T), $b_1$ would lie in a Pasch configuration through $b$. It follows that $b,b_1,b_2$ is a residual chain of $G$, and by (G) it lies in a grid $D$ of $G$. Seven of the nine points of $D$ carry the labels prescribed by the given chain. Each of the two remaining points lies on a block of $D$ whose other two points are labelled, and the label sum zero on that block determines its label. The sixth block equation then holds, because the sum of all six block equations is zero, each point of $D$ lying on two blocks of $D$. The six labelled blocks form a grid of $G\otimes A$ containing the given chain. For the last assertion, $\iota(i)+\iota(j)+\iota(k)=0$ and $a+a'+a''=0$ on every block, and $(\iota(i),a)$ is nonzero and injective since $\iota$ is.
\end{proof}

\begin{example}\label{ex:doubles}
By (c), doubling changes the type by $(\pi,\mu,\psi)\mapsto(2\pi+1,2\mu,2\psi)$. The double of the Pasch configuration is $\Sigma_1$, and the doubles of the generalized quadrangles of order $(2,t)$, of type $(0,3t,0)$, have type $(1,6t,0)$. The double of $H_{21}$ is a regular Pasch-closed system on $42$ points with $r=12$, $168$ blocks and uniform type $(9,6,0)$, which would force the Peirce multiplicities $(n_{-1},n_{-1/2},n_{1/2})=(9,8,24)$ for any Hsiang decoration, with $(n_{-1},d)=(9,2)$ (Theorem~\ref{thm:B}); nevertheless it has no Hsiang decoration (Example~\ref{ex:H21double}).
\end{example}

\begin{remark}[Signs on $G\otimes A$]\label{rem:tensor-signs}
Assume $|A|>1$ and $\B\ne\varnothing$. A decoration $\delta$ of $G$ pulls back to the decoration $\delta(\beta)=\delta(b)$ of $G\otimes A$, for $\beta$ over $b$. Its vertical Pasch configurations are positive, since their four blocks lie over the same block; so a pulled-back decoration cannot have all Pasch signs negative. Any decoration with this property must vary within the fibres. For the Latin systems this is settled by Corollary~\ref{cor:latin-sign}, and for the double of $H_{21}$ there is no such decoration (Example~\ref{ex:H21double}).\end{remark}

\begin{example}[All unsigned conditions without a Hsiang decoration]\label{ex:H21double}
Let $G=H_{21}\otimes\F_2$. Since $H_{21}$ is Hsiang (Example~\ref{ex:H21}), it satisfies (T), (S), (G) and $\psi\equiv0$ by Theorem~\ref{thm:characterization}, and by Proposition~\ref{prop:tensor} so does $G$; it is regular of uniform type $(9,6,0)$ and has the same counts as those required by the pair $(n_{-1},d)=(9,2)$. Nevertheless $G$ has no Hsiang decoration. Write $a_\nu^x$ for the point $((a,\nu),x)$ of $G$, where $a\in\F_2^3\setminus\{0\}$ is written as an integer $1\le a\le7$ in binary notation, $\nu\in\{1,2,3\}$ and $x\in\F_2$; so the blocks of $G$ are the triples $\{a_1^x,b_2^y,(a+b)_3^{x+y}\}$ with $a\ne b$. Table~\ref{tab:H21cert} lists fifteen Pasch configurations of $G$, given by their blocks. One checks directly that each row is a Pasch configuration and that each of the $30$ blocks occurring in the table occurs in exactly two rows. Since fifteen is odd, Lemma~\ref{lem:syzygy} shows that \eqref{eq:allneg} has no solution, and $G$ is not Hsiang by Theorem~\ref{thm:B}\,(i).

\begin{table}[htbp]
\centering\footnotesize
\renewcommand{\arraystretch}{1.3}
\begin{tabular}{lllll}
\toprule
$\Omega_{1}$ & $\{3_1^1,1_2^0,2_3^1\}$ & $\{4_1^0,1_2^0,5_3^0\}$ & $\{4_1^0,6_2^1,2_3^1\}$ & $\{3_1^1,6_2^1,5_3^0\}$\\
$\Omega_{2}$ & $\{2_1^0,6_2^1,4_3^1\}$ & $\{2_1^0,7_2^0,5_3^0\}$ & $\{3_1^1,7_2^0,4_3^1\}$ & $\{3_1^1,6_2^1,5_3^0\}$\\
$\Omega_{3}$ & $\{1_1^0,5_2^0,4_3^0\}$ & $\{1_1^0,5_2^1,4_3^1\}$ & $\{1_1^1,5_2^1,4_3^0\}$ & $\{1_1^1,5_2^0,4_3^1\}$\\
$\Omega_{4}$ & $\{1_1^0,4_2^0,5_3^0\}$ & $\{1_1^0,7_2^0,6_3^0\}$ & $\{2_1^0,4_2^0,6_3^0\}$ & $\{2_1^0,7_2^0,5_3^0\}$\\
$\Omega_{5}$ & $\{3_1^0,1_2^0,2_3^0\}$ & $\{6_1^0,1_2^0,7_3^0\}$ & $\{6_1^0,4_2^0,2_3^0\}$ & $\{3_1^0,4_2^0,7_3^0\}$\\
$\Omega_{6}$ & $\{1_1^0,5_2^1,4_3^1\}$ & $\{1_1^0,7_2^0,6_3^0\}$ & $\{3_1^1,7_2^0,4_3^1\}$ & $\{3_1^1,5_2^1,6_3^0\}$\\
$\Omega_{7}$ & $\{1_1^0,3_2^0,2_3^0\}$ & $\{1_1^0,4_2^0,5_3^0\}$ & $\{6_1^0,4_2^0,2_3^0\}$ & $\{6_1^0,3_2^0,5_3^0\}$\\
$\Omega_{8}$ & $\{1_1^1,3_2^0,2_3^1\}$ & $\{1_1^1,6_2^1,7_3^0\}$ & $\{4_1^0,6_2^1,2_3^1\}$ & $\{4_1^0,3_2^0,7_3^0\}$\\
$\Omega_{9}$ & $\{3_1^1,1_2^0,2_3^1\}$ & $\{7_1^0,1_2^0,6_3^0\}$ & $\{7_1^0,5_2^1,2_3^1\}$ & $\{3_1^1,5_2^1,6_3^0\}$\\
$\Omega_{10}$ & $\{1_1^0,3_2^0,2_3^0\}$ & $\{1_1^0,5_2^0,4_3^0\}$ & $\{7_1^0,5_2^0,2_3^0\}$ & $\{7_1^0,3_2^0,4_3^0\}$\\
$\Omega_{11}$ & $\{4_1^0,1_2^0,5_3^0\}$ & $\{6_1^0,1_2^0,7_3^0\}$ & $\{4_1^0,3_2^0,7_3^0\}$ & $\{6_1^0,3_2^0,5_3^0\}$\\
$\Omega_{12}$ & $\{2_1^0,4_2^0,6_3^0\}$ & $\{2_1^0,5_2^0,7_3^0\}$ & $\{3_1^0,4_2^0,7_3^0\}$ & $\{3_1^0,5_2^0,6_3^0\}$\\
$\Omega_{13}$ & $\{1_1^1,3_2^0,2_3^1\}$ & $\{1_1^1,5_2^1,4_3^0\}$ & $\{7_1^0,5_2^1,2_3^1\}$ & $\{7_1^0,3_2^0,4_3^0\}$\\
$\Omega_{14}$ & $\{3_1^0,1_2^0,2_3^0\}$ & $\{7_1^0,1_2^0,6_3^0\}$ & $\{7_1^0,5_2^0,2_3^0\}$ & $\{3_1^0,5_2^0,6_3^0\}$\\
$\Omega_{15}$ & $\{1_1^1,5_2^0,4_3^1\}$ & $\{1_1^1,6_2^1,7_3^0\}$ & $\{2_1^0,6_2^1,4_3^1\}$ & $\{2_1^0,5_2^0,7_3^0\}$\\
\bottomrule
\end{tabular}
\caption{Fifteen Pasch configurations of $H_{21}\otimes\F_2$ covering each of their blocks twice.}\label{tab:H21cert}
\end{table}
The ordinary double of $H_{21}$ is not covered by Proposition~\ref{prop:double-Hsiang}, which requires a triangle-free base.

This example and Theorem~\ref{thm:counterexample} separate the two parts of Theorem~\ref{thm:characterization}. The odd double of the grid satisfies the sign conditions \ref{cond:pasch}--\ref{cond:grid} for suitable decorations but violates (G), whereas $H_{21}\otimes\F_2$ satisfies all the unsigned conditions \ref{cond:pc}, \ref{cond:psi}, \ref{cond:completion} but its Pasch sign equations are inconsistent.
\end{example}

\subsection{Twisted doubles and the limit of spectral rigidity}\label{sec:twist}

For $\tau:\B\to\F_2$, define a PSTS $G_\tau$ on $P\times\F_2$ by taking the blocks
\begin{equation}\label{eq:twist}
\{(i,x),(j,y),(k,z)\},\qquad
\{i,j,k\}=b\in\B,\quad x+y+z=\tau(b).
\end{equation}
Write $\rho(i,x)=i$. The restriction of $\rho$ to each individual block is a bijection onto its image. Points with the same projection are never collinear. For collinear $i,j$ in $G$, the third point on the block through $(i,x),(j,y)$ is $(i\wedge j,\tau(b)+x+y)$, where $b$ is the block through $i,j$. This proves the PSTS property. The four blocks projecting to $b$ form a \emph{vertical} Pasch configuration, since each of the six points over $b$ occurs twice. The ordinary double is $G_0$.

\begin{lemma}\label{lem:twist}
If $G$ is Pasch-closed, $G_\tau$ is Pasch-closed if and only if
\begin{equation}\label{eq:twist-pasch}
\sum_{b\in\Omega}\tau(b)=0,\qquad \Omega\in\Pst.
\end{equation}
In particular, every twist of a triangle-free PSTS is Pasch-closed, and all its Pasch configurations are vertical.
\end{lemma}
\begin{proof}
Axiom \textup{(S)} follows from the collinearity description. The projections of the three vertices of any triangle in the double are distinct and pairwise collinear. If their projections form a base block $b$, the triangle has three sides projecting to $b$. For vertex labels $x,y,z$, the three outer labels are $\tau(b)+x+y$, $\tau(b)+y+z$, and $\tau(b)+z+x$. Their sum is $\tau(b)$, so the outer points constitute a block.

Otherwise the triangle projects to a base triangle. Its outer points form a base block by \textup{(T)}. The sum of the three outer labels is the sum of the twists on the three sides of the base triangle. The outer points thus form a block upstairs precisely when this sum equals the twist of the fourth block. Every base triangle lifts by assigning arbitrary labels to its three vertices and taking the prescribed blocks. Consequently the required condition is \eqref{eq:twist-pasch}. When the base is triangle-free, only the first possibility occurs.
\end{proof}

For a Pasch-closed twisted double, the counts relative to a block $\beta$ above $b$ follow from the collinearity description:
\begin{equation}\label{eq:twist-count}
\pi(\beta)=2\pi(b)+1,\qquad
\mu(\beta)=2\mu(b),\qquad
\psi(\beta)=2\psi(b).
\end{equation}
Indeed, for any block in a Pasch-closed system the external points seeing two points of the block fall into disjoint triples, one per Pasch configuration, by uniqueness of the completion of a triangle and \textup{(S)}. Those seeing only one fall into pairs, one per residual block, by Lemma~\ref{lem:local}. Each external point of $b$ has two lifts seeing the same number of points of $\beta$ as the original point sees of $b$. The remaining three points over $b$ each see two points of $\beta$. This proves \eqref{eq:twist-count}. Each block through $i$ has two lifts through $(i,x)$, so $r_{G_\tau}(i,x)=2r_G(i)$.

Relabelling the two points of each fibre by $x\mapsto x+\varepsilon(i)$ replaces $\tau(b)$ by $\tau(b)+\sum_{i\in b}\varepsilon(i)$. Thus the space of twists satisfying \eqref{eq:twist-pasch} up to fibre relabelling is
\begin{equation}\label{eq:twist-quotient}
\frac{\bigl\{\tau\in\F_2^{\B}:\sum_{b\in\Omega}\tau(b)=0\text{ for every }\Omega\in\Pst\bigr\}}
{\bigl\{(\sum_{i\in b}\varepsilon(i))_{b\in\B}:\varepsilon\in\F_2^P\bigr\}}.
\end{equation}
Each point of a Pasch configuration lies on two of its blocks, so the denominator lies in the numerator. The equivalence here is isomorphism commuting with projection to the fixed base $G$. Every such isomorphism permutes the two points over each $i$ and hence arises from some $\varepsilon\in\F_2^P$.

\begin{lemma}\label{lem:gridprojection}
Let $G$ be triangle-free and let $\tau:\B\to\F_2$. For any grid in $G_\tau$, projection maps its nine points bijectively onto the points of a grid in $G$ and its six blocks bijectively onto the blocks of that grid. For each grid $D$ in $G$ there exists a grid in $G_\tau$ projecting onto $D$ if and only if
\begin{equation}\label{eq:grid-parity}
\sum_{b\in D}\tau(b)=0.
\end{equation}
\end{lemma}
\begin{proof}
Consider a grid upstairs. If two rows project to the same block $L$, any column projecting to a different block would meet the two rows in points with identical projections, contrary to injectivity on the column. So all columns project to $L$, which then forces all rows to project to $L$. This would put nine points in the six-point preimage of $L$. Hence the row projections are distinct, and so are the column projections.

Suppose a row and a column have common projection $L$. Their intersection projects to one point of $L$, and the intersections with the other two columns and other two rows project to the two remaining points. Choose another row and column whose intersections with $L$ occur at different points. Their projections cannot coincide, since they meet $L$ at distinct points. Their projections meet each other, and together with $L$ form a triangle, contradicting triangle-freeness. Consequently, all six projected blocks are distinct. If two intersection points of the projected grid with different row and column indices coincided, the projection of the row of the first and the column of the second would meet at that same point. The PSTS property would then contradict injectivity on that row. This proves that the projection is an isomorphism to a grid.

Summing \eqref{eq:twist} over the six blocks of a lifted grid gives \eqref{eq:grid-parity}, since each point is counted twice. Conversely, labels on the nine points of a base grid with prescribed sums on its six blocks constitute a system over $\F_2$ whose coefficient matrix is the incidence matrix of the connected graph $K_{3,3}$. Its image is the space of even-sum vectors on the six vertices, because the incidence vectors of edges of a spanning tree generate that space. Thus \eqref{eq:grid-parity} suffices.
\end{proof}

\begin{theorem}[Odd grid double]\label{thm:counterexample}
There exists a regular PSTS $G$ on $18$ points of uniform type $(1,6,0)$ such that $G$ is Pasch-closed, contains no grid, and fails \textup{(G)}. Some decoration of $G$ is negative on every Pasch configuration, but no decoration of $G$ is Hsiang.
\end{theorem}
\begin{proof}
Let $G$ be the nine-point grid and choose $\tau$ with $\sum_{b\in\B}\tau(b)=1$. By Lemma~\ref{lem:twist}, $G_\tau$ is Pasch-closed with only vertical Pasch configurations. The base has $r=2$ and type $(0,3,0)$, so \eqref{eq:twist-count} yields $r=4$ and type $(1,6,0)$ upstairs. It has $18$ points and $24$ blocks. Each vertical Pasch configuration can be made negative by selecting one negative block over each base block. By Lemma~\ref{lem:gridprojection}, $G_\tau$ contains no grid. It meets conditions \ref{cond:pc}--\ref{cond:grid} of Theorem~\ref{thm:characterization}.

Take a block lying over a row of $G$. Two blocks over distinct columns through two points of that row can be chosen to meet the lifted row at the prescribed points. They are disjoint residual blocks. Because no grid exists, \textup{(G)} fails, and Theorem~\ref{thm:characterization} excludes every Hsiang decoration.
\end{proof}

\begin{proposition}[Ordinary doubles of triangle-free Hsiang systems]\label{prop:double-Hsiang}
If $G$ is a triangle-free Hsiang PSTS with Hsiang decoration $\delta_0$, the ordinary double $G\otimes\F_2$ admits the Hsiang decoration
\begin{equation}\label{eq:double-sign}
\delta(\beta)=\delta_0(b)(-1)^{(x+y+z)/2},
\end{equation}
where $\beta$ lies over $b$ and the labels $x,y,z\in\{0,1\}$ have even sum. The exponent is evaluated over the integers.
\end{proposition}
\begin{proof}
Theorem~\ref{thm:characterization} gives $\psi\equiv0$ and (G) for $G$. By Lemma~\ref{lem:twist} and \eqref{eq:twist-count}, the double is Pasch-closed with $\psi\equiv0$, and its only Pasch configurations are vertical. The four label triples over a base block are $000,011,101,110$, so their product of signs is $-1$ by \eqref{eq:double-sign}.

Every grid upstairs projects bijectively to a grid downstairs by Lemma~\ref{lem:gridprojection}. The base sign product is negative by Theorem~\ref{thm:characterization}. The sum of the six exponents in \eqref{eq:double-sign} equals the sum of the nine point labels of the grid, since each point belongs to two blocks. This sum is even, as each of the three rows has even label sum. So every grid upstairs is negative.

Finally, (G) passes to the ordinary double by Proposition~\ref{prop:tensor}(d). All five conditions of Theorem~\ref{thm:characterization} now hold.

\end{proof}

\begin{corollary}\label{cor:double-quadrangles}
The ordinary doubles of the generalized quadrangles of order $(2,t)$ for $t=1,2,4$ are regular Hsiang PSTS with $6(2t+1)$ points, uniform type $(1,6t,0)$ and Peirce parameters $(n_{-1},d)=(1,2t)$.
\end{corollary}
\begin{proof}
Use Corollary~\ref{cor:E}, Proposition~\ref{prop:double-Hsiang} and the count \eqref{eq:twist-count}.
\end{proof}

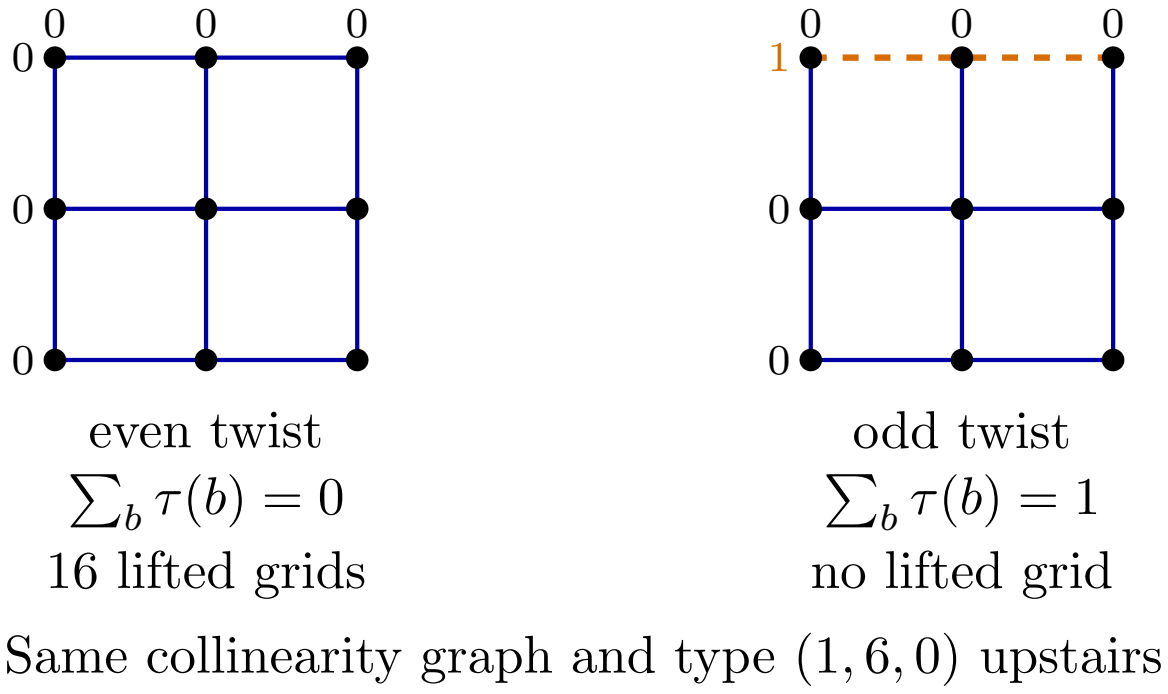
\begin{figure}[htbp]
\centering
\begin{tikzpicture}[scale=1,
  zero/.style={draw=blue!65!black,thick},
  one/.style={draw=orange!85!black,very thick,dashed},
  pt/.style={circle,fill=black,inner sep=1.5pt}]
\begin{scope}
  \foreach \x in {0,1,2} \draw[zero] (\x,0)--(\x,2);
  \foreach \y in {0,1,2} \draw[zero] (0,\y)--(2,\y);
  \foreach \x in {0,1,2} \foreach \y in {0,1,2} \node[pt] at (\x,\y) {};
  \foreach \x in {0,1,2} \node[font=\scriptsize,above] at (\x,2) {$0$};
  \foreach \y in {0,1,2} \node[font=\scriptsize,left] at (0,\y) {$0$};
  \node[font=\small] at (1,-.46) {even twist};
  \node[font=\small] at (1,-.94) {$\sum_b\tau(b)=0$};
  \node[font=\small] at (1,-1.42) {$16$ lifted grids};
\end{scope}
\begin{scope}[xshift=5cm]
  \foreach \x in {0,1,2} \draw[zero] (\x,0)--(\x,2);
  \foreach \y in {0,1} \draw[zero] (0,\y)--(2,\y);
  \draw[one] (0,2)--(2,2);
  \foreach \x in {0,1,2} \foreach \y in {0,1,2} \node[pt] at (\x,\y) {};
  \foreach \x in {0,1,2} \node[font=\scriptsize,above] at (\x,2) {$0$};
  \foreach \y in {0,1} \node[font=\scriptsize,left] at (0,\y) {$0$};
  \node[font=\scriptsize,left,text=orange!85!black] at (0,2) {$1$};
  \node[font=\small] at (1,-.46) {odd twist};
  \node[font=\small] at (1,-.94) {$\sum_b\tau(b)=1$};
  \node[font=\small] at (1,-1.42) {no lifted grid};
\end{scope}
\node[font=\small] at (3.5,-1.98) {Same collinearity graph and type $(1,6,0)$ upstairs};
\end{tikzpicture}
\caption{Twist labels on the six base blocks of the grid. The two representatives have respectively even and odd total twist. The parity condition \eqref{eq:grid-parity} determines whether the base grid lifts; it is not seen by the block spectra in \eqref{eq:double-spectrum}.}\label{fig:double-comparison}
\end{figure}

\begin{remark}[Two doubles of the grid]\label{rem:even}
For the nine-point grid there are exactly two twist classes in \eqref{eq:twist-quotient}, distinguished by total twist, because the block--point incidence matrix of the grid is the incidence matrix of $K_{3,3}$, whose image consists of all even-sum vectors on its six vertices. Consequently, the even class is isomorphic to the ordinary double, which is Hsiang by Proposition~\ref{prop:double-Hsiang}; the odd class has no Hsiang decoration by Theorem~\ref{thm:counterexample}. Both have the same collinearity graph because collinearity in a double depends only on the projections.

For any block $\beta$ of either double and any decoration negative on every Pasch configuration, put $n_\lambda=\dim\ker(L(c_\beta)-\lambda\Id)$. Then
\begin{equation}\label{eq:double-spectrum}
(n_1,n_{-1},n_{-1/2},n_{1/2},n_0)=(1,1,8,8,0).
\end{equation}
Indeed, each block has type $(1,6,0)$ and its unique incident Pasch configuration is negative, so this is Theorem~\ref{thm:A} with $\nu=0$. The even double has sixteen grids, since every lifted grid corresponds to a labelling whose sum along each of the six base blocks is even, a system of rank five on nine labels, so there are $2^{9-5}=16$ of them. The odd double has none. Figure~\ref{fig:double-comparison} displays the distinction. (The comparison concerns block spectra only, not the spectra of $L(x)$ for arbitrary $x$.)
\end{remark}

\FloatBarrier

\subsection{Binary embeddings and residual chains}\label{sec:binary}

\begin{theorem}[Binary embedding criterion]\label{thm:embedding}
A Pasch-closed PSTS satisfying $\psi\equiv0$ and admitting an injective binary embedding satisfies \textup{(G)}. Here a binary embedding is an injection $\iota:P\to V\setminus\{0\}$ into a vector space over $\F_2$ such that $\iota(i)+\iota(j)+\iota(k)=0$ for each block $\{i,j,k\}$.
\end{theorem}
\begin{proof}
Fix any residual chain as in \eqref{eq:chain}. By Lemma~\ref{lem:local}, neither $p$ nor $q$ is collinear with $a$ or $v$, and neither $r$ nor $s$ is collinear with $a$ or $u$. Applying $\psi\equiv0$ to each of $p,q$ and the block $\{v,r,s\}$, and to each of $r,s$ and the block $\{u,p,q\}$, shows that the bipartite graph of collinearities between $\{p,q\}$ and $\{r,s\}$ has no isolated vertex. Since both parts have size two, it has a perfect matching. Relabel so that $p,r$ and $q,s$ are collinear. Put $d=p\wedge r$ and $f=q\wedge s$.

Neither $d$ nor $f$ belongs to $S\cup\{u,v\}$. For example, $d$ cannot be $a$ by residuality, and membership in $\{q,s,u,v\}$ would contradict uniqueness of the block through $p,q$, $r,s$, $p,u$, or $r,v$, respectively. The argument for $f$ is symmetric. Because $a$ sees neither $p$ nor $r$, the condition $\psi(\{p,r,d\})=0$ forces $a$ to see $d$. Put $h=a\wedge d$. The binary block relations give
\begin{equation}\label{eq:embedding-1}
\begin{aligned}
\iota(h)&=\iota(a)+\iota(d)=\iota(u)+\iota(v)+\iota(p)+\iota(r)\\
&=\iota(q)+\iota(s)=\iota(f).
\end{aligned}
\end{equation}
Thus $h=f$ by injectivity. In particular $f\ne d$, and the blocks
\begin{equation}\label{eq:embedding-2}
\{p,r,d\},\qquad \{a,d,f\},\qquad \{q,s,f\}
\end{equation}
form a second chain over $S$ with distinguished point $a$. The completion is the one drawn in Figure~\ref{fig:closure-two}; by Lemma~\ref{lem:pair}, its union with the given chain is a grid. This proves \textup{(G)}.
\end{proof}

\begin{corollary}\label{cor:binary-sufficient}
For a Pasch-closed PSTS with at least one block, $\psi\equiv0$ and an injective binary embedding, a decoration is Hsiang if and only if every Pasch configuration and grid is negative.
\end{corollary}

\begin{remark}
The odd double of the grid is not binary-embeddable. For any map $\iota$ satisfying the binary block relations, let $D_i=\iota(i,0)+\iota(i,1)$. Comparing pairs of vertical blocks shows that $D_i=D_j=D_k$ for every base block. By connectedness of the grid these differences equal a common $D$. The relation on a block upstairs becomes
\begin{equation}\label{eq:binary-sufficient-1}
\sum_{i\in b}\iota(i,0)=\tau(b)D.
\end{equation}
Summing over the six base blocks yields $0=D$, by odd total twist. Thus every such map identifies both points of each fibre. More generally the universal binary representation of any PSTS is the quotient of the vector space with basis indexed by $P$ by the subspace generated by $e_i+e_j+e_k$ for all blocks; this is the universal embedding over $\F_2$ in the sense of Ronan \cite{Ronan1987}. An injective binary embedding exists precisely when the images of the basis are distinct and nonzero. In the Latin systems $T(H)$ an explicit embedding is $(a,\nu)\mapsto(a,\eta_\nu)$ into $H\oplus\F_2^2$, where $\eta_1,\eta_2,\eta_3$ are the three nonzero vectors of $\F_2^2$. The deleted-point systems $T^*(H)$ inherit this embedding. For the other two generalized quadrangles, the embedding is given by the nonzero singular vectors in Appendix~\ref{app:jordan}.
\end{remark}

\section{The extremal geometries and their decorations}\label{sec:regimes}

Let $G$ be Pasch-closed. By Proposition~\ref{prop:decomp} every block $b$ has a type $(\pi(b),\mu(b),\psi(b))$. The type is a purely combinatorial invariant of $b$ in the undecorated system $G$; it does not depend on any decoration. By Theorem~\ref{thm:A} the type determines the spectrum of $c_b$ in $\alg^\delta(G)$ up to the single parameter $\nu_\delta(b)$, which is the only place where the decoration enters. We say that $G$ is of \emph{quadrangle type} if $\pi\equiv0$ and of \emph{Fischer type} if $\mu\equiv0$.

\subsection{Quadrangle type}\label{sec:quadrangle}
\begin{proposition}\label{prop:trianglefree}
A Pasch-free PSTS is Pasch-closed if and only if it contains no triangle. For such a system and every block $b$, every point outside $b$ is collinear with at most one point of $b$, and for every decoration $\delta$
\begin{equation}\label{eq:trianglefree-1}
\spec L(c_b)=\{1,\ (\tfrac12)^{\mu(b)},\ (-\tfrac12)^{2+\mu(b)},\ 0^{\psi(b)}\}.
\end{equation}
\end{proposition}
\begin{proof}
If $G$ is Pasch-free, (T) amounts to the absence of triangles. Conversely, if there are no triangles, (T) holds vacuously, and a point $l\notin b$ collinear with two points $i,j$ of $b$ would give the triangle formed by $b$ and the blocks through $i,l$ and through $j,l$; so (S) holds, and in fact $l$ sees at most one point of $b$. The spectrum is Theorem~\ref{thm:A} with $\pi=\nu=0$.
\end{proof}

Thus in a system of quadrangle type the spectrum of every $c_b$ is independent of the decoration, and the Pasch signs carry no information. The regular ones with more than one block and $\psi\equiv0$ are precisely the generalized quadrangles of order $(2,t)$, and Corollary~\ref{cor:E} shows which of them are Hsiang. Among their decorations only special ones are Hsiang. For the $3\times3$ grid there are two gauge classes, represented by the determinant (Hsiang) and the permanent (not Hsiang), distinguished by the product of all six block signs.

\subsection{Fischer type}\label{sec:fischer}
A \emph{Fischer space} is a partial linear space with three points on each line in which any two intersecting lines generate (as a subspace) either a dual affine plane of order $2$ or an affine plane of order $3$; it is \emph{symplectic} if affine planes do not occur \cite{Buekenhout1974,Hall1989,CuypersHall1995}. The dual affine plane of order $2$ is nothing but the Pasch configuration (six points, four lines, two lines through each point). Connected Fischer spaces have the standard realization by $3$-transposition groups (modulo their centre): points are the distinguished conjugacy class of involutions, and lines are the triples $\{s,t,s^t\}$ for non-commuting $s,t$.

\begin{proposition}\label{prop:fischer}
A PSTS is Pasch-closed with $\mu\equiv0$ if and only if it is a symplectic Fischer space. In a Pasch-closed system every Pasch configuration is a subspace.
\end{proposition}
\begin{proof}
Let $G$ be Pasch-closed and $\Omega\in\Pst(b)$ as in \eqref{eq:Pasch}. By Lemma~\ref{lem:Pclosed}\,\ref{it:closed} the only collinear pairs among its six points are those on its four blocks, so $\Omega$ is a subspace. If $b'$ meets $b$ in a point and $\mu\equiv0$, then $b'$ lies in some $\Omega\in\Pst(b)$; the other two blocks of $\Omega$ each contain a point of $b\setminus b'$ and a point of $b'\setminus b$, so the subspace generated by $b,b'$ is $\Omega$, a dual affine plane. Therefore $G$ is a symplectic Fischer space.

Conversely let $G$ be a symplectic Fischer space. (T): if three blocks form a triangle, two of them generate a dual affine plane $D$; the third contains two vertices, which lie in $D$, hence lies in $D$, and the fourth block of $D$ consists of the three outer points. (S): if $l\notin b$ is collinear with two points $i,j$ of $b$, the blocks through $i,l$ and through $j,l$ generate a dual affine plane $D\supset b$; in $D$ the point $l$ is not collinear with the third point $k$ of $b$, and since $D$ is a subspace (closed under every ambient line through two of its points), neither is it in $G$. Finally, a block meeting $b$ in one point generates with $b$ a dual affine plane, which is a Pasch configuration through $b$; so $\mu(b)=0$.
\end{proof}

\begin{example}[Classical symplectic Fischer spaces]\label{ex:fischer}
(1) $G_2(m)$ is the Fischer space of $S_m$ (Example~\ref{ex:G2m}).

(2) For $Sp(2n,2)$, fix a nondegenerate alternating form $\omega$ on $\F_2^{2n}$. The points are the nonzero vectors of $\F_2^{2n}$, lines are the triples $\{u,v,u+v\}$ with $\omega(u,v)=1$. A point $w$ satisfies $\omega(w,u)+\omega(w,v)+\omega(w,u+v)=0$, so it sees $0$ or $2$ points of a line: $\mu=0$. The external points seeing two points of $\{u,v,u+v\}$ are the $3\cdot2^{2n-2}-3$ vectors $w\notin\{u,v,u+v\}$ with $(\omega(w,u),\omega(w,v))\ne(0,0)$, and those seeing none are the nonzero vectors of $\langle u,v\rangle^\perp$; hence
\begin{equation}\label{eq:fischer-5}
\pi=\psi=2^{2n-2}-1.
\end{equation}
The even-weight vectors of $\F_2^{2n+2}$ modulo the all-one vector, with the dot product, form a symplectic space of dimension $2n$, in which $\omega(e_i+e_j,e_k+e_l)=|\{i,j\}\cap\{k,l\}|\bmod 2$; so for $n\ge2$ the points $e_i+e_j$ span a copy of $G_2(2n+2)$, closed under the lines of $Sp(2n,2)$ (for $n=1$ complementary pairs give the same point).

(3) For $O^\pm(2n,2)$: the same with points restricted to the nonsingular vectors of a quadratic form $Q$ polarizing to $\omega$. Here $\psi>0$ for $n\ge2$: $\langle u,v\rangle^\perp$ is nondegenerate of dimension $2n-2\ge2$, and $Q$ cannot vanish on it, since otherwise $\omega(x,y)=Q(x+y)+Q(x)+Q(y)$ would vanish there.

(4) The Weyl groups of simply laced root systems: points are the root lines, represented by positive roots, and blocks are the triples $\{\alpha,\beta,\alpha\pm\beta\}$ spanning a subsystem of type $A_2$. For a block $b$ the points collinear with no point of $b$ are the root lines orthogonal to the $A_2$ subsystem spanned by $b$. This orthogonal subsystem is empty in $A_2$ and of type $A_{m-3}$ in $A_m$ for $m\ge3$, $D_{m-3}$ in $D_m$ (empty for $m=4$, and $D_2=A_1+A_1$ for $m=5$), $A_2+A_2$ in $E_6$, $A_5$ in $E_7$ and $E_6$ in $E_8$. It follows that $\psi=0$ only for $A_2$, $A_3$ and $D_4$, whose Fischer spaces are $T(0)$, $\Sigma_0=G_2(4)$ and $\Sigma_1=G_2(4)\otimes\F_2$, in accordance with Theorem~\ref{thm:latin}. By Theorem~\ref{thm:B}\,(ii), $\psi>0$ excludes Hsiang decorations in all other cases.
\end{example}

\begin{example}[The systems $\Sigma_k$]\label{ex:Sigma}
Let
\begin{equation}\label{eq:Sigma-1}
\Sigma_k=T(\F_2^{\,k+1})\cong G_2(4)\otimes\F_2^{\,k}
\end{equation}
be the Latin systems of \ref{E:latin}. By Proposition~\ref{prop:tensor}, applied to the Pasch configuration $G_2(4)$ of type $(1,0,0)$, $\Sigma_k$ is Pasch-closed of type $(2^{k+1}-1,0,0)$, with $r=2^{k+1}$ blocks through each point; by Proposition~\ref{prop:fischer} it is a symplectic Fischer space. More generally, $G_2(m)\otimes\F_2$ is the Fischer space of the Weyl group $W(D_m)$ (positive roots $e_i\pm e_j$). By Proposition~\ref{prop:composition}, $\Sigma_0,\Sigma_1,\Sigma_2$ are Hsiang PSTS realizing
\begin{equation}\label{eq:Sigma-2}
(n_{-1},d)=(1,0),\ (3,0),\ (7,0),\qquad n=6,12,24 .
\end{equation}
$\Sigma_3$ is not a Hsiang PSTS: by Theorem~\ref{thm:B} it would realize $(n_{-1},d)=(15,0)$, which is excluded by the classification for $d=0$ (Table~\ref{tab:adm}). Corollary~\ref{cor:latin-sign} gives the stronger conclusion that no decoration negative on every Pasch configuration exists for $\Sigma_3$.
\end{example}

\subsection{The Fischer-type Hsiang classification}
\begin{theorem}[Latin classification]\label{thm:latin}
Let $G$ be a Pasch-closed PSTS with at least one block such that $\mu\equiv0$ and $\psi\equiv0$ on all blocks $b$ of $G$. Then there exists a finite elementary abelian $2$-group $H$, possibly trivial, such that $G$ is isomorphic to the PSTS $T(H)$ with point set $H\times\{1,2,3\}$ and block set consisting of all triples
\begin{equation}\label{eq:latin-1}
\{(a,1),(b,2),(a+b,3)\},\qquad a,b\in H.
\end{equation}
\end{theorem}
\begin{proof}
Every point outside a block sees exactly two points of the block. Indeed, \textup{(S)} and $\psi=0$ allow only one or two collinearities, and a point seeing exactly one belongs to a residual block, since otherwise it would be an auxiliary point in a Pasch configuration and would see two points of the block.

Define $x\sim y$ if $x=y$ or $x,y$ are noncollinear. If $x\sim z$ and $z\sim y$ with $x,y$ collinear, then (unless two of the points coincide, in which event transitivity is immediate) $z$ is external to their block and sees at most one point of it, a contradiction. So $\sim$ is an equivalence relation and the collinearity graph is complete multipartite. A block meets three distinct parts. A point in a fourth part would see all three points of the block, contrary to \textup{(S)}. Hence there are exactly three parts. Every pair of points in different parts lies on a block, which has its third point in the remaining part, so the system is described by a Latin square. Label the third part by a set $H$ and fix a block with third label $0$. Give a point of the first part the label of the third point on its block with the fixed second point. Label the second part analogously using the fixed first point. Each labelling is bijective by uniqueness and existence of blocks through points of different parts. If $a*b$ is the third label on the block with first two labels $a,b$, then
\begin{equation}\label{eq:latin-2}
0*a=a*0=a,\qquad a\in H.
\end{equation}

If $a\ne a'$ and $a*b=a'*b'$, the three blocks corresponding to $(a,b)$, $(a',b')$, and $(a',b)$ form a triangle whose outer points must form the block corresponding to $(a,b')$. Consequently, $a*b'=a'*b$. Writing $L_a(b)=a*b$, this says that $L_{a'}^{-1}L_a$ has square the identity. The assertion holds also when $a'=a$. Since $L_0=\Id$, each $L_a$ has square the identity, and the preceding relation implies that the $L_a$ commute. The permutation group generated by these maps is elementary abelian and acts transitively on $H$, since $L_a(0)=a$. A faithful transitive action of an abelian group is regular. An element fixing $0$ fixes every point by commutativity and transitivity, and thus is the identity. Identifying $H$ with this group by evaluation at $0$ identifies $*$ with its group operation.
\end{proof}

\subsection{Hsiang decorations of Clifford type}\label{sec:clifford}
Most Hsiang decorations in this paper are produced by the following elementary criterion.

\begin{lemma}\label{lem:clifford}
Let $G$ be a PSTS with at least one block and a decoration $\delta$. Let $X$ be a set of pairwise noncollinear points meeting every block in exactly one point; put $Y=P\setminus X$. For $x\in X$ let $A_x$ be the $Y\times Y$ matrix with entries $(A_x)_{ac}=\delta(x,a,c)$ if $\{x,a,c\}$ is a block and $0$ otherwise. If
\begin{equation}\label{eq:cliffrel}
A_xA_{x'}+A_{x'}A_x=2\,\delta_{xx'}\Id\qquad(x,x'\in X),
\end{equation}
then $\delta$ is a Hsiang decoration of $G$.
\end{lemma}
\begin{proof}
Write $z=(x,y)$ with $x\in\R^X$, $y\in\R^Y$, and $A(x)=\sum_{x'\in X}x_{x'}A_{x'}$, so that $A(x)^2=|x|^2\Id$ by \eqref{eq:cliffrel}. Because every block has one point in $X$, the cubic \eqref{eq:cubic} is $u(z)=\frac12\scal{A(x)y}{y}$, and by $\nabla u=\frac12\,z\circ z$ the product of $\alg^\delta(G)$ is
\begin{equation}\label{eq:clifford-1}
(x,y)\circ(x',y')=\bigl(\bigl(\scal{A_{x''}y}{y'}\bigr)_{x''\in X},\ A(x)y'+A(x')y\bigr).
\end{equation}
Put $q=(\scal{A_{x''}y}{y})_{x''}$, $A=A(x)$, so that
\begin{equation}\label{eq:clifford-2}
z^2=(q,2Ay),\qquad \scal{q}{x}=\scal{Ay}{y}=2u,\qquad \scal{z^2}{z}=6u.
\end{equation}
Then $z^2z=(2(\scal{A_{x''}Ay}{y})_{x''},\,A(q)y+2|x|^2y)$, and
\begin{equation}\label{eq:clifford-3}
\begin{aligned}
\scal{z^2}{z^2z}&=2\sum_{x''}q_{x''}\scal{A_{x''}Ay}{y}+2\scal{Ay}{A(q)y}+4|x|^2\scal{Ay}{y}\\
&=4\scal{A(q)Ay}{y}+8|x|^2u
=2\scal{(A(q)A+AA(q))y}{y}+8|x|^2u\\
&=4\scal{q}{x}|y|^2+8|x|^2u=8u\,(|x|^2+|y|^2)=\tfrac43\,|z|^2\scal{z^2}{z},
\end{aligned}
\end{equation}
where we used $A(q)A+AA(q)=2\scal{q}{x}\Id$, the polarization of $A(x)^2=|x|^2\Id$. This is \eqref{eq:Hsiang} with $\theta=\frac43$. The algebra is metrized and exact (Section~\ref{sec:prelim}), so it is an exact Hsiang algebra.
\end{proof}

Let $\mathbb K$ be one of the normed division algebras $\R,\mathbb C,\mathbb H,\mathbb O$, of dimension $2^m$, $m=0,1,2,3$, with its standard Cayley--Dickson basis $\{e_a:a\in\F_2^{\,m}\}$; then
\begin{equation}\label{eq:CDsigns}
e_ae_b=\sigma(a,b)\,e_{a+b},\qquad \sigma(a,b)\in\{\pm1\}.
\end{equation}

\begin{proposition}\label{prop:composition}
Let $m\in\{0,1,2,3\}$. The decoration $\sigma$ of the Latin system $T(\F_2^{\,m})$ \ref{E:latin} given by $\sigma(\{(a,1),(b,2),(a+b,3)\})=\sigma(a,b)$ is a Hsiang decoration; its cubic is
\begin{equation}\label{eq:composition-1}
u(y,z,x)=\scal{yz}{x},\qquad y,z,x\in\mathbb K .
\end{equation}
In particular $\Sigma_0,\Sigma_1,\Sigma_2$ are Hsiang PSTS, with $(n_{-1},d)=(1,0),(3,0),(7,0)$, for $\mathbb K=\mathbb C,\mathbb H,\mathbb O$.
\end{proposition}
\begin{proof}
The formula for $u$ is \eqref{eq:cubic} written out with \eqref{eq:CDsigns}. Take $X=\F_2^{\,m}\times\{3\}$: it meets every block once, and its points are pairwise non-collinear. For $x\in\mathbb K$ (identified with $\R^X$) the matrix $A(x)$ of Lemma~\ref{lem:clifford}, acting on $\mathbb K\oplus\mathbb K$, and the map $B(x)$ are given by
\begin{equation}\label{eq:composition-2}
A(x)=\begin{pmatrix}0&B(x)\\ B(x)^{\mathsf T}&0\end{pmatrix},\qquad \scal{y}{B(x)z}=\scal{yz}{x}=\scal{y}{x\bar z},
\end{equation}
so that $B(x)z=x\bar z$. Since $|x\bar z|=|x|\,|z|$, the map $B(x)$ is $|x|$ times an orthogonal map, and therefore
\begin{equation}\label{eq:composition-3}
A(x)^2=\operatorname{diag}\bigl(B(x)B(x)^{\mathsf T},\,B(x)^{\mathsf T}B(x)\bigr)=|x|^2\Id.
\end{equation}
Polarizing in $x$ yields \eqref{eq:cliffrel}, and Lemma~\ref{lem:clifford} applies. The Peirce numbers follow from Theorem~\ref{thm:B} and the type $(2^m-1,0,0)$ of $T(\F_2^m)$ (Example~\ref{ex:Sigma}, including the single-block case $m=0$).
\end{proof}

\begin{remark}\label{rem:composition}
(1) For $\mathbb K=\mathbb C,\mathbb H,\mathbb O$ the cubic $\scal{yz}{x}$ is, by the proof, of Clifford type with $p=q=2^m$ and has $n_{-1/2}=2$; these are the mutant Hsiang algebras of dimensions $6,12,24$ \cite{Nadirashvili-Tkachev-Vladuts}. The construction stops at $m=3$ because there is no further normed division algebra; consistently, $\Sigma_3$ is not a Hsiang PSTS (Example~\ref{ex:Sigma}).
(2) The induced subsystems $T^*(\F_2^{\,m})$ \ref{E:latin} correspond to restricting $u$ to the imaginary parts, $y,z,x\in\operatorname{Im}\mathbb K$. For $\mathbb K=\mathbb H$ this is the grid with the cubic $\scal{yz}{x}=\det(y,z,x)$, and for $\mathbb K=\mathbb O$ it is $H_{21}$, whose cubic is the octonionic cubic of the $21$-dimensional Hsiang algebra of \cite[Section~6.4]{Tkachev2010class}, see also \cite{Fox-Tkachev} (Example~\ref{ex:H21}).
\end{remark}

\begin{corollary}\label{cor:latin-sign}
Let $H$ be a finite elementary abelian $2$-group. For every decoration $\delta$ of $T(H)$, the decoration $\delta$ is Hsiang if and only if every Pasch configuration in $T(H)$ is negative for $\delta$. Such a decoration exists precisely when $|H|\in\{1,2,4,8\}$. Up to isomorphism these four systems are all the Hsiang PSTS satisfying $\mu\equiv0$.
\end{corollary}
\begin{proof}
Necessity of negativity follows from Theorem~\ref{thm:B}. For sufficiency, take $X=H\times\{3\}$ and the other two classes as $Y$. Each matching $A_i$ is a symmetric involution. For distinct $i,j\in X$, the union of their matchings consists of alternating four-cycles, since the underlying maps are translations indexed by $H$. Their four block signs multiply to the sign of a Pasch configuration. Negative signs on these configurations give $A_iA_j=-A_jA_i$, and Lemma~\ref{lem:clifford} applies.

In the decomposition of $Y$ into the first two parts of the Latin system, the matrix $A(x)$ has off-diagonal blocks $B(x),B(x)^{\mathsf T}$. The Clifford relations imply $A(x)^2=|x|^2\Id$, so the bilinear map $(x,y)\mapsto B(x)y$ on $\R^{|H|}$ is norm multiplicative. Such a bilinear multiplication is isotopic to a unital normed multiplication. For fixed unit vectors $a,b$, the maps $R_b(x)=B(x)b$ and $L_a(y)=B(a)y$ are orthogonal, and defining the product of $s,t$ as $B(R_b^{-1}s)L_a^{-1}t$ gives unit $B(a)b$. The classical Hurwitz theorem on real normed division algebras \cite{Shapiro} consequently gives $|H|\in\{1,2,4,8\}$. Conversely the real, complex, quaternionic, and octonionic normed multiplications possess bases indexed by $\F_2^m$, with products equal up to sign to the basis indexed by the sum. They give the four required decorations.

The collinearity graph of $T(H)$ is complete tripartite. Thus each external point sees exactly two points of each block. For a triangle with vertices $(a,1),(b,2),(c,3)$, the three outer labels in order of parts are $b+c,a+c,a+b$. They sum to zero, proving \textup{(T)}. Lemma~\ref{lem:local} now implies $\mu\equiv0$. Conversely, if $G$ is Hsiang with $\mu\equiv0$, Theorem~\ref{thm:B} yields $\psi\equiv0$ and Pasch-closedness, so Theorem~\ref{thm:latin} applies.
\end{proof}

By Theorem~\ref{thm:B}, $n_{-1/2}=2+\mu(b)$, so Corollary~\ref{cor:latin-sign} is also a classification of Hsiang PSTS with $n_{-1/2}=2$. It shows that these systems are automatically regular. In particular for regular systems the case $d=0$ is settled.

\begin{proof}[Proof of Theorem~\ref{thm:E}]
Part (a) is Corollary~\ref{cor:E}, the Hsiang decorations being those of Proposition~\ref{prop:jordanGQ}. For (b), Theorem~\ref{thm:B}\,(ii) gives $n_{-1/2}=2+\mu(b)$ for every block, so $\mu\equiv0$ if and only if $n_{-1/2}=2$. The remaining assertions are Corollary~\ref{cor:latin-sign} and Proposition~\ref{prop:composition}.
\end{proof}

\subsection{The local graph on blocks through a point}
The regular Hsiang PSTS have uniform type $(n_{-1},3d,0)$ (Theorem~\ref{thm:B}). When $n_{-1}=0$ they are of quadrangle type, when $d=0$ of Fischer type, and in general they mix both behaviours. The distinction is local, relative to a point, and not global: in $H_{21}$ every block lies in a Pasch configuration although $\mu\equiv3$. For a point $i$ of a Pasch-closed $G$ let $J_i$ be the graph on the $r(i)$ blocks through $i$, in which two blocks are adjacent if they lie in a common Pasch configuration.

\begin{lemma}\label{lem:Ji}
Let $G$ be Pasch-closed, $i$ a point and $b$ a block through $i$. The neighbours of $b$ in $J_i$ are in bijection with the Pasch configurations through $b$, and its non-neighbours are the $r(i)-1-\pi(b)$ residual blocks of $b$ through $i$. In particular $\deg_{J_i}(b)=\pi(b)$.
\end{lemma}
\begin{proof}
A block $b'\ne b$ through $i$ meets $b$ only in $i$. If it lies in a Pasch configuration $\Omega$ together with $b$, then $\Omega\in\Pst(b)$, and every $\Omega\in\Pst(b)$ contains exactly one block through $i$ other than $b$, different configurations giving different blocks (Proposition~\ref{prop:decomp}). Otherwise $b'$ is residual relative to $b$.
\end{proof}

In a regular Hsiang PSTS, $J_i$ is therefore $n_{-1}$-regular on $r=n_{-1}+d+1$ vertices, and its complement is $d$-regular. For the quadrangles $J_i$ has no edges, for the Latin systems $T(H)$ it is complete, for the ordinary doubles of the quadrangles it is a perfect matching (each block lies in exactly one Pasch configuration, the vertical one), and for $H_{21}$ it is the octahedron $K_{2,2,2}$, whose complement is a perfect matching.

\section{Sign equations and gauge classes}\label{sec:signs}

Throughout this section we write signs additively, $\delta(b)=(-1)^{\alpha(b)}$ with $\alpha(b)\in\F_2$.

\subsection{Gauge equivalence}
For a set $X$ of points let $D_X$ be the diagonal operator
\begin{equation}\label{eq:signs-1}
D_Xe_i=\begin{cases}-e_i, & i\in X,\\ \phantom{-}e_i, & i\notin X,\end{cases}
\end{equation}
and let $\delta^X$ be the decoration obtained from $\delta$ by changing the signs of all blocks meeting $X$ in an odd number of points. Decorations of the form $\delta$ and $\delta^X$ are called \emph{gauge equivalent}. By Theorem~\ref{thm:bridge}(c), the corresponding weighted local graphs are related by switching together with sign changes of the colour weights.

\begin{lemma}\label{lem:gauge}
$D_X$ is an isometric isomorphism $\alg^{\delta}(G)\to\alg^{\delta^X}(G)$, and gauge-equivalent decorations have the same Pasch signs. In particular, if every block meets $X$ in an even number of points, then $D_X$ is an automorphism of every $\alg^\delta(G)$.
\end{lemma}
\begin{proof}
Write $\varepsilon(i)=1$ for $i\in X$ and $\varepsilon(i)=0$ otherwise. For a block $b=\{i,j,k\}$,
\begin{equation}\label{eq:gauge-1}
D_X e_i\circ' D_X e_j=(-1)^{\varepsilon(i)+\varepsilon(j)}(-1)^{\alpha(b)+\varepsilon(i)+\varepsilon(j)+\varepsilon(k)}e_k=(-1)^{\alpha(b)}D_X e_k,
\end{equation}
where $\circ'$ is the product of $\alg^{\delta^X}$; products of non-collinear basis vectors vanish in both algebras, and $D_X$ is orthogonal. Every point of a Pasch configuration lies on exactly two of its blocks, so the sign changes cancel in each Pasch sign.
\end{proof}

The sets $X$ meeting every block evenly give $\Z_2$-gradings of $\alg^\delta(G)$; for $G_2(m)$ they are the canonical gradings $\theta_\tau$ of \cite{FoxTkachevG2m}. Gauge equivalence is an isometry induced by diagonal sign changes; general isometries need not preserve the distinguished coordinate basis.

\subsection{The parity obstruction}
Theorem~\ref{thm:B}\,(i) asks for a decoration all of whose Pasch configurations are negative, i.e.\ a solution $\alpha\in\F_2^{\B}$ of the linear system
\begin{equation}\label{eq:allneg}
\sum_{b\in\Omega}\alpha(b)=1\qquad\text{for every Pasch configuration }\Omega .
\end{equation}

\begin{lemma}\label{lem:syzygy}
The system \eqref{eq:allneg} is solvable if and only if every set $\mathcal S$ of Pasch configurations such that each block lies in an even number of members of $\mathcal S$ has an even number of members.
\end{lemma}
\begin{proof}
A linear system over a field is solvable if and only if no linear combination of its equations has zero left-hand side and nonzero right-hand side. Over $\F_2$, a linear combination of the equations \eqref{eq:allneg} is the sum over a set $\mathcal S$; its left-hand side vanishes iff every block lies in an even number of members of $\mathcal S$, and its right-hand side is $|\mathcal S|\bmod2$.
\end{proof}

\begin{corollary}\label{cor:coh}
If a PSTS carries a Hsiang decoration, then every set of Pasch configurations covering each block an even number of times has an even number of members.
\end{corollary}
\begin{proof}
Theorem~\ref{thm:B}\,(i) and Lemma~\ref{lem:syzygy}.
\end{proof}

The basic example is the \emph{Desargues configuration} $G_2(5)$ ($10$ points, $10$ blocks): its five Pasch configurations, one for each $4$-subset of $\{1,\dots,5\}$, cover each block (a $3$-subset) exactly twice.

\begin{corollary}\label{cor:desargues}
If a PSTS $G$ contains a Desargues configuration as a subsystem, then \eqref{eq:allneg} has no solution. In particular a Hsiang PSTS contains no Desargues configuration, and $G_2(m)$, $W(D_m)$ \textup{(}$m\ge5$\textup{)} and $Sp(2n,2)$ \textup{(}$n\ge2$\textup{)} admit no decoration with all Pasch configurations negative.
\end{corollary}
\begin{proof}
The five Pasch configurations of the subsystem are Pasch configurations of $G$, and every block of $G$ lies in zero or two of them; since five is odd, Lemma~\ref{lem:syzygy} applies, and the second assertion follows from Corollary~\ref{cor:coh}. As for the examples, Proposition~\ref{prop:tensor} and Example~\ref{ex:fischer} give
\begin{equation}\label{eq:desargues-1}
G_2(5)\subseteq G_2(m)\subseteq G_2(m)\otimes\F_2=W(D_m),\qquad G_2(5)\subseteq G_2(2n+2)\subseteq Sp(2n,2),
\end{equation}
for $m\ge5$ and $n\ge2$.
\end{proof}

\subsection{The space of Hsiang decorations}
Let $\mathcal G$ denote the collection of all grids of $G$. For the sign equations of Corollary~\ref{cor:linear}, let $M$ be the binary matrix with columns indexed by blocks and rows the indicator vectors of the members of $\Pst\cup\mathcal G$. Let $N$ be the binary block--point incidence matrix, with rows indexed by blocks and columns by points. If $\B\ne\varnothing$ and $G$ satisfies (T), (S), (G) and $\psi\equiv0$, its Hsiang decorations correspond to the solutions of
\begin{equation}\label{eq:desargues-2}
M\alpha=\mathbf 1,\qquad \alpha\in\F_2^{\B}.
\end{equation}
Each point belongs to either zero or two blocks of every Pasch configuration or grid, so $MN=0$. Gauge transformations are additions of $N\varepsilon$ for $\varepsilon\in\F_2^P$.

\begin{proposition}\label{prop:gauge-quotient}
If $G$ admits a Hsiang decoration, then, after choosing one such decoration, its gauge classes of Hsiang decorations are naturally parametrized by the vector space
\begin{equation}\label{eq:gauge-quotient-1}
\mathcal Q(G)=\ker M/\operatorname{im} N.
\end{equation}
In particular the number of classes is $2^{\dim \mathcal Q(G)}$, where
\begin{equation}\label{eq:gauge-rank}
\dim \mathcal Q(G)=|\B|-\operatorname{rank}_{\F_2} M-\operatorname{rank}_{\F_2} N.
\end{equation}
\end{proposition}
\begin{proof}
The differences between solutions of $Ma=\mathbf1$ lie in $\ker M$, and precisely the differences in $\operatorname{im}N$ give gauge-equivalent decorations by Lemma~\ref{lem:gauge}. Apply rank--nullity.
\end{proof}

The opening example now has a simple explanation. The determinant and permanent have identical block spectra because the grid contains no Pasch configuration. In the determinant the three odd permutations contribute three minus signs, giving a negative grid. The permanent gives a positive grid. Theorem~\ref{thm:characterization} therefore singles out the determinant.

\begin{theorem}[Distinct gauge classes]\label{thm:gauge}
There exists a nonregular PSTS $G$ with two Hsiang decorations that are not gauge equivalent.
\end{theorem}
\begin{proof}
Take two copies of $T(\F_2^2)$ with their four points in the third part identified, and their other points distinct. The common third part is $X$, and the remaining parts of the two copies are denoted $Y_1,Y_2$. Each copy has a Hsiang decoration from the quaternionic normed multiplication, represented by matchings $A_i$, $i\in X$, satisfying \eqref{eq:cliffrel}. On $\R^{Y_1\sqcup Y_2}$ consider the two systems
\begin{equation}\label{eq:gauge-cliff}
C_i=\operatorname{diag}(A_i,A_i),\qquad
C_i'=\operatorname{diag}(A_i,\epsilon_i A_i),\qquad i\in X,
\end{equation}
where exactly one $\epsilon_i=-1$ and the others equal $1$. Both systems satisfy \eqref{eq:cliffrel} and have the same matching supports. By Lemma~\ref{lem:clifford} they define Hsiang decorations of the same PSTS.

In either copy, the graph of matchings on its eight points in $Y_\nu$ contains a four-cycle using each of the four colours exactly once. Indeed, starting from a point in one part, successive applications of the four distinct matching permutations return to the original point, since their four labels sum to zero. No earlier return is possible, because the parts alternate, and the first two distinct labels have nonzero sum.

Take the eight blocks corresponding to one such cycle in each copy. Each point in the two cycles appears twice, and each point of $X$ appears once per copy. The product of the eight block signs is a gauge invariant. It changes sign between the two decorations of \eqref{eq:gauge-cliff} because only the block of the selected colour in the second cycle changes sign. Therefore the decorations are not gauge equivalent.
\end{proof}

Each point of $X$ belongs to four blocks in each copy, whereas each point of $Y_1\sqcup Y_2$ belongs to four blocks in just one copy. Both decorations satisfy \eqref{eq:linear} and \eqref{eq:linear-grid} in additive notation.

\subsection{Uniqueness up to gauge}\label{sec:unique}
The rank formula \eqref{eq:gauge-rank} is useful for counting. To prove uniqueness we work directly with the homogeneous sign equations. A block function $f\colon\B\to\F_2$ lies in $\ker M$ if its sum on each Pasch configuration and each grid vanishes. It is to be shown that $f$ is the sum of three point labels on every block.

\begin{proposition}[Latin systems]\label{prop:latin-gauge}
For every finite $\F_2$-vector space $H$, both $T(H)$ and $T^*(H)$ have $\mathcal Q=0$. On $T(H)$ the homogeneous Pasch equations alone suffice.
\end{proposition}
\begin{proof}
Write $f(a,b)$ for the value on the block with labels $(a,b,a+b)$ in the three respective classes.

\emph{The full system.} By adding point labels in the first two classes we may assume that $f(a,0)$ and $f(0,b)$ vanish for all $a,b$. The Pasch equations read
\begin{equation}\label{eq:latin-gauge-1}
f(a,b)+f(a+r,b)+f(a,b+r)+f(a+r,b+r)=0
 \qquad(r\ne0).
\end{equation}
Taking $r=a$ or $r=b$ gives
\begin{equation}\label{eq:latin-gauge-sym}
f(a,b)=f(a,a+b)=f(a+b,b).
\end{equation} These symmetries imply $f(a,b)=f(b,a)$ and $f(a,a)=0$. Taking $r=a+c$ and using the symmetries gives
\begin{equation}\label{eq:latin-gauge-2}
f(a,b)+f(a+b,c)=f(b,c)+f(a,b+c),
\end{equation}
also valid when $a=c$. Consequently
\begin{equation}\label{eq:latin-gauge-3}
(a,s)+(b,t)=(a+b,s+t+f(a,b))
\end{equation}
makes $H\times\F_2$ an elementary abelian group. The projection onto $H$ is linear for this vector space structure and has a linear section $a\mapsto(a,h(a))$. Thus $f(a,b)=h(a)+h(b)+h(a+b)$, as required.

\emph{Filling the deleted blocks.} Now let $f\in\ker M$ on $T^*(H)$. We extend it to a solution of all Pasch equations on $T(H)$. Suppose $H\ne0$. To define $u_b=f(0,b)$ for $b\ne0$ we need
\begin{equation}\label{eq:latin-gauge-4}
u_b+u_c=f(b+c,b)+f(b+c,c)\qquad(b,c\ne0,\ b\ne c).
\end{equation}
The right sides sum to zero around every triangle $b,c,d$ of the complete graph on $H\setminus\{0\}$. Indeed, the six blocks $(i+j,i,j)$ for ordered pairs of distinct elements of $\{b,c,d\}$ form a grid. The two cyclic orientations give its two partitions into disjoint triples of blocks. Each block meets all three blocks of the other partition, since two blocks share at most one point. Fixing one value of $u$ therefore determines all the others consistently. Permuting the classes gives the analogous choices $v_b=f(b,0)$ and $w_b=f(b,b)$.

It remains to set $f(0,0)=u_b+v_b+w_b$. This is independent of $b$, since the difference between the expressions for $b$ and $c$ is the sum on the grid of all six permutations of $(b,c,b+c)$. These are all the required equations. Indeed, in a Pasch configuration the two labels in each class differ by the same $r\ne0$. If zero occurs in two classes it occurs in all three, and the configuration contains $(0,0,0)$. The full-system argument now applies, and restricting its point labels proves the assertion.
\end{proof}

\begin{proposition}[Quadrangles]\label{prop:gq-gauge}
For the generalized quadrangles of orders $(2,1)$, $(2,2)$ and $(2,4)$ one has $\mathcal Q=0$.
\end{proposition}
\begin{proof}
The grid is $T^*(\F_2^2)$. For the other two systems use the models in \ref{E:GQ}.

\emph{The quadrangle $W(2)$.} We use an elementary observation about edge labels on a complete graph on at least four vertices. If their sum on each four-cycle is zero, they have the form $z_{ij}=s_i+s_j+c$. Indeed, the sums on triangles sharing an edge are equal and hence all triangle sums have a common value $c$. Fixing one vertex then gives the formula.

The points of $W(2)$ are the edges of $K_6$ and the blocks its perfect matchings. A point function $z\in\ker N$ has zero sum on each four-cycle, by comparing two matchings with a common edge. In the preceding formula the matching equations reduce to $c=\sum_i s_i$. The $s_i$ are determined up to a common summand, so $\dim\ker N=5$ and $\operatorname{rank}N=10$.

Each partition of the six vertices into two triples gives a grid consisting of the six matchings across the partition. Indeed the even and odd bijections give the two parallel classes. Index these ten grids by the pair $ij$ accompanying vertex $6$ in its triple. A dependence with coefficients $a_{ij}$ among their rows in $M$ gives, at the matching $\{6k,ij,lm\}$,
\begin{equation}\label{eq:gq-gauge-1}
a_{il}+a_{im}+a_{jl}+a_{jm}=0.
\end{equation}
These are precisely the four-cycle equations on $K_5$. By the observation above their solution space has dimension five (five vertex labels modulo constants and one free constant). Hence the ten rows have rank five. Since $MN=0$ and there are fifteen blocks, $\ker M=\operatorname{im}N$.

\emph{The quadrangle $Q^-(5,2)$.} Its synthemes on the points $z_{ij}$ form a copy of $W(2)$. Given $f\in\ker M$, subtract point labels so that $f$ vanishes on these blocks. The remaining values $f_{ij}$ on $\{x_i,y_j,z_{ij}\}$ label the edges of $K_{6,6}$ with the diagonal matching removed.

Every four-cycle uses four distinct indices $i,k,j,l$. Its four blocks together with the synthemes $\{z_{ij},z_{kl},z_{mn}\}$ and $\{z_{il},z_{kj},z_{mn}\}$ form a grid, where $m,n$ are the unused indices. Thus the four edge labels sum to zero. A chordless six-cycle uses the same three indices on both sides, since the only missing edges are diagonal. Its six blocks again form a grid, the two cyclic orientations giving the parallel classes. Every longer cycle has a chord. Splitting along chords shows that every cycle sum is zero. Taking path sums from a fixed vertex gives $f_{ij}=u_i+v_j$, so labels on $x_i,y_j$ finish the proof.
\end{proof}

\begin{corollary}[Gauge uniqueness]\label{cor:unique}
Each system in Table~\ref{tab:ranks} admits exactly one gauge class of Hsiang decorations.
\end{corollary}
\begin{proof}
Existence follows from Corollaries~\ref{cor:E} and~\ref{cor:latin-sign} and Example~\ref{ex:H21}. Apply Propositions~\ref{prop:gauge-quotient}, \ref{prop:latin-gauge} and~\ref{prop:gq-gauge}.
\end{proof}

\begin{table}[htbp]
\centering\small
\begin{tabular}{@{}lrrrrrr@{}}
\toprule
System & $n$ & $|\B|$ & $|\Pst|$ & $|\mathcal G|$ & $\operatorname{rank} M$ & $\operatorname{rank} N$\\
\midrule
$\Sigma_0$ & 6 & 4 & 1 & 0 & 1 & 3\\
Grid & 9 & 6 & 0 & 1 & 1 & 5\\
$\Sigma_1$ & 12 & 16 & 12 & 16 & 8 & 8\\
$W(2)$ & 15 & 15 & 0 & 10 & 5 & 10\\
$H_{21}$ & 21 & 42 & 42 & 91 & 26 & 16\\
$\Sigma_2$ & 24 & 64 & 112 & 448 & 45 & 19\\
$Q^-(5,2)$ & 27 & 45 & 0 & 120 & 24 & 21\\
\bottomrule
\end{tabular}
\caption{Pasch configurations, grids and binary ranks for seven Hsiang systems. Equation~\eqref{eq:gauge-rank} gives $\mathcal Q(G)=0$ in each case.}\label{tab:ranks}
\end{table}

\begin{lemma}[Unique completion]\label{lem:uniquegrid}
In a triangle-free Hsiang PSTS every chain lies in exactly one grid.
\end{lemma}
\begin{proof}
Let $G$ be such a system with Hsiang decoration $\delta$. Every chain $C$ in $G$ is residual, so it lies in a grid by Theorem~\ref{thm:characterization}. Two different grids containing $C$ would give two distinct complementary chains over the same exterior set, with the same distinguished point as $C$. Both would have weight $-w_\delta(C)$ by Corollary~\ref{cor:gridnegative}. Since $G$ is triangle-free, Lemma~\ref{lem:move} gives no edges in the chain graph. By Lemma~\ref{lem:pair} the two complementary chains would themselves form a grid, now of positive sign. This contradiction proves uniqueness.
\end{proof}

\noindent\textit{Derivation of Table~\ref{tab:ranks}.}
The point and block counts follow from \ref{E:latin} and \ref{E:GQ}, and $4|\Pst|=\sum_b\pi(b)$. By the two propositions above, $\operatorname{rank}M=|\B|-\operatorname{rank}N$.

\emph{Point labels.} For $T(H)$ and $T^*(H)$, a vector of $\ker N$ consists of functions $u,v,w$ with $u(a)+v(b)+w(a+b)=0$ on every block. Permuting the labels shows that any two functions differ by a constant. Thus, for some linear form $h$ on $H$ and constants $s,t$, the three functions are
\begin{equation}\label{eq:uniquegrid-1}
h+s,\qquad h+t,\qquad h+s+t.
\end{equation}
Indeed, put $s=v+w$, $t=u+w$ and $h=u+s$. The block equations give additivity of $h$, extending it by $h(0)=0$ in the deleted system. Hence $\dim\ker N=\dim H+2$ in the cases tabulated. For $W(2)$ we already obtained $\dim\ker N=5$. In $Q^-(5,2)$ the mixed blocks require $z_{ij}=x_i+y_j=x_j+y_i$ for the point labels. Thus $y_i=x_i+c$ with $c$ constant, and the synthemes give $c=\sum_i x_i$. The six $x_i$ are free, so $\dim\ker N=6$.

\emph{Grids in the Latin systems.} In $T(H)$ every grid is specified uniquely by a two-dimensional subspace $U\le H$ and two labels $u,v\in H$. Its point classes are
\begin{equation}\label{eq:uniquegrid-2}
(u+U)\setminus\{u\},\qquad (v+U)\setminus\{v\},\qquad
 (u+v+U)\setminus\{u+v\}.
\end{equation}
These classes support a translated copy of $T^*(U)$. Conversely, the rows and columns of a grid project to two disjoint perfect matchings between its first two classes. Index the labels $a_i,b_i$ ($1\le i\le3$) so the three unused pairs are $(a_i,b_i)$. A row $(a_i,b_j)$ has just one column disjoint from it in the first two classes, namely $(a_j,b_i)$. They meet in the third class, so $a_i+b_j=a_j+b_i$. Thus $a_i+b_i$ is constant. The three $a_i$ span an affine plane with a unique missing point $u$. Its translate by that constant has missing point $v$, and the third labels are precisely $u+v+(U\setminus\{0\})$.

For $\dim H=1,2,3$ there are respectively $0,1,7$ choices of $U$, each giving $|H|^2$ grids. For $H_{21}$ we must avoid zero in all three classes. For each of the seven planes $U$ this means that $u,v,u+v$ each belong to $\{0\}\cup(H\setminus U)$. Apart from $(0,0)$ the possibilities are $(a,0),(0,a),(a,a)$ with $a\notin U$, since $U$ has index two. This gives $7(1+3\cdot4)=91$ grids.

\emph{Grids in the quadrangles.} Each chain lies in a unique grid, by Lemma~\ref{lem:uniquegrid}. A central block gives $3t^2$ chains in a quadrangle of order $(2,t)$, by choosing two attachment points and one further line at each. A grid contains $6\cdot3$ such chains, so $|\mathcal G|=|\B|t^2/6$.

\subsection{Twisted doubles of triangle-free Hsiang systems}\label{sec:twists-Q}
The space $\mathcal Q(G)$ also controls the twisted doubles of Section~\ref{sec:twist}. For a triangle-free $G$ there are no Pasch configurations, so $M$ consists of the grid rows only.

\begin{theorem}[Grid parity]\label{thm:twists}
Let $G$ be a triangle-free Hsiang PSTS and $\tau\in\F_2^{\B}$. Then $G_\tau$ is Pasch-closed with $\psi\equiv0$, and it satisfies \textup{(G)} if and only if $M\tau=0$, that is, $\sum_{b\in D}\tau(b)=0$ for every grid $D$ of $G$. Up to relabelling of the fibres, the twists satisfying \textup{(G)} are parametrized by $\mathcal Q(G)=\ker M/\operatorname{im}N$. In particular, if $\mathcal Q(G)=0$, as is the case for the three quadrangles (Proposition~\ref{prop:gq-gauge}), then a twisted double of $G$ is a Hsiang PSTS if and only if it is isomorphic, by a fibre relabelling, to the ordinary double.
\end{theorem}
\begin{proof}
$G_\tau$ is Pasch-closed by Lemma~\ref{lem:twist}, and $\psi\equiv0$ by \eqref{eq:twist-count} and Theorem~\ref{thm:B}.

As in the projection argument of Proposition~\ref{prop:tensor}(d), a residual chain of $G_\tau$ projects to a chain $C$ of $G$: two intersecting lifts of one block lie in a vertical Pasch configuration, and the projected ends are disjoint since $G$ is triangle-free. Let $D$ be the unique grid of $G$ containing $C$ (Lemma~\ref{lem:uniquegrid}). By Lemma~\ref{lem:gridprojection}, every grid of $G_\tau$ containing the given chain projects onto $D$. As in the proof of Proposition~\ref{prop:tensor}(d), the labels of the two points of $D$ outside $C$ are determined by two of the remaining block equations, now with right-hand sides $\tau(b)$, and the last equation holds if and only if $\sum_{b\in D}\tau(b)=0$. Hence the given chain lies in a grid of $G_\tau$ if and only if $D$ has even total twist. If $M\tau=0$ this proves (G). If $\sum_{b\in D}\tau(b)=1$ for some grid $D$, choose a chain $C$ in $D$ and any lift of $C$ to $G_\tau$ (a chain has no cycles, so labels satisfying its three block equations exist); this residual chain lies in no grid, and (G) fails.

Relabelling the fibres replaces $\tau$ by $\tau+N\varepsilon$, $\varepsilon\in\F_2^{P}$, and $MN=0$; this gives the parametrization by $\mathcal Q(G)$, see \eqref{eq:twist-quotient}. If $\mathcal Q(G)=0$, then $G_\tau$ satisfies (G) if and only if $\tau\in\operatorname{im}N$, i.e.\ $G_\tau$ is a relabelled ordinary double. The ordinary double is Hsiang by Proposition~\ref{prop:double-Hsiang}, and a Hsiang PSTS satisfies (G) by Theorem~\ref{thm:characterization}.
\end{proof}

For the grid this recovers Remark~\ref{rem:even} and Theorem~\ref{thm:counterexample}. The six twists must have even sum. For $W(2)$ and $Q^-(5,2)$ the parity condition must hold on each of the $10$ and $120$ grids, respectively. By Proposition~\ref{prop:gq-gauge}, these conditions force a relabelling of the ordinary double. For a fixed quadrangle of order $(2,t)$ all twists have type $(1,6t,0)$ by \eqref{eq:twist-count}. All yield the same block spectra whenever the vertical Pasch configurations are negative.

\section{Examples and concluding remarks}\label{sec:examples}
Table~\ref{tab:signs} collects some representative examples, which illustrate the interplay between block spectra and the existence of Hsiang decorations.

\begin{table}[htbp]
\centering\small
\renewcommand{\arraystretch}{1.12}
\begin{tabular}{lrrcl}
\toprule
System & $n$ & $|\B|$ & $(\pi,\mu,\psi)$ & Hsiang\\
\midrule
$T(0)$ & 3 & 1 & $(0,0,0)$ & yes\\
$\Sigma_0$ & 6 & 4 & $(1,0,0)$ & yes\\
$\Sigma_1$ & 12 & 16 & $(3,0,0)$ & yes\\
$\Sigma_2$ & 24 & 64 & $(7,0,0)$ & yes\\
$\Sigma_3$ & 48 & 256 & $(15,0,0)$ & no\\
Grid & 9 & 6 & $(0,3,0)$ & yes\\
$W(2)$ & 15 & 15 & $(0,6,0)$ & yes\\
$Q^-(5,2)$ & 27 & 45 & $(0,12,0)$ & yes\\
$H_{21}$ & 21 & 42 & $(4,3,0)$ & yes\\
Ordinary double of grid & 18 & 24 & $(1,6,0)$ & yes\\
Odd double of grid & 18 & 24 & $(1,6,0)$ & no\\
Ordinary double of $W(2)$ & 30 & 60 & $(1,12,0)$ & yes\\
Ordinary double of $Q^-(5,2)$ & 54 & 180 & $(1,24,0)$ & yes\\
$G_2(5)$ (Desargues) & 10 & 10 & $(2,0,1)$ & no\\
$G_2(6)$ & 15 & 20 & $(3,0,3)$ & no\\
\bottomrule
\end{tabular}
\caption{Selected Pasch-closed systems. The types follow from the constructions in Sections~\ref{sec:thmA}, \ref{sec:tensor} and~\ref{sec:regimes}, and from the examples below. The Hsiang column follows from the characterization, the Latin classification, the double construction and the explicit realizations in this article.}\label{tab:signs}
\end{table}

\begin{example}[The quadrangles $W(2)$ and $Q^-(5,2)$]\label{ex:GQ}
By Proposition~\ref{prop:jordanGQ}, $W(2)$ and $Q^-(5,2)$ carry Hsiang decorations, coming from the deunitalizations of $\mathrm{Herm}_4(\mathbb C)$ and $\mathrm{Herm}_4(\mathbb H)$, with $d=2$ and $d=4$. For $W(2)$ in Sylvester's model \ref{E:GQ}, a Hsiang decoration is given by the signs of the Pfaffian of a skew-symmetric $6\times6$ matrix $Z=(z_{ab})$, namely
\begin{equation}\label{eq:GQ-1}
\delta(\{ab,cd,ef\})=\operatorname{sgn}\begin{pmatrix}1&2&3&4&5&6\\ a&b&c&d&e&f\end{pmatrix},\qquad a<b,\ c<d,\ e<f.
\end{equation}
The cubic $\operatorname{Pf}(Z)$ on $\mathfrak{so}(6)\cong\R^{15}$ is Hsiang's $15$-dimensional eigencubic \cite[Example~2]{Hsiang}, the case $d=2$ of Figure~\ref{fig:jordan} \cite[p.~1562]{Hoppe-Tkachev}. For $Q^-(5,2)$ in the model \ref{E:GQ}, the lines are the monomials of
\begin{equation}\label{eq:GQ-2}
\operatorname{Pf}(Z)+\sum_{i<j}z_{ij}(x_iy_j-x_jy_i),\qquad x,y\in\R^6,\ Z\in\mathfrak{so}(6):
\end{equation}
the $15$ Pfaffian terms $z_{ab}z_{cd}z_{ef}$ are the synthemes, and the $30$ terms $x_iz_{ij}y_j$ are the lines $\{x_i,y_j,z_{ij}\}$.
\end{example}

\begin{example}[A $21$-point system]\label{ex:H21}
We give an explicit decoration of $H_{21}=T^*(\F_2^3)$ from \ref{E:latin}. Let $a\wedge a'$ be the third point on the line through $a,a'$ in the Fano plane on $\{0,\dots,6\}$ with lines
\begin{equation}\label{eq:H21-1}
\{0,1,2\},\ \{0,3,4\},\ \{0,5,6\},\ \{1,3,5\},\ \{1,4,6\},\ \{2,3,6\},\ \{2,4,5\}.
\end{equation}
On three copies $A_a=a+1$, $B_a=a+8$, $C_a=a+15$ of the point set, the blocks are $\{A_a,B_{a'},C_{a\wedge a'}\}$, $a\neq a'$. This is a Hsiang PSTS with $n_{-1}=4$, $d=1$; a Hsiang decoration is given by declaring negative the blocks
\begin{equation}\label{eq:H21-2}
\begin{gathered}
\{1,12,18\},\ \{1,14,20\},\ \{2,10,15\},\ \{2,11,20\},\ \{2,14,19\},\\
\{3,13,19\},\ \{3,14,18\},\ \{4,10,21\},\ \{4,12,15\},\ \{5,11,15\},\\
\{5,13,17\},\ \{6,8,21\},\ \{6,10,19\},\ \{7,8,20\},\ \{7,11,17\}.
\end{gathered}
\end{equation}
For $b=\{1,9,17\}$ the auxiliary triples are $\{6,12,18\}$, $\{7,11,19\}$, $\{4,14,20\}$, $\{5,13,21\}$, and the residual blocks are $\{1,10,16\}$, $\{9,3,15\}$, $\{17,2,8\}$.

That $H_{21}$ is a Hsiang PSTS follows from the results above, without using the explicit list. Let $\sigma$ be the octonionic Hsiang decoration of $T(\F_2^3)$ (Proposition~\ref{prop:composition}). The system $H_{21}$ is obtained by deleting the three points with label $0$, so it is Pasch-closed by Proposition~\ref{prop:constructions}(b), and it inherits the binary embedding of $T(\F_2^3)$ (see the remark after Corollary~\ref{cor:binary-sufficient}). It also satisfies $\psi\equiv0$. Indeed, if $(a,1)$ sees neither $(y,2)$ nor $(x+y,3)$ of the block $\{(x,1),(y,2),(x+y,3)\}$, then $a=y=x+y$, whence $x=0$; the other two classes are treated in the same way. By Theorem~\ref{thm:embedding}, $H_{21}$ satisfies \textup{(G)}. Every Pasch configuration and every grid of $H_{21}$ is one of $T(\F_2^3)$, hence negative for $\sigma$ by Theorem~\ref{thm:B}\,(i) and Corollary~\ref{cor:gridnegative}. Theorem~\ref{thm:characterization} now shows that the restriction of $\sigma$ is a Hsiang decoration of $H_{21}$. The same argument applies to the grid $T^*(\F_2^2)$ with the quaternionic signs.

To identify the signs with the octonionic model, number the imaginary units from $1$ to $7$ and orient their multiplication by the cycles
\begin{equation}\label{eq:H21-3}
123,\quad145,\quad176,\quad246,\quad257,\quad347,\quad365,
\end{equation}
where $ijk$ means $e_i e_j=e_k$ and its cyclic permutations. In each of the three copies, use unit $e_{a+1}$ at index $a$. Reversing the coordinate signs at points $5,8,13,15,16,20$ changes the displayed decoration into the coefficients of $\scal{yz}{x}$ on $(\operatorname{Im}\mathbb O)^3$. Indeed, after these changes the positive blocks are precisely the cyclically oriented triples. This is the $21$-dimensional example of \cite[Proposition~6.3]{Tkachev2010class} (see also Remark~\ref{rem:composition}).
\end{example}

\begin{example}[Grassmannian systems]\label{ex:G2m}
Let $G=G_2(m)$ \ref{E:G2}; it is one of the classes of examples in \cite[p.~568]{Neumaier}, after Shult's cotriangular graphs. Two blocks meet if and only if their index triples share two indices, so a triangle consists of three triples inside a $4$-set $\{i,j,k,s\}$, and its outer points $jk,js,ks$ (for the vertices $ij,ik,is$) form the block of the fourth triple; this is (T). A point $rs$ with $r,s\notin\{i,j,k\}$ sees no point of the block $\{ij,ik,jk\}$, and a point $is$ sees only $ij$ and $ik$; this is (S). So $G_2(m)$ is Pasch-closed. For the block with indices $i,j,k$ there are $\pi=m-3$ Pasch configurations (one for each further index $s$, with auxiliary triple $\{is,js,ks\}$), $\mu=0$ residual blocks, and $\psi=\binom{m-3}{2}$ isolated points. So Theorem~\ref{thm:A} yields the spectral formula of \cite{FoxTkachevG2m}, where it is proved by direct computation and complemented by matrix models, axial structures and the global distribution of spectral types. Since $\psi>0$ for $m\ge5$, Theorem~\ref{thm:B} shows that $G_2(m)$ is not a Hsiang PSTS for $m\ge5$, in accordance with \cite{FoxTkachevG2m}.
\end{example}

\begin{example}[Systems that are not Pasch-closed]\label{ex:AG}
Label the points of $AG(2,3)$ in \ref{E:AG} row by row from $1$ to $9$. The lines are the rows, columns and two families of cyclic diagonals. For every block $b$, the two lines parallel to $b$ other than $b$ itself are the parts of $\Gamma_b^\circ\cong K_{3,3}$. Thus the all-positive block spectrum is
\begin{equation}\label{eq:AG-1}
\{1,\tfrac32,-\tfrac32,-\tfrac12,-\tfrac12,0,0,0,0\}.
\end{equation}
Making the blocks $\{1,2,3\}$, $\{1,6,8\}$, $\{2,4,9\}$ negative produces the eigenvalues $\frac14(\pm1\pm\sqrt{17})$ for the block $\{3,5,7\}$. Only the first of the three changed blocks meets this block, so exactly one edge of $K_{3,3}$ changes sign.

In $PG(3,2)$ every block lies in $12$ Pasch configurations, each extending to a Fano plane, and every point outside a block $b$ sees all three points of $b$, so that $\Gamma_b^\circ$ consists of three copies of $K_4$. For the incidence decoration the restriction of $L(c_b)$ to each such component has eigenvalues $\frac32$ and $-\frac12$, and reversing the sign on one edge in a copy of $K_4$ yields $\pm\frac{\sqrt5}2$ and $\pm\frac12$ there. The two examples illustrate why the number of Pasch configurations alone cannot characterize spectral rigidity.
\end{example}

\begin{example}[Nonregular Hsiang PSTS from Clifford systems]\label{ex:polar}
Let $C(A_1,\dots,A_p)$ be the decorated system of \ref{E:cliff}, and assume moreover $A_iA_j+A_jA_i=2\delta_{ij}\Id$. Then $X=\{x_1,\dots,x_p\}$ satisfies the hypotheses of Lemma~\ref{lem:clifford}, so the decoration is Hsiang, with cubic
\begin{equation}\label{eq:polar-1}
u(x,y)=\tfrac12\sum_ix_i\scal{A_iy}{y}.
\end{equation}
Each $x_i$ lies on $q$ blocks and each $y_a$ on $p$ blocks, so the system is regular if and only if $p=q$. For $2q=8$ take
\begin{equation}\label{eq:polar-2}
A_1\colon (12)(34)(56)(78),\quad A_2\colon (13)(\overline{24})(57)(\overline{68}),\quad A_3\colon (15)(\overline{26})(\overline{37})(48),
\end{equation}
where $(ac)$ means that the entries $(A_i)_{ac}$ and $(A_i)_{ca}$ are $1$, and $(\overline{ac})$ means $-1$; the relations $A_iA_j+A_jA_i=2\delta_{ij}\Id$ are checked directly on the basis vectors. With $p=2$ one obtains a $10$-point system, consisting of two Pasch configurations on $\{x_1,x_2,y_1,\dots,y_4\}$ and $\{x_1,x_2,y_5,\dots,y_8\}$, glued along the non-collinear pair $x_1,x_2$; it has $(n_{-1},n_{-1/2})=(1,4)$ and type $(1,2,0)$. With $p=3$ one obtains an $11$-point system with $(n_{-1},n_{-1/2})=(2,3)$ and type $(2,1,0)$. By Lemma~\ref{lem:clifford} both are Hsiang PSTS, and they are not regular, since points lie on $2$ or $4$ (resp.\ $3$ or $4$) blocks, and $n_{-1/2}=4$, resp.\ $3$, is not of the form $3d+2$. In accordance with Theorem~\ref{thm:B}\,(i)--(ii) both are Pasch-closed, with all Pasch configurations negative and $\psi=0$. In the $11$-point system $\mu(b)=1$, so the residual blocks cannot be distributed equally among the points of $b$, and (iii)--(iv) of Theorem~\ref{thm:B} have no analogue. The regular case $p=q=4$ is realized by $\Sigma_1$ (Proposition~\ref{prop:composition}).
\end{example}

\begin{corollary}[Exceptional cubics with $n_{-1}=1$]\label{cor:four}
Of the four exceptional eigencubics with $n_{-1}=1$, precisely those in dimensions $18,30,54$ admit a decorated PSTS presentation, up to scale and orthogonal equivalence. The $12$-dimensional cubic
\begin{equation}\label{eq:four-1}
Z\longmapsto\operatorname{Re}\det Z,\qquad Z\in\operatorname{Sym}_3(\mathbb C),
\end{equation}
admits no such presentation.
\end{corollary}
\begin{proof}
Tkachev \cite[Section~6.3, Proposition~6.2]{Tkachev2010class} classified these four cubics as complex doublings, one of each type $\mathcal E(1,3d+2)$ for $d=1,2,4,8$. The parameters $(n_1,n_2)$ there are $(n_{-1},n_{-1/2})$ here, as one sees by comparing the quadratic terms at the distinguished unit vector in the normal form \cite[(1.13)]{Tkachev2010class} with the eigenvalues at the corresponding idempotent. For $d=1$ the real cubic being doubled is the determinant on real symmetric $3\times3$ matrices, up to normalization. In orthogonal coordinates for the Frobenius metric one has
\begin{equation}\label{eq:four-2}
3\sqrt3\det\bigl(tI/\sqrt3+X\bigr)=t^3-\tfrac32 t\tr(X^2)+3\sqrt3\det X,\qquad \tr X=0,
\end{equation}
where $3\sqrt3\det X=\theta_1(X)/\sqrt2$ in suitable coordinates \cite[Section~6.1]{Tkachev2010class}. Indeed, the extreme eigenvalue triples for the determinant at $\tr X^2=1$ are permutations of $\pm(2,-1,-1)/\sqrt6$ by Lagrange multipliers, giving the stated normalization. Complex doubling takes the real part of the complexified cubic.

Suppose the $12$-dimensional cubic had a PSTS presentation. By Theorem~\ref{thm:B}, every block would lie in exactly one Pasch configuration and have three residual blocks. At a point $i$ the unique Pasch configuration of each incident block pairs it with a second block through $i$. Thus every $r(i)$ is even. But for any block $b$, Proposition~\ref{prop:decomp} gives
\begin{equation}\label{eq:four-3}
\sum_{i\in b}r(i)=3+3\pi(b)+\mu(b)=9,
\end{equation}
a contradiction. This argument requires no regularity assumption.

For $d=2,4,8$, the ordinary doubles of the quadrangles of orders $(2,d/2)$ have these parameters by Corollary~\ref{cor:double-quadrangles}. Their algebras are Killing metrized by regularity and have $n_{-1/2}>2$. Hence they are exceptional by Remark~\ref{rem:killing}. Uniqueness in each type now gives the assertion.
\end{proof}

\begin{remark}[Peirce parameters and incidence obstructions]
The restrictions on $n_{-1}$ are of two different kinds, namely whether a Killing metrized exact Hsiang algebra with the given multiplicities exists, and whether such an algebra can be presented by a decorated PSTS. For $d>0$, Table~\ref{tab:adm} uses the preliminary list in \cite[Table~1 and Remark~2.10 of the arXiv version]{Fox-Tkachev}, with $n_1=n_{-1}$ and $n_2=n_{-1/2}$ in the notation of that paper (so that $n_2=3d+2$). These candidates arise from restrictions including the Hurwitz--Radon bound \cite[Chapter~6]{Nadirashvili-Tkachev-Vladuts}, \cite{Shapiro}. For $d=0$ the four mutant algebras give $n_{-1}=0,1,3,7$ \cite[Sections~4.4--4.5 of the arXiv version]{Fox-Tkachev}.

The incidence obstructions in Corollaries~\ref{cor:D} and~\ref{cor:E} apply independently of the algebraic restrictions. Corollary~\ref{cor:four} separates algebraic existence from PSTS realizability even within a single family.

\begin{table}[ht]
\centering\small
\renewcommand{\arraystretch}{1.2}
\begin{tabular}{@{}ccccc@{}}\toprule
$d=0$ & $d=1$ & $d=2$ & $d=4$ & $d=8$\\ \midrule
$\mathbf 0,\mathbf 1,\mathbf 3,\mathbf 7$ & $\mathbf 0,1^{\dagger},2,\mathbf 4$ & $\mathbf 0,\mathbf 1,2^{\dagger},3,5,9$ & $\mathbf 0,\mathbf 1,2^{\dagger},3$ & $0^{\ddagger},\mathbf 1,2^{\dagger},3,7$\\\bottomrule
\end{tabular}
\caption{Candidate values of $n_{-1}$ for $n=3(n_{-1}+2d+1)$. Bold entries have PSTS realizations. A dagger marks the counting obstruction of Corollary~\ref{cor:D} and a double dagger the quadrangle obstruction of Corollary~\ref{cor:E}. Unmarked entries carry no assertion of existence.}\label{tab:adm}
\end{table}

\end{remark}

\subsection*{Concluding remarks}
Theorem~\ref{thm:E} settles the two extremal cases for regular Hsiang systems. In the mixed case the graphs $J_i$ distinguish two constructions. In the ordinary doubles of quadrangles the graphs are perfect matchings, whereas in $H_{21}$ their complements are perfect matchings. It would be interesting to know which regular graphs occur as $J_i$, and whether the restriction $d\in\{0,1,2,4,8\}$ on their complementary degrees can be recovered directly from the incidence and sign conditions.

Corollary~\ref{cor:unique} raises a second question, whether every regular Hsiang PSTS has a unique gauge class of Hsiang decorations; Theorem~\ref{thm:gauge} shows why regularity matters here. A similar question concerns the existence of injective binary embeddings for regular Hsiang PSTS.

Finally, Theorem~\ref{thm:A} recovers the counts $\nu_\delta(b)$ from the block spectra of a fixed Pasch-closed system, and it remains to be clarified in which cases these counts determine the signs of the individual Pasch configurations. In view of the comparison with axial algebras \cite{HallRehrenShpectorov2015,Cuypers2026}, one would also like to know which incidence conditions constrain the products of the Peirce eigenspaces.

\appendix
\section{Jordan algebras and generalized quadrangles of order \texorpdfstring{$(2,d)$}{(2,d)}}\label{app:jordan}
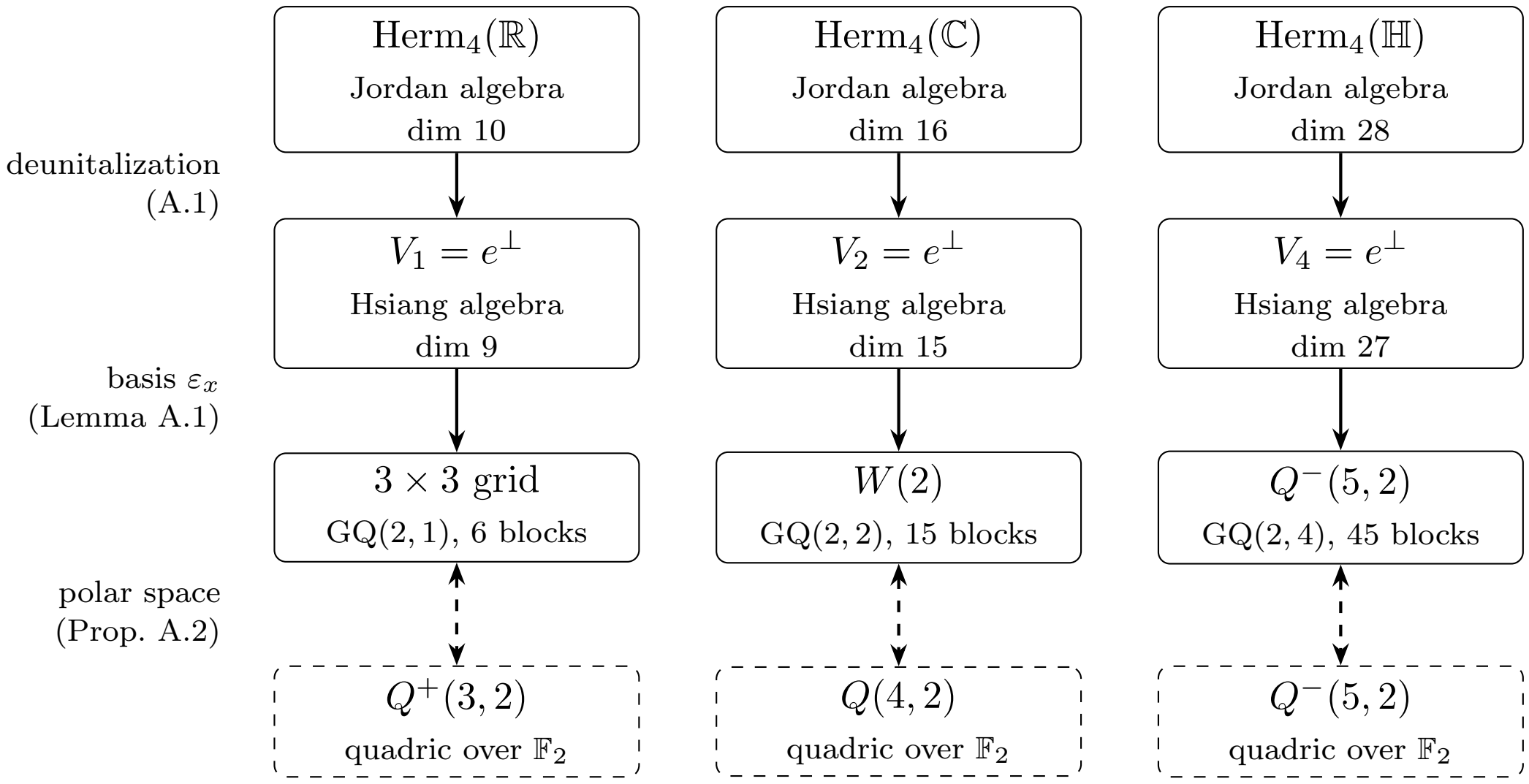
\begin{figure}[ht]
\centering
\begin{tikzpicture}[x=4.0cm,y=1.55cm,
  box/.style={draw,rounded corners=3pt,align=center,inner sep=3pt,font=\small,minimum width=3.3cm},
  lab/.style={font=\scriptsize,align=right,anchor=east},
  ar/.style={-{Stealth[length=2mm]},thick}]
\foreach \d/\A/\n/\G/\Q/\c in {1/\R/9/{$3\times3$ grid}/{$Q^+(3,2)$}/0, 2/{\mathbb C}/15/{$W(2)$}/{$Q(4,2)$}/1, 4/{\mathbb H}/27/{$Q^-(5,2)$}/{$Q^-(5,2)$}/2}{
  \node[box] (J\d) at (\c,3) {$\mathrm{Herm}_4(\A)$\\[1pt] {\scriptsize Jordan algebra}\\[-1pt] {\scriptsize dim $\the\numexpr\n+1\relax$}};
  \node[box] (V\d) at (\c,1.75) {$V_{\d}=e^\perp$\\[1pt] {\scriptsize Hsiang algebra}\\[-1pt] {\scriptsize dim $\n$}};
  \node[box] (G\d) at (\c,0.5) {\G\\[1pt] {\scriptsize GQ$(2,\d)$, $\the\numexpr\n*(\d+1)/3\relax$ blocks}};
  \node[box,dashed] (Q\d) at (\c,-0.75) {\Q\\[1pt] {\scriptsize quadric over $\F_2$}};
  \draw[ar] (J\d)--(V\d); \draw[ar] (V\d)--(G\d); \draw[ar,dashed,{Stealth[length=2mm]}-{Stealth[length=2mm]}] (G\d)--(Q\d);
}
\node[lab] at (-0.5,2.375) {deunitalization\\ \eqref{eq:deunit}};
\node[lab] at (-0.5,1.125) {basis $\varepsilon_x$\\ (Lemma~\ref{lem:paulibasis})};
\node[lab] at (-0.5,-0.125) {polar space\\ (Prop.~\ref{prop:jordanGQ})};
\end{tikzpicture}
\caption{Hermitian $4\times4$ matrices over $\R,\mathbb C,\mathbb H$ (top), their deunitalizations, which are Hsiang algebras with $(n_{-1},d)=(0,d)$ (middle), and the flat PSTS cubics $f_d=\frac12u_{G_d,\delta_d}$ (bottom), whose triple systems are the polar spaces of quadrics over $\F_2$.}\label{fig:jordan}
\end{figure}

This appendix shows that the three classical Hsiang cubics of dimensions $9$, $15$, $27$, obtained from Jordan algebras of Hermitian $4\times4$ matrices, are PSTS cubics, and that the underlying triple systems are the three generalized quadrangles of Corollary~\ref{cor:E}, each realized as the polar space of a quadric over $\F_2$. The situation is summarized in Figure~\ref{fig:jordan}.

\subsection{The trace-free Jordan model}
Let $\mathbb A_d$ be the real associative division algebra of dimension $d\in\{1,2,4\}$, i.e.\ $\R$, $\mathbb C$ or $\mathbb H$, let $W_d=\mathrm{Herm}_4(\mathbb A_d)$ be the Hermitian $4\times4$ matrices over $\mathbb A_d$ with the Jordan product $x\bullet y=\frac12(xy+yx)$ and unit $e$, and let $b(x,y)=\operatorname{Re}\operatorname{tr}(xy)$, a positive definite invariant inner product. The \emph{deunitalization} of $W_d$ is the trace-free subspace $V_d=e^\perp$, of dimension $3+6d$, with the projected product
\begin{equation}\label{eq:deunit}
x\circ y=x\bullet y-\tfrac14\,b(x\bullet y,e)\,e,\qquad x,y\in V_d .
\end{equation}
Its cubic form is
\begin{equation}\label{eq:jordan-1}
f_d(x)=\tfrac16\,b(x\circ x,x)=\tfrac16\operatorname{Re}\operatorname{tr}x^3.
\end{equation}
By \cite[Proposition~6.2]{Hoppe-Tkachev} (see also \cite{Nadirashvili-Tkachev-Vladuts}), $f_d$ is harmonic and satisfies Hsiang's equation; equivalently (Section~\ref{sec:Hsiang}), $(V_d,\circ)$ is an exact Hsiang algebra. For $d=1$ and $d=2$ these are, up to scale and orthogonal coordinates, the determinant of a $3\times3$ matrix and the Pfaffian of a $6\times6$ skew-symmetric matrix \cite[pp.~1561--1562]{Hoppe-Tkachev}, found by Hsiang \cite[Examples~1,~2]{Hsiang}.

\subsection{A Pauli-type basis}
For $(a,c)\in\F_2^2$ let $\sigma(a,c)=X^aZ^c$, with
\begin{equation}\label{eq:jordan-2}
X=\begin{pmatrix}0&1\\1&0\end{pmatrix},\qquad Z=\begin{pmatrix}1&0\\0&-1\end{pmatrix},
\end{equation}
and for $r=(a_1,c_1,a_2,c_2)\in\F_2^4$ let $\sigma(r)=\sigma(a_1,c_1)\otimes\sigma(a_2,c_2)$, a real signed permutation matrix of size $4$. Because $X$ and $Z$ anticommute and $XZ$ is skew-symmetric,
\begin{equation}\label{eq:pauli}
\sigma(r)\sigma(r')=\pm\sigma(r+r'),\qquad \sigma(r)\sigma(r')=(-1)^{\omega(r,r')}\sigma(r')\sigma(r),\qquad \sigma(r)^{\mathsf T}=(-1)^{q(r)}\sigma(r),
\end{equation}
where $q(r)=a_1c_1+a_2c_2$ and $\omega(r,r')=q(r+r')+q(r)+q(r')$ is its polarization. Similarly, let $S_d=\F_2^{\,m}$, $d=2^m$, and let $u_s\in\mathbb A_d$, $s\in S_d$, be the units $1$ (for $\R$), $1,i$ (for $\mathbb C$), and $1,i,j,k$ (for $\mathbb H$, labelled by $0,(1,0),(0,1),(1,1)$). Then
\begin{equation}\label{eq:units}
u_su_{s'}=\pm u_{s+s'},\qquad u_su_{s'}=(-1)^{\omega'(s,s')}u_{s'}u_s,\qquad \bar u_s=(-1)^{q'(s)}u_s,
\end{equation}
with $q'=0$ for $\R$, $q'(s)=s$ for $\mathbb C$, $q'(s)=s_1+s_2+s_1s_2$ for $\mathbb H$, and $\omega'$ the polarization of $q'$. On $E_d=\F_2^4\oplus S_d$ put
\begin{equation}\label{eq:jordan-3}
Q_d(r,s)=q(r)+q'(s),\qquad \Omega\bigl((r,s),(r',s')\bigr)=\omega(r,r')+\omega'(s,s'),
\end{equation}
and for $x=(r,s)\in E_d$ let $\varepsilon_x=\frac12\,\sigma(r)\,u_s$ (the real matrix $\sigma(r)$ multiplied by the scalar $u_s$).

\begin{lemma}\label{lem:paulibasis}
\begin{enumerate}[label=\textnormal{(\alph*)},leftmargin=2em]
\item The matrices $\varepsilon_x$, $x\in E_d\setminus\{0\}$ with $Q_d(x)=0$, form an orthonormal basis of $V_d$.
\item Let $x\ne y$ be such vectors. If $\Omega(x,y)=1$ then $\varepsilon_x\circ\varepsilon_y=0$. If $\Omega(x,y)=0$ then $Q_d(x+y)=0$, $x+y\ne0$, and $\varepsilon_x\circ\varepsilon_y=\pm\frac12\,\varepsilon_{x+y}$. Moreover $\varepsilon_x\circ\varepsilon_x=0$.
\end{enumerate}
\end{lemma}
\begin{proof}
(a) Real matrices commute with the scalars $u_s$, so by \eqref{eq:pauli}--\eqref{eq:units}
\begin{equation}\label{eq:paulibasis-1}
(\sigma(r)u_s)^*=\sigma(r)^{\mathsf T}\bar u_s=(-1)^{Q_d(x)}\sigma(r)u_s,
\end{equation}
and $\varepsilon_x$ is Hermitian if and only if $Q_d(x)=0$. If $x=(r,s)\neq0$ and $Q_d(x)=0$ then $r\ne0$ (since $q'(s)=1$ for $s\ne0$), so $\operatorname{tr}\sigma(r)=0$ and $\varepsilon_x\in V_d$. Next,
\begin{equation}\label{eq:epsprod}
\begin{aligned}
\varepsilon_x\varepsilon_y&=\tfrac14\sigma(r)\sigma(r')u_su_{s'}=\pm\tfrac14\sigma(r+r')u_{s+s'},\\
\varepsilon_x^2&=\tfrac14(-1)^{q(r)}(-1)^{q'(s)}\Id=\tfrac14\Id.
\end{aligned}
\end{equation}
The real trace of the first product vanishes unless $x=y$, and the second gives $b(\varepsilon_x,\varepsilon_x)=1$. Finally, the number of nonzero singular vectors of $Q_d$ is $9$, $15$, $27$ for $d=1,2,4$ (the quadrics $Q^+(3,2)$, $Q(4,2)$, $Q^-(5,2)$, see the proof of Proposition~\ref{prop:jordanGQ}), which is $\dim V_d=3+6d$.

(b) By \eqref{eq:pauli}--\eqref{eq:units},
\begin{equation}\label{eq:paulibasis-2}
\varepsilon_y\varepsilon_x=(-1)^{\Omega(x,y)}\varepsilon_x\varepsilon_y.
\end{equation}
If $\Omega(x,y)=1$ then $\varepsilon_x\bullet\varepsilon_y=0$. If $\Omega(x,y)=0$ then, by \eqref{eq:epsprod},
\begin{equation}\label{eq:paulibasis-3}
\varepsilon_x\bullet\varepsilon_y=\varepsilon_x\varepsilon_y=\pm\tfrac14\sigma(r+r')u_{s+s'}=\pm\tfrac12\varepsilon_{x+y}.
\end{equation}
This element is Hermitian, so $Q_d(x+y)=0$ by (a), and it is trace-free since $x+y\ne0$; hence it equals $\varepsilon_x\circ\varepsilon_y$. Finally $\varepsilon_x\bullet\varepsilon_x=\frac14 e$, whose projection to $V_d$ is $0$.
\end{proof}

\begin{proposition}\label{prop:jordanGQ}
Let $G_d$ be the PSTS whose points are the nonzero singular vectors of $Q_d$ and whose blocks are the totally singular lines $\{x,y,x+y\}$ (that is, $x\ne y$, $Q_d(x)=0$, $Q_d(y)=0$ and $\Omega(x,y)=0$), and let
\begin{equation}\label{eq:jordanGQ-1}
\delta_d(\{x,y,x+y\})=2\,b(\varepsilon_x\circ\varepsilon_y,\varepsilon_{x+y})\in\{\pm1\}.
\end{equation}
Then:
\begin{enumerate}[label=\textnormal{(\alph*)},leftmargin=2em]
\item the map $e_x\mapsto 2\varepsilon_x$ is an algebra isomorphism $\alg^{\delta_d}(G_d)\to(V_d,\circ)$, and in the coordinates $X=\sum_v t_v\varepsilon_v$ one has $f_d=\frac12\,u_{G_d,\delta_d}(t)$;
\item $\delta_d$ is a Hsiang decoration of $G_d$;
\item $G_d$ is a generalized quadrangle of order $(2,d)$: the $3\times3$ grid $Q^+(3,2)$ for $d=1$, $W(2)\cong Q(4,2)$ for $d=2$, and $Q^-(5,2)$ for $d=4$.
\end{enumerate}
\end{proposition}
\begin{proof}
(a) By Lemma~\ref{lem:paulibasis}(b), $\delta_d$ is well defined, it is symmetric in the three points by the invariance of $b$, and $\varepsilon_x\circ\varepsilon_y=\frac12\delta_d\,\varepsilon_{x+y}$ for collinear $x,y$, while all other products of basis vectors vanish. Therefore $2\varepsilon_x\circ2\varepsilon_y=\delta_d\,2\varepsilon_{x+y}$, which is \eqref{eq:mult-intro}.

Write $X=\sum_v t_v\varepsilon_v$ and let $v\sim w$ mean that $v,w$ are distinct collinear points. Summing over \emph{ordered} pairs gives
\begin{equation}\label{eq:jordanGQ-2}
X\circ X=\tfrac12\sum_{v\sim w}
 \delta_d(\{v,w,v+w\})\,t_vt_w\,\varepsilon_{v+w}.
\end{equation}
Each block contributes six ordered pairs. Writing $\mathcal B_d$ for the block set, we obtain by orthonormality
\begin{equation}\label{eq:jordanGQ-3}
b(X\circ X,X)=3\sum_{\{v,w,z\}\in\mathcal B_d}\delta_d(\{v,w,z\})\,t_vt_wt_z,
\qquad f_d(X)=\tfrac12 u_{G_d,\delta_d}(t).
\end{equation}

(b) $(V_d,\circ)$ is an exact Hsiang algebra \cite[Proposition~6.2]{Hoppe-Tkachev}, and the identity \eqref{eq:Hsiang} is preserved under the homothety of (a) (with $\theta$ rescaled).

(c) For $d=1$, $Q_1=q$ is the hyperbolic quadratic form $a_1c_1+a_2c_2$ on $\F_2^4$. For $d=2$, $Q_2=q+s$ on $\F_2^5$, a nondegenerate quadratic form whose polarization has the one-dimensional radical $\langle(0,1)\rangle$, on which $Q_2\ne0$: a parabolic quadric. For $d=4$, $Q_4$ is the orthogonal sum of the hyperbolic form $q$ and the anisotropic form $s_1+s_2+s_1s_2$ on $\F_2^2$, an elliptic quadratic form on $\F_2^6$. The points and lines of these quadrics form the generalized quadrangles $Q^+(3,2)$, $Q(4,2)$, $Q^-(5,2)$ of orders $(2,1)$, $(2,2)$, $(2,4)$ \cite[3.1.1]{PayneThas}, and $Q(4,2)\cong W(2)$ \cite[3.2.1]{PayneThas}; $Q^+(3,2)$ is the $3\times3$ grid.
\end{proof}

\begin{remark}\label{rem:jordan}
(1) In the coordinates of \cite[(36)]{Hoppe-Tkachev}, the basis $\varepsilon_x$ consists of the three Hadamard combinations of the diagonal entries ($r\in\{ZI,IZ,ZZ\}$ in an obvious notation), and of the normalized sums and differences $(z_{ij}\pm z_{kl})$ of opposite entries, for the three perfect matchings $\{ij,kl\}$ of $\{1,2,3,4\}$, multiplied by the units $u_s$. So the flat PSTS form of $f_d$ is obtained from \cite[(37)]{Hoppe-Tkachev} by a Hadamard transformation on the diagonal and $45^\circ$ rotations of pairs of opposite entries.

(2) Restricting to the trace-free diagonal subspace gives the $d=0$ model, a single block up to scale, the case $T(0)$ of \ref{E:latin}. The case $d=8$ has no analogue: $\mathrm{Herm}_4(\mathbb O)$ is not a Jordan algebra, and indeed $(n_{-1},d)=(0,8)$ has no PSTS realization (Table~\ref{tab:adm}).

(3) For $d=2$ the matrices $\sigma(r)u_s$ are, up to scalars, the fifteen two-qubit Pauli operators, and Lemma~\ref{lem:paulibasis}(b) says that two distinct such operators have nonzero Jordan product if and only if they commute; this is the familiar model of $W(2)$ by commuting triples of Pauli operators, and its real part, $d=1$, is the $3\times3$ grid.

(4) The three quadrangles are also the point neighbourhoods in the closed equiangular systems $C_{10}$, $C_{16}$, $C_{28}$ of norm three vectors \cite[Theorem~3.9]{ShultYanushka1980}, \cite[Theorem~1]{Neumaier}, which have $10=1+9$, $16=1+15$, $28=1+27$ lines, i.e.\ $\dim W_d$ lines. The reason is as follows. Put $\varepsilon_0=\frac12e$ and $E_d^0=\{x\in E_d:\ Q_d(x)=0\}$, so that $\{\varepsilon_x\}_{x\in E_d^0}$ is an orthonormal basis of $W_d$ by Lemma~\ref{lem:paulibasis}. The matrix
\begin{equation}\label{eq:jordan-4}
4\,\delta_{xy}-(-1)^{\Omega(x,y)},\qquad x,y\in E_d^0,
\end{equation}
where $\varepsilon_x\varepsilon_y=(-1)^{\Omega(x,y)}\varepsilon_y\varepsilon_x$, has diagonal $3$, entries $-1$ in the row of $0$, and, for distinct nonzero $x,y$, entry $-1$ or $+1$ according as $x,y$ are collinear in $G_d$ or not (Proposition~\ref{prop:jordanGQ}). By \cite[proof of Theorem~3.9]{ShultYanushka1980} this is the Gram matrix of $C_{10}$, $C_{16}$, $C_{28}$, with the distinguished vector corresponding to the unit $e$. The indexing here is important. The $\varepsilon_x$ themselves form an orthonormal basis. Their commutation signs determine the Gram matrix of a different vector system, and hence its two-graph.
\end{remark}

\section*{Acknowledgements}
An initial version of this paper was presented by the second author at the XII International Workshop on Non-Associative Algebras in Ghent (Ghent University, 14--18 September 2026). We thank the organizers, Tom De Medts, Jari Desmet, Ivan Kaygorodov and Louis Olyslager, for the invitation and the hospitality, and the participants for stimulating questions and discussions.

The authors used Claude (Anthropic) to improve the style and the exposition of the paper, in particular the presentation of the combinatorial and graphical material, and to verify the computations summarized in Tables~\ref{tab:H21cert}, \ref{tab:ranks} and~\ref{tab:signs}. All results and proofs have been checked by the authors, who take full responsibility for the content of the paper.

\providecommand{\href}[2]{#2}

\end{document}